\documentclass[11pt,reqno]{amsart}
\usepackage[a4paper,margin=1in]{geometry}
\usepackage[T1]{fontenc}
\usepackage{lmodern}
\usepackage{amsmath,amssymb,amsthm,mathrsfs}
\usepackage{array}
\usepackage{enumitem}
\usepackage{bm,indentfirst,cite}
\usepackage[linkcolor=blue,citecolor=cyan,urlcolor=blue,colorlinks,hypertexnames=false]{hyperref}

\theoremstyle{plain}
\newtheorem{theorem}{Theorem}[section]
\newtheorem{proposition}[theorem]{Proposition}
\newtheorem{lemma}[theorem]{Lemma}
\newtheorem*{auxlemma}{Lemma}
\newtheorem{corollary}[theorem]{Corollary}
\theoremstyle{definition}

\newtheorem{remark}[theorem]{Remark}

\let\ge\geqslant
\let\le\leqslant
\newcommand{\pt}{\partial_t}
\newcommand{\Dt}{D_t}
\newcommand{\hd}{\bar\partial}
\newcommand{\nb}{\nabla}
\newcommand{\dv}{\operatorname{div}}

\newcommand{\dvPhi}{\operatorname{div}_{\Phi}}
\newcommand{\nbPhi}{\nabla_{\Phi}}
\newcommand{\ri}{\rho_0}
\newcommand{\si}{\sigma_0}
\newcommand{\m}{\mathfrak{B}}
\newcommand{\mt}{\widetilde{\mathfrak{B}}}

\newcommand{\eps}{\varepsilon}
\newcommand{\R}{\mathbb{R}}
\newcommand{\T}{\mathbb{T}}
\newcommand{\N}{\mathbb{N}}
\newcommand{\D}{\partial}
\newcommand{\Om}{\Omega}
\newcommand{\Ga}{\Gamma}
\newcommand{\dd}{\,\mathrm{d}}

\DeclareMathOperator{\dist}{dist}
\numberwithin{equation}{section}

\allowdisplaybreaks
\title[Physical-Vacuum Ideal MHD under Sub-Acoustic Magnetic Decay]{Local well-posedness for three-dimensional physical-vacuum compressible
ideal MHD under a sub-acoustic magnetic decay condition}

\author{Chengchun Hao}
\address{State Key Laboratory of Mathematical Sciences, Academy of Mathematics and Systems Science, Chinese Academy of Sciences, Beijing 100190, China \newline
  \and
  School of Mathematical Sciences, University of Chinese Academy of Sciences, Beijing 100049, China
}
\email{hcc@amss.ac.cn}

\begin{document}

\begin{abstract}
We prove local Hadamard well-posedness for three-dimensional
compressible ideal magnetohydrodynamics on a periodic slab with two
physical-vacuum free faces and a field-free exterior. For every
$\gamma>1$, let $m=(\gamma-1)^{-1}$ and $\si=1-x_3^2$. We prescribe
$\rho_0=\si^m$ and $B_0=\si^{m/2+1}\widetilde b_0$ with
$\dv B_0=0$. The data norm controls the velocity, the normalized
magnetic field and its divergence at the same weighted order
$N\ge 2\lceil m\rceil+11$. A total-pressure correction to the
Alinhac good unknowns and the factor $\si^2$ in the magnetic
coupling yield a closed energy estimate. A weighted normal identity
recovers the enthalpy quotient and the Jacobian. We construct smooth
solutions by linearizing a normalized residual under the kinematic
constraint. High-order propagation then gives a common lifespan
controlled by the order-$N$ data. Smooth Jacobi cutoffs give strong
continuity of the energy variables. A two-sided relative energy
proves uniqueness on moving domains, and a cutoff comparison proves
continuous dependence in the order-$N$ energy topology.
\end{abstract}

\maketitle


\section{Introduction}\label{sec.intro}

\subsection{The free-boundary problem for compressible ideal MHD}
We consider the three-dimensional compressible ideal magnetohydrodynamic (MHD)
equations describing an inviscid, perfectly conducting ionized gas (a plasma)
occupying a moving region $\Om(t)$. We impose horizontal periodicity,
so that $\Om(t)\subset\T^2\times\R$ lies between two moving graphs.
In local Euclidean coordinates the equations are
\begin{subequations}\label{eul.mhd}
\begin{align}
  &\pt\rho + \dv(\rho u) = 0
    &&\text{in }\Om(t)\times(0,T],\label{eul.mass}\\
  &\rho(\pt u + u\cdot\nb u) + \nb\Big(p(\rho)+\tfrac12|B|^2\Big)
    = (B\cdot\nb)B
    &&\text{in }\Om(t)\times(0,T],\label{eul.mom}\\
  &\pt B - \nb\times(u\times B) = 0,\qquad \dv B = 0
    &&\text{in }\Om(t)\times(0,T],\label{eul.ind}
\end{align}
\end{subequations}
where $\rho\ge0$ is the fluid density, $u=(u^1,u^2,u^3)$ is the Eulerian
velocity, $B=(B^1,B^2,B^3)$ is the magnetic field, and the pressure obeys the
polytropic equation of state
\begin{equation}\label{eos}
  p(\rho) = \rho^\gamma, \qquad \gamma > 1,
\end{equation}
with squared sound speed $c_s^2(\rho):=p'(\rho)=\gamma\rho^{\gamma-1}$ and
specific enthalpy
\begin{equation}\label{def.enthalpy}
  h(\rho) := \frac{\gamma}{\gamma-1}\,\rho^{\gamma-1}
  = \frac{1}{\gamma-1}\,c_s^2(\rho),
  \qquad \text{so that}\qquad
  \frac{\nb p(\rho)}{\rho} = \nb h(\rho).
\end{equation}
Throughout we denote
\begin{equation}\label{def.m}
  m := \frac{1}{\gamma-1} > 0,
  \qquad \text{so that}\qquad
  \rho = \Big(\frac{h}{m+1}\Big)^m .
\end{equation}

The plasma is surrounded by a field-free vacuum region, so the boundary
$\Ga(t):=\D\Om(t)$ is a moving vacuum interface transported by the fluid:
\begin{subequations}\label{eul.bc}
\begin{align}
  &\mathcal{V}(\Ga(t)) = u\cdot N
    &&\text{on }\Ga(t)\times(0,T],\label{bc.kin}\\
  &\rho = 0, \qquad p + \tfrac12|B|^2 = 0
    &&\text{on }\Ga(t)\times(0,T],\label{bc.press}\\
  &(\rho,u,B) = (\rho_0,u_0,B_0)
    &&\text{on }\Om(0)\times\{t=0\},\label{bc.init}
\end{align}
\end{subequations}
where $\mathcal{V}(\Ga(t))$ is the normal velocity of $\Ga(t)$ and $N$ is the
exterior unit normal.  Since $p(\rho)=\rho^\gamma=0$ on $\Ga(t)$, the vanishing
of the total pressure in \eqref{bc.press} forces the single-phase interface
condition
\begin{equation}\label{bc.B0}
  B = 0 \qquad\text{on }\Ga(t)\times[0,T].
\end{equation}
For the ideal induction equation, $\dv B=0$ propagates in the plasma,
and $B$ satisfies a homogeneous linear equation along boundary particle
paths. Thus a field initially vanishing on the boundary retains that
trace, consistently with \eqref{bc.B0}.

We study the \emph{physical-vacuum} regime \cite{Liu96,JM09,CLS10,CS12,JM15},
characterized by a finite, strictly negative normal derivative of the squared
sound speed at the vacuum boundary:
\begin{equation}\label{pv.cond}
  -\infty < \frac{\D c_{s,0}^2}{\D N} \le -\kappa_0 < 0
  \qquad\text{on }\Ga:=\Ga(0),
\end{equation}
where $c_{s,0}^2=\gamma\rho_0^{\gamma-1}$. For a $C^1$ squared sound
speed vanishing at the boundary, integration along the inward normal
gives $c_{s,0}^2(x)\asymp\dist(x,\Ga)$ and
$\rho_0(x)\asymp\dist(x,\Ga)^m$ near $\Ga$.
The sound speed vanishes at the characteristic boundary.

\subsection{Historical background and significance}
The mathematical analysis of the physical-vacuum free-boundary problem
originated in the study of degenerate gas--vacuum interfaces for the
compressible Euler equations by Liu~\cite{Liu96} and Liu and
Yang~\cite{LY97,LY00}, who identified the characteristic degeneracy
$c_s^2\asymp d$ at the moving boundary. Coutand, Lindblad and
Shkoller~\cite{CLS10} obtained three-dimensional a priori estimates.
Coutand and Shkoller~\cite{CS11,CS12} and Jang and
Masmoudi~\cite{JM09,JM15} developed local existence and uniqueness
theories in Lagrangian coordinates. Luo, Xin and Zeng~\cite{LXZ14}
used extension and relative entropy to study uniqueness for
three-dimensional classical motions. See also Hao~\cite{Hao15}
and Gu and Lei~\cite{GL16} for physical-vacuum Euler and Euler--Poisson
flows, and Luo and Zeng~\cite{LZ16} for long-time dynamics with damping.
Ifrim and Tataru~\cite{IT23} developed an Eulerian well-posedness
theory for barotropic flows. Liu and Luo~\cite{LL24} treated the
full non-isentropic Euler system.

For fluids of positive boundary density, Trakhinin~\cite{Trakhinin09CPAM}
combined boundary straightening, good unknowns and Nash--Moser
iteration for compressible Euler. In ideal MHD, related free-boundary
problems include current--vortex sheets~\cite{Trakhinin09ARMA},
plasma--vacuum interfaces~\cite{ST14,MorandoEtAl24} and the problem
with vanishing total pressure~\cite{TW21}. Under a Rayleigh--Taylor
sign condition Lindblad and Zhang~\cite{LindbladZhang23} proved
anisotropic energy estimates. Their local result for data satisfying
finitely many compatibility conditions assumes approximation by smooth
data satisfying the higher compatibility conditions. In the present
physical-vacuum class the constraint takes a different form, and
compatible smooth approximants are constructed directly via horizontal
Helmholtz decomposition and Jacobi-based smoothing. For incompressible
free-boundary MHD see Hao and
Luo~\cite{HL14} and Gu and Wang~\cite{GW19}. Luo and
Wang~\cite{LW27} established local well-posedness for one-dimensional
inviscid MHD with a physical vacuum by a degenerate parabolic
approximation.

\subsection{Main result and proof strategy}
For the prescribed density profile on a periodic slab with two free
faces, the main well-posedness result establishes local Hadamard
well-posedness of three-dimensional compressible ideal MHD for every
$\gamma>1$ in the weighted Sobolev data class defined below. The
vertical coordinate moves with the fluid while the horizontal
coordinates remain Eulerian. Consequently the vacuum profile is
transported identically, and the sub-acoustic normalization of the
magnetic field leaves a factor $\si^2$ in the first-order Lorentz
terms. The remaining profile gradient differentiates the geometry at top
order, and a total-pressure correction to the Alinhac good
unknowns~\cite{Alinhac89} absorbs this derivative. On tilted graphs the
acoustic pairing transfers the uncanceled normal-derivative term to the
velocity with one fewer normal derivative, at the exact enthalpy weight.

To recover the geometry we combine the transported density
$\mu=\psi^m J$ with the normal good unknown. Integration by parts controls
a derivative and a lower-order term, and a weighted Hardy inequality
supplies the missing power of the weight. In the existence proof we
linearize a normalized enthalpy residual on the kinematic constraint; the
inverse incurs a finite derivative loss, which a constrained smoothing
iteration accommodates. Propagation of high regularity gives a common
lifespan at the prescribed data order. Smooth Jacobi cutoffs yield strong
continuity of the energy variables, and a two-sided relative energy on the
moving domains establishes uniqueness and continuous dependence.

\subsection{Reference geometry and vertical-Lagrangian formulation}\label{sec.lag}
To work in a single global coordinate chart without fixed-wall corners, we take
the initial domain (as in \cite[Section~1.5]{CS12}) to be the periodic slab
\begin{equation}\label{def.Om}
  \Om := \T^2\times(-1,1),
  \qquad \Ga := \Ga_+\cup\Ga_-,
  \qquad \Ga_\pm := \T^2\times\{\pm 1\},
\end{equation}
where both faces $\Ga_\pm$ are physical-vacuum free surfaces with outward unit
normal $N=(0,0,\pm1)$.  Define the smooth profile function
\begin{equation}\label{def.si}
  \si(x_3) := 1 - x_3^2,
  \qquad x=(x_1,x_2,x_3)\in\Om,
\end{equation}
and set the initial density profile to be
\begin{equation}\label{def.rho0}
  \ri(x_3) := \si(x_3)^m = (1-x_3^2)^{\frac{1}{\gamma-1}}.
\end{equation}
Then $d(x):=\dist(x,\Ga)=1-|x_3|$ satisfies
\begin{equation}\label{si.comp}
  d(x) \le \si(x_3) = (1+|x_3|)\,d(x) \le 2\,d(x) \quad\text{on }\Om,
  \qquad \hd\si \equiv 0,
  \qquad \D_3\si = -2x_3,
\end{equation}
where $\hd:=(\D_1,\D_2)$ denotes the horizontal gradient.  Moreover,
$c_{s,0}^2=\gamma\si$ satisfies the physical-vacuum condition \eqref{pv.cond}
with $\kappa_0=2\gamma$ on both faces $\Ga_\pm$.

To pull the moving domain $\Om(t)$ back to the fixed slab $\Om$ while keeping
the coordinate transformation free of uncontrolled horizontal shear, we
introduce the \emph{vertical-Lagrangian} diffeomorphism
$\Phi:[0,T]\times\Om\to\Om(t)$ of the form
\begin{equation}\label{def.Phi}
  \Phi(t,x_1,x_2,x_3) := \big(x_1,x_2,\varphi(t,x)\big),
\end{equation}
where the vertical coordinate $\varphi$ satisfies the exact kinematic transport
equation
\begin{equation}\label{eq.phi}
  \pt\varphi + v'\cdot\hd\varphi = v^3
  \quad\text{in }(0,T]\times\Om,
  \qquad \varphi(0,x) = x_3,
\end{equation}
with pulled-back fluid and magnetic variables
\begin{equation}\label{lag.vars}
  v := u\circ\Phi = (v',v^3),\quad v':=(v^1,v^2),\quad
  f := \rho\circ\Phi,\quad h := h(\rho)\circ\Phi,\quad \m := B\circ\Phi .
\end{equation}
Because \eqref{eq.phi} holds throughout $\Om$, its restriction to $\Ga_\pm$ is
precisely the kinematic boundary condition \eqref{bc.kin} for the moving faces
$\Ga_\pm(t)=\{y_3=\varphi(t,x_1,x_2,\pm1)\}$, so $\Phi(t,\Ga_\pm)=\Ga_\pm(t)$.

The Jacobian matrix $\nb\Phi$, its determinant $J:=\det\nb\Phi$, its inverse
$A:=(\nb\Phi)^{-1}$, and the cofactor matrix $a:=JA$ have the lower-triangular form
\begin{equation}\label{def.AJ}
\begin{gathered}
  \nb\Phi = \begin{pmatrix} 1 & 0 & 0 \\ 0 & 1 & 0 \\ \D_1\varphi & \D_2\varphi & \D_3\varphi \end{pmatrix},
  \qquad J = \D_3\varphi,\\
  A = (\nb\Phi)^{-1} = \begin{pmatrix} 1 & 0 & 0 \\ 0 & 1 & 0 \\ -J^{-1}\D_1\varphi & -J^{-1}\D_2\varphi & J^{-1} \end{pmatrix}.
\end{gathered}
\end{equation}
In particular, $A^1_i=\delta^1_i$ and $A^2_i=\delta^2_i$ are constants, and only
the third row ($A^3_r=-J^{-1}\D_r\varphi$ for $r=1,2$ and $A^3_3=J^{-1}$)
depends on $\varphi$.
The pulled-back spatial derivatives and divergence are
\begin{equation}\label{lag.ops}
  \D_i^\Phi F := A^k_i\D_k F
  = \begin{cases}
      \D_i F - \dfrac{\D_i\varphi}{\D_3\varphi}\D_3 F, & i=1,2,\\[6pt]
      \dfrac{1}{\D_3\varphi}\D_3 F, & i=3,
    \end{cases}
  \qquad \dvPhi F := \D_i^\Phi F^i = J^{-1}\D_k(a^k_i F^i),
\end{equation}
where we used the Piola identity $\D_k a^k_i=0$.  Since $\D_i^\Phi$ are the
pull-backs of Euclidean derivatives under $\Phi(t,\cdot)$, they commute:
$[\D_i^\Phi,\D_j^\Phi]=0$.  Furthermore, differentiating \eqref{def.AJ} gives
\begin{equation}\label{kin.Ad}
  \D_r A^p_i = -(\D_i^\Phi\D_r\varphi)\,A^p_3
  \qquad (p,i,r\in\{1,2,3\}).
\end{equation}
By the chain rule and \eqref{eq.phi}, the pulled-back material derivative
$\Dt F := (\pt F_{\rm Eul} + u\cdot\nb_y F_{\rm Eul})\circ\Phi$ takes the
purely horizontal form
\begin{equation}\label{def.Dt}
  \Dt F = \pt F + v^1\D_1 F + v^2\D_2 F
        + \frac{v^3 - \pt\varphi - v'\cdot\hd\varphi}{\D_3\varphi}\,\D_3 F
        = \pt F + v'\cdot\hd F .
\end{equation}
Because $\si=\si(x_3)$ depends only on $x_3$, it is advected
identically by the flow:
\begin{equation}\label{Dt.si}
  \Dt\si = \pt\si + v'\cdot\hd\si \equiv 0 .
\end{equation}
Moreover, differentiating \eqref{eq.phi} in $x_3$ yields
\begin{equation}\label{Dt.J}
  \Dt J + (\hd\cdot v')\,J = J\,\dvPhi v,
\end{equation}
which immediately implies the exact Reynolds transport identity for every smooth
scalar $G$ on $[0,T]\times\Om$ (since $\int_\Om\hd\cdot(GJv')\dd x=0$ on
$\T^2\times(-1,1)$):
\begin{equation}\label{reynolds}
  \frac{\mathrm{d}}{\mathrm{d}t}\int_\Om G\,J\dd x
  = \int_\Om \big(\Dt G + G\,\dvPhi v\big)\,J\dd x .
\end{equation}
Similarly, $[\Dt,\D_i^\Phi]$ is the pull-back of $[D_t^{\rm Eul},\D_{y_i}]$, so
\begin{equation}\label{comm.Dt.DPhi}
  \Dt(\D_i^\Phi F) = \D_i^\Phi(\Dt F) - (\D_i^\Phi v^q)\,\D_q^\Phi F .
\end{equation}

In these coordinates, mass conservation \eqref{eul.mass} reads
$\Dt f + f\,\dvPhi v = 0$, or equivalently the enthalpy equation
\begin{equation}\label{eq.h}
  \Dt h + (\gamma-1)\,h\,\dvPhi v = 0,
  \qquad h(0,x) = (m+1)\,\si(x_3).
\end{equation}
Define the normalized enthalpy quotient and the auxiliary horizontal-Jacobian
density
\begin{equation}\label{def.psi.mu}
  \psi(t,x) := \frac{h(t,x)}{(m+1)\,\si(x_3)},
  \qquad \mu(t,x) := \psi(t,x)^m J(t,x),
\end{equation}
so that $f = \si^m\psi^m = \ri\psi^m$ and $fJ = \ri\mu$.  Because $\Dt\si\equiv0$,
\eqref{eq.h} and \eqref{Dt.J} yield
\begin{equation}\label{eq.psi.mu}
  \Dt\psi + (\gamma-1)\psi\,\dvPhi v = 0,
  \qquad \Dt\mu + (\hd\cdot v')\,\mu = 0,
  \qquad \psi(0,x) = \mu(0,x) = 1.
\end{equation}
Notice that the equation for $\mu$ involves no normal derivatives $\D_3$.
Similarly, the ideal induction equation \eqref{eul.ind} pulls back to
\begin{equation}\label{eq.B}
  \Dt\m^i + (\dvPhi v)\,\m^i - (\m\cdot\nbPhi)v^i = 0,
  \qquad \dvPhi\m = 0,
\end{equation}
whose divergence satisfies $\Dt(\dvPhi\m)+(\dvPhi v)(\dvPhi\m)=0$, so
$\dvPhi\m\equiv0$ propagates automatically from $\dv B_0=0$.

\subsection{Sub-acoustic magnetic decay and polynomial reduction}\label{sec.decay}
Near a physical-vacuum boundary where $\rho_0\sim d^m$ and $c_{s,0}^2\sim d$,
the squared Alfv\'en speed is $c_{A,0}^2 = |B_0|^2/\rho_0$.  We impose the
boundary decay law
\begin{equation}\label{B0.decay}
  B_0(x) = \ri(x)^{1/2}\si(x)\,\tilde b_0(x)
  = \si(x)^{\frac{m}{2}+1}\tilde b_0(x),
  \qquad \dv B_0 = 0 \text{ in }\Om,
\end{equation}
where $\tilde b_0$ is a rescaled magnetic field whose weighted Sobolev
regularity is specified in the energy framework below; the identities
that follow are first derived for smooth fields and then applied to that
data class. Since $\tilde b_0$ is bounded by the weighted Sobolev
embedding, the initial Alfv\'en speed satisfies
\begin{equation}\label{alfven.scale}
 c_{A,0}=\si|\tilde b_0|\lesssim c_{s,0}^2\asymp d,
 \qquad \frac{c_{A,0}}{c_{s,0}}\lesssim d^{1/2}.
\end{equation}

For a general power $B_0=\si^{m/2+a}b_*$ with bounded $b_*$, the
Alfv\'en-to-sound speed ratio scales as $c_{A,0}/c_{s,0}=O(\si^{a-1/2})$,
and in the Lorentz acceleration the powers accompanying derivatives of
$b_*$ and of $\si$ are $\si^{2a}$ and $\si^{2a-1}$, respectively. Taking
$a=1$ yields the two smooth polynomial factors $\si^2$ and $\si$.

Expanding $\dv B_0=0$ from \eqref{B0.decay} gives
$\si^{\frac{m}{2}+1}\dv\tilde b_0 + (\frac{m}{2}+1)\si^{\frac{m}{2}}(\D_3\si)\tilde b_0^3 = 0$,
whence
\begin{equation}\label{b0.tang}
  \tilde b_0\cdot\nb\si = (\D_3\si)\,\tilde b_0^3
  = -\frac{1}{\frac{m}{2}+1}\,\si\,\dv\tilde b_0
  \qquad\Longrightarrow\qquad
  \tilde b_0^3|_{\Ga_\pm} = 0.
\end{equation}
Define the normalized magnetic field
\begin{equation}\label{def.mt}
  \mt(t,x) := \ri(x_3)^{-1/2}\si(x_3)^{-1}\m(t,x)
  = \si(x_3)^{-\frac{m}{2}-1}\m(t,x).
\end{equation}
Because $\Dt\si\equiv0$ by \eqref{Dt.si}, dividing \eqref{eq.B} by
$\si^{\frac{m}{2}+1}$ shows that $\mt$ satisfies the exact same symmetric
induction equation as $\m$:
\begin{equation}\label{eq.mt}
  \Dt\mt^i + (\dvPhi v)\,\mt^i - (\mt\cdot\nbPhi)v^i = 0,
  \qquad \mt(0,x) = \tilde b_0(x).
\end{equation}
Taking $\dvPhi$ of \eqref{eq.mt} yields $\Dt(\dvPhi\mt)+(\dvPhi v)(\dvPhi\mt)=0$,
while \eqref{eq.psi.mu} gives $\Dt(\psi^m)+(\dvPhi v)\psi^m=0$.  Consequently,
the normalized magnetic-divergence scalar
\begin{equation}\label{def.q}
  q(t,x) := \psi(t,x)^{-m}\,\dvPhi\mt(t,x)
\end{equation}
is purely horizontally transported by $\Dt$:
\begin{equation}\label{eq.q}
  \Dt q = \pt q + v'\cdot\hd q = 0,
  \qquad q(0,x) = \dv\tilde b_0(x).
\end{equation}
Moreover, expanding $0 = \dvPhi\m = \dvPhi(\si^{\frac{m}{2}+1}\mt)$ gives the
exact boundary-tangency relation at all times $t\in[0,T]$:
\begin{equation}\label{mt.div}
  \Big(\frac{m}{2}+1\Big)(\mt\cdot\nbPhi\si)
  = -\si\,\dvPhi\mt = -\si\,\psi^m q .
\end{equation}
Now substitute $\m=\si^{\frac{m}{2}+1}\mt$ and $f=\si^m\psi^m$ into the
pulled-back momentum equation
$\Dt v^i + \D_i^\Phi h = f^{-1}\big(\m^l\D_l^\Phi\m^i - \m^l\D_i^\Phi\m^l\big)$.
Since $\si^{-m}(\si^{\frac{m}{2}+1})^2 = \si^2$, every negative and fractional
power of $\si$ cancels identically, and substituting \eqref{mt.div} yields
\begin{align}
  \Dt v^i + \D_i^\Phi h
  &- \si^2\psi^{-m}\Big((\mt\cdot\nbPhi)\mt^i - \mt^l\D_i^\Phi\mt^l\Big) \notag\\
  &= \Big(\frac{m}{2}+1\Big)\si\psi^{-m}\Big((\mt\cdot\nbPhi\si)\,\mt^i
    - |\mt|^2\,\D_i^\Phi\si\Big) \notag\\
  &= -\si^2 q\,\mt^i
    - \Big(\frac{m}{2}+1\Big)\si\psi^{-m}|\mt|^2\,\D_i^\Phi\si .\label{eq.v}
\end{align}
Equations \eqref{eq.h}, \eqref{eq.v}, \eqref{eq.mt}, together with the purely
horizontal transport equations \eqref{eq.phi}, \eqref{eq.q}, and
\eqref{eq.psi.mu} (for $\mu=\psi^m\D_3\varphi$), form a closed first-order
system on $\Om$ with polynomial weights $\si$ and $\si^2$ for every
$\gamma>1$, whose differentiated variables admit a symmetric principal
form.

\subsection{Energy functional and main results}\label{sec.main}
For any $\alpha>-1$, denote the weighted $L^2(\Om)$ norm by
\begin{equation}\label{L2alpha}
  \|F\|_{L^2_\alpha} := \Big(\int_\Om \si(x_3)^\alpha |F(x)|^2\dd x\Big)^{1/2},
\end{equation}
and for any integer $N\ge0$ and base exponent $\nu>-1$, define the
physical-vacuum weighted Sobolev space $\mathcal H^N_\nu(\Om)$ with squared norm
\begin{equation}\label{def.HN}
  \|F\|_{\mathcal H^N_\nu}^2
  := \sum_{0\le k+j\le N} \|\D_3^k\hd^j F\|_{L^2_{k+\nu}}^2
   = \sum_{0\le k+j\le N} \int_\Om \si^{k+\nu}\big|\D_3^k\hd^j F\big|^2\dd x,
\end{equation}
where $\hd^j$ runs over all horizontal derivatives $\D_1^{\alpha_1}\D_2^{\alpha_2}$
of total order $\alpha_1+\alpha_2=j$.  We write $\|\cdot\|_0$ for the standard
unweighted $L^2(\Om)$ norm and $\|\cdot\|_{H^s}$ for the unweighted $H^s(\Om)$
norm.

For every multiindex $\alpha=(\alpha_1,\alpha_2,k)\in\N_0^3$ with
$j:=\alpha_1+\alpha_2$ and $0\le k+j\le N$, let
$D=D_\alpha:=\D_3^k\D_1^{\alpha_1}\D_2^{\alpha_2}$ and introduce the
\emph{scalar-shift Alinhac good unknowns} (for $\alpha=0$, $\mathcal H_0:=h$,
$\mathcal V_0:=v$, $\widetilde{\mathcal B}_0:=\mt$, $\mathcal S_{\si,0}:=\si$):
\begin{equation}\label{def.GU}
\begin{gathered}
  \mathcal H_D := Dh - (D\varphi)\,\D_3^\Phi h,\qquad
  \mathcal V_D^i := Dv^i - (D\varphi)\,\D_3^\Phi v^i,\\
  \widetilde{\mathcal B}_D^i := D\mt^i - (D\varphi)\,\D_3^\Phi\mt^i,\qquad
  \mathcal S_{\si,D} := D\si - (D\varphi)\,\D_3^\Phi\si .
\end{gathered}
\end{equation}
Notice that for $D=\D_3$, $(\D_3\varphi)\D_3^\Phi F = \D_3 F$, so the
first-order normal good unknowns vanish identically
($\mathcal H_{\D_3}\equiv0$, $\mathcal V_{\D_3}\equiv0$,
$\widetilde{\mathcal B}_{\D_3}\equiv0$, $\mathcal S_{\si,\D_3}\equiv0$); we
exclude all $|\alpha|=1$ good unknowns from the energy sum and recover
first-order derivatives directly by weighted interpolation between $|\alpha|=0$
and $|\alpha|=2$.  To absorb the top-order deformation
derivative in the magnetic-pressure profile gradient
$(\frac{m}{2}+1)\si\psi^{-m}|\mt|^2\D_i^\Phi\si$ of \eqref{eq.v}, we define
the \emph{total-pressure good unknown}
\begin{equation}\label{def.Hhat}
  \widehat{\mathcal H}_D
  := \mathcal H_D + \Big(\frac{m}{2}+1\Big)\si\psi^{-m}|\mt|^2\,\mathcal S_{\si,D}
  \qquad (2\le k+j\le N),
  \qquad \widehat{\mathcal H}_0 := h .
\end{equation}
We define the total higher-order energy functional of order $N$ by
\begin{equation}\label{def.EN}
\begin{aligned}
  \mathscr E_N(t)
  := &\sum_{\substack{0\le k+j\le N\\ k+j\ne 1}}\int_\Om
     \Big(\frac{1}{\gamma-1}\,h^{k+m-1}J\,|\widehat{\mathcal H}_D|^2
      + h^{k+m}J\,|\mathcal V_D|^2
      + h^{k+m}\si^2\psi^{-m} J\,|\widetilde{\mathcal B}_D|^2\Big)\dd x\\
     &+ \sum_{0\le k+j\le N}\int_\Om \Big(h^{k+m}J\,|D(\varphi-x_3)|^2
      + h^{k+m+2}J\,|Dq|^2\Big)\dd x\\
     &+ \sum_{0\le k+j\le N-1}\int_\Om h^{k+m}J\,|D(\mu-1)|^2\dd x .
\end{aligned}
\end{equation}
Since $m=(\gamma-1)^{-1}>0$, one has $m-1>-1$ and $h\asymp\si$, so every weight
in \eqref{def.EN} is integrable on $\Om$ for every $\gamma>1$.  At $t=0$,
$\varphi(0,x)=x_3$, $J(0)=1$, $\psi(0)=\mu(0)=1$, $h(0)=(m+1)\si$,
$\mt(0)=\tilde b_0$, and $q(0)=\dv\tilde b_0$, so finiteness of $\mathscr E_N(0)$
is an explicit, data-only regularity condition on $(u_0,\tilde b_0)$:
\begin{equation}\label{data.reg}
  u_0 \in \mathcal H^N_m(\Om), \qquad
  \tilde b_0 \in \mathcal H^N_{m+2}(\Om), \qquad
  \dv\tilde b_0 \in \mathcal H^N_{m+2}(\Om), \qquad
  \dv\big(\si^{\frac{m}{2}+1}\tilde b_0\big) = 0 .
\end{equation}
Notice that $\varphi(0,x)-x_3\equiv0$, $\mu(0,x)-1\equiv0$, and
$h(0)=(m+1)(1-x_3^2)$ is a smooth polynomial, so their contributions at $t=0$
are automatically finite.

\subsection{Derivative and weight budget}\label{subsec.weight.budget}
The energy is built from the following componentwise weight assignments.  The
``one normal derivative'' column lists the weight appearing after one
additional $\D_3$ differentiation in the raw weighted Sobolev hierarchy.
\begin{center}
\small
\begin{tabular}{|c|c|c|p{0.43\textwidth}|}\hline
unknown & base weight $\nu$ & after one $\D_3$ & source in the transformed system\\\hline
$h$ (enthalpy) & $m-1$ & $m$ & acoustic equation and the factor $h$ in the pressure block\\
$v$ & $m$ & $m+1$ & inertia and the acoustic divergence coupling\\
$\widetilde{\mathfrak B}$ & $m+2$ & $m+3$ & magnetic energy with the explicit $\si^2$ Lorentz coefficient\\
$\varphi-x_3$ & $m$ & $m+1$ & vertical kinematic transport equation\\
$q$ & $m+2$ & $m+3$ & transported divergence constraint\\
$\mu-1$ & $m$ & $m+1$ & Jacobian/enthalpy transport equation (one fewer total derivative in $\mathscr E_N$)\\\hline
\end{tabular}
\end{center}

\begin{theorem}[Unconditional a priori estimate]\label{thm.apriori}
Let $\gamma>1$, $m=(\gamma-1)^{-1}$, and let $N$ be an integer satisfying
\begin{equation}\label{N.thresh}
  N \ge 2\lceil m\rceil + 11.
\end{equation}
Let $(h,v,\mt,\varphi,q,\mu)$ be a smooth solution of \eqref{eq.h},
\eqref{eq.v}, \eqref{eq.mt}, \eqref{eq.phi}, \eqref{eq.q}, and \eqref{eq.psi.mu}
on $[0,T_0]\times\Om$ with initial data \eqref{data.reg} satisfying
$\mathscr E_N(0)<\infty$ and $(\varphi,\mu)(0,x)=(x_3,1)$. Then there is a time
\[
  \tau_* = \tau_*(\gamma,N,\mathscr E_N(0))>0
\]
and a constant $C=C(\gamma,N,\mathscr E_N(0))$ such that, on the portion
of its interval of existence contained in $[0,\tau_*]$,
\begin{equation}\label{apriori.est}
  \sup_{0\le t\le\min\{T_0,\tau_*\}} \mathscr E_N(t)
  \le 2\,\mathscr E_N(0).
\end{equation}
The corresponding unweighted regularity estimate is
\begin{equation}\label{unw.reg}
  \sup_{0\le t\le\min\{T_0,\tau_*\}}\Big(\|v(t)\|_{H^5(\Om)}
   + \|\varphi(t)-x_3\|_{H^5(\Om)} + \|\mt(t)\|_{H^4(\Om)}
   + \|h(t)\|_{H^4(\Om)} + \|q(t)\|_{H^4(\Om)}\Big)
  \le C.
\end{equation}
In particular, the estimate is uniform with respect to the a priori existence
horizon $T_0$.
\end{theorem}

The local solution is constructed in the nondegeneracy regime
\begin{equation}\label{geom.nondeg}
  \|\nb(\varphi-x_3)\|_{L^\infty(\Om)}
  + \|\psi - 1\|_{L^\infty(\Om)}
  + \|\mu - 1\|_{L^\infty(\Om)} \le \frac12 .
\end{equation}

\begin{theorem}[Local well-posedness]\label{thm.lwp}
Let $\gamma>1$, $m=(\gamma-1)^{-1}$, and let $N$ be an integer with
$N\ge B:=2\lceil m\rceil+11$. On $\Om=\T^2\times(-1,1)$ fix
$\si=1-x_3^2$, $\rho_0=\si^m$ and $B_0=\si^{m/2+1}\tilde b_0$.
Suppose $(u_0,\tilde b_0)$ satisfies \eqref{data.reg}.
There is a time $T=T(m,N,\mathscr E_N(0))>0$ and a unique solution of
\eqref{eq.h}, \eqref{eq.v}, \eqref{eq.mt}, \eqref{eq.phi},
\eqref{eq.q} and \eqref{eq.psi.mu} with
\[
 (h,v,\mt,\varphi,q,\mu)|_{t=0}
   =((m+1)\si,u_0,\tilde b_0,x_3,\dv\tilde b_0,1)
\]
which satisfies \eqref{geom.nondeg} and has the regularity
\[
\begin{gathered}
 (v,\varphi-x_3)\in C_t\mathcal H^N_m,\qquad
 (\mt,q)\in C_t\mathcal H^N_{m+2},\\
 h\in C_t\mathcal H^{N-1}_{m-1},\qquad
 (\psi,J,A,\mu,\D_3 h)\in C_t\mathcal H^{N-1}_m
 \qquad (C_t=C([0,T])) .
\end{gathered}
\]
The vector of energy variables in \eqref{def.EN} is continuous
in the fixed product of weighted $L^2$ spaces obtained by replacing
$h$ by $\si$ and $J,\psi$ by $1$ in the weights. Moreover,
$\sup_{0\le t\le T}\mathscr E_N(t)\le2\mathscr E_N(0)$.
At the highest order the pressure component is measured through
$\widehat{\mathcal H}_D$. Equip the compatible data with the sum
of the three norms in \eqref{data.reg}. On each bounded set one
can choose a common interval on which the solution map is continuous
both in the spaces described above and in the energy-vector topology.

The push-forward by $\Phi$ solves \eqref{eul.mhd}--\eqref{bc.B0}
classically in the plasma, with the physical vacuum condition,
$\dv B=0$ and $B|_{\Ga(t)}=0$. For smooth compatible data the
reference variables $(\psi,v,\mt,\varphi,q,\mu)$ are smooth up to
both faces on this interval. 
\end{theorem}

\subsection{Organization of the paper}
Section~\ref{sec.pre} gives the weighted Hardy, embedding, and product
estimates. Section~\ref{sec.alinhac} derives the equations for the
Alinhac good unknowns and recovers the enthalpy and geometric
coefficients. Section~\ref{sec.apriori} proves Theorem~\ref{thm.apriori},
including the weighted magnetic gradient estimate at the endpoint.
Section~\ref{sec.lwp} sets up the linearized degenerate symmetric
hyperbolic system, spectral calculus, and compatible data approximation.
Section~\ref{sec.reg} establishes the coupled Jacobi regularization and
solves the normalized linearized enthalpy system.
Section~\ref{sec.iter} carries out the constrained smoothing iteration
to construct smooth local solutions. Section~\ref{sec.cont} proves
high-regularity continuation, strong continuity of the energy,
uniqueness, and continuous dependence, concluding with the proof of
Theorem~\ref{thm.lwp}.

\section{Weighted Sobolev--Hardy Calculus}\label{sec.pre}

Throughout this section $\Om=\T^2\times(-1,1)$, $\si(x_3)=1-x_3^2$, and
$d(x)=1-|x_3|$ satisfy $d\le\si\le 2d$.  Generic constants $C>0$ may depend on
$\gamma, N, \nu, b, a$ and are independent of the solution and $T$.

\subsection{Weighted Hardy inequalities and Sobolev embeddings}

\begin{lemma}[Weighted Hardy inequality]\label{lem.hardy}
Let $b>\frac12$.  Then there exists a constant $C_b>0$ such that for all
$F\in C^1(\bar\Om)$,
\begin{equation}\label{hardy.1d}
  \|\si^{b-1} F\|_0 \le C_b\Big(\|\si^b F\|_0 + \|\si^b \D_3 F\|_0\Big).
\end{equation}
\end{lemma}

\begin{proof}
Choose a smooth partition of unity $\chi_+ + \chi_0 + \chi_- \equiv 1$ on
$[-1,1]$ with $\operatorname{supp}\chi_+ \subset (\frac14,1]$,
$\chi_+\equiv 1$ near $x_3=1$, $\operatorname{supp}\chi_-\subset[-1,-\frac14)$,
$\chi_-\equiv 1$ near $x_3=-1$, and $\operatorname{supp}\chi_0\subset(-\frac12,\frac12)$.
On $\operatorname{supp}\chi_0$, $\si\ge\frac34$, so
$\|\si^{b-1}\chi_0 F\|_0 \le \frac43\|\si^b F\|_0$.

For $g:=\chi_+ F$, set $y=1-x_3\in[0,\frac34)$.  Then $g=0$ for $y\ge\frac34$
and $y\le\si\le 2y$ on $\operatorname{supp} g$.  Integrating by parts in $y$
for each fixed $x'\in\T^2$ (since $2b-1>0$, the boundary term at $y=0$ vanishes
for $F\in C^1(\bar\Om)$ and the term at $y=\frac34$ vanishes by support):
\begin{align*}
  \int_0^{3/4} y^{2b-2}|g|^2\dd y
  &= \frac{1}{2b-1}\int_0^{3/4}\D_y(y^{2b-1})\,|g|^2\dd y
   = -\frac{2}{2b-1}\int_0^{3/4} y^{2b-1} g\cdot\D_y g\dd y\\
  &\le \frac{2}{2b-1}\Big(\int_0^{3/4} y^{2b-2}|g|^2\dd y\Big)^{1/2}
     \Big(\int_0^{3/4} y^{2b}|\D_y g|^2\dd y\Big)^{1/2}.
\end{align*}
Hence $\|y^{b-1} g\|_{L^2(0,3/4)} \le \frac{2}{2b-1}\|y^b \D_y g\|_{L^2(0,3/4)}$.
Expanding $\D_y(\chi_+ F)=-\chi_+' F - \chi_+\D_3 F$ (noting that
$\operatorname{supp}\chi_+'\subset(\frac14,\frac12)$ where $\si\asymp 1$),
using $y\asymp\si$, and integrating in $x'\in\T^2$ yields
$\|\si^{b-1}\chi_+ F\|_0 \le C_b(\|\si^b F\|_0 + \|\si^b\D_3 F\|_0)$.
The identical argument near $x_3=-1$ bounds $\chi_- F$, and summing the three
pieces gives \eqref{hardy.1d}.
\end{proof}

\begin{lemma}[Iterative weight descent and unweighted embedding]\label{lem.embed}
Let $\nu>-1$ and let $N\ge 1$ be an integer.
\begin{enumerate}[label={\rm(\roman*)},leftmargin=2.2em]
  \item \emph{One-step weight descent:} For every $F\in\mathcal H^N_{\nu+1}(\Om)$,
    \begin{equation}\label{hardy.step}
      \|F\|_{\mathcal H^{N-1}_\nu} \le C_{\nu,N}\,\|F\|_{\mathcal H^N_{\nu+1}}.
    \end{equation}
  \item \emph{Selective weight lowering:} Let $k,j,q\in\N_0$ and $a\ge0$ satisfy
    $k+j+q\le N$ and $a+q\ge \frac{k+q+\nu}{2}$ (equivalently $q\ge k+\nu-2a$).
    Then
    \begin{equation}\label{hardy.select}
      \big\|\si^a \D_3^k\hd^j F\big\|_0
      \le C_{\nu,N,a}\,\|F\|_{\mathcal H^N_\nu}.
    \end{equation}
  \item \emph{Unweighted Sobolev embedding:} With $\nu_+:=\max(0,\nu)$, for
    every integer $s\ge0$ satisfying $2s+\lceil\nu_+\rceil\le N$,
    \begin{equation}\label{unw.embed}
      \|F\|_{H^s(\Om)} \le C_{\nu,N}\,\|F\|_{\mathcal H^N_\nu}.
    \end{equation}
\end{enumerate}
\end{lemma}

\begin{proof}
For (i), let $0\le k+j\le N-1$.  Apply Lemma~\ref{lem.hardy} to
$\D_3^k\hd^j F$ with $b=\frac{k+\nu}{2}+1=\frac{k+\nu+2}{2}$.  Since $k\ge0$ and
$\nu>-1$, we have $b\ge\frac{\nu+2}{2}>\frac12$, and hence
\[
  \|\si^{\frac{k+\nu}{2}}\D_3^k\hd^j F\|_0
  \le C_b\Big(\|\si^{\frac{k+\nu+2}{2}}\D_3^k\hd^j F\|_0
    + \|\si^{\frac{k+\nu+2}{2}}\D_3^{k+1}\hd^j F\|_0\Big).
\]
Because $0\le\si\le 1$, the first term is dominated by
$\|\si^{\frac{k+(\nu+1)}{2}}\D_3^k\hd^j F\|_0\le \|F\|_{\mathcal H^N_{\nu+1}}$.
In the second term, the normal order is $k'=k+1$, the total order is
$k'+j=k+j+1\le N$, and the weight exponent is
$\frac{k+\nu+2}{2}=\frac{k'+(\nu+1)}{2}$, which is precisely the
$\mathcal H^N_{\nu+1}$ weight at normal order $k'$.  Summing over
$0\le k+j\le N-1$ proves \eqref{hardy.step}.

For (ii), if $q=0$ then $a\ge\frac{k+\nu}{2}$ and $\si\le1$ give
\eqref{hardy.select} directly.  If $q\ge1$, we apply Lemma~\ref{lem.hardy}
inductively $q$ times to every term generated at each step, with exponents
$b_1=a+1, b_2=a+2, \dots, b_q=a+q$ (each satisfying $b_r\ge a+1\ge1>\frac12$
because $a\ge0$).  This yields
\[
  \|\si^a \D_3^k\hd^j F\|_0
  \le C\sum_{r=0}^q \|\si^{a+q}\D_3^{k+r}\hd^j F\|_0.
\]
For every $0\le r\le q$, the derivative order is $k+r+j\le k+q+j\le N$, and the
weight exponent obeys $a+q\ge\frac{k+q+\nu}{2}\ge\frac{k+r+\nu}{2}$, so
$\si^{a+q}\le\si^{\frac{k+r+\nu}{2}}$ and every summand is bounded by
$\|F\|_{\mathcal H^N_\nu}$.

For (iii), let $k+j\le s$ and set $a=0$ in (ii).  Choose
$q=\max(0,k+\lceil\nu_+\rceil)$.  Then $q\ge k+\nu$ and
$k+j+q\le s+k+\lceil\nu_+\rceil\le 2s+\lceil\nu_+\rceil\le N$, so
\eqref{hardy.select} yields $\|\D_3^k\hd^j F\|_0\le C\|F\|_{\mathcal H^N_\nu}$.
\end{proof}

\begin{lemma}[Weighted first-order interpolation]\label{lem.interp}
Let $\nu>-1$.  Then there exists $C_\nu>0$ such that for all
$F\in\mathcal H^2_\nu(\Om)$,
\begin{equation}\label{interp.1}
  \|\hd F\|_{L^2_\nu} + \|\D_3 F\|_{L^2_{\nu+1}}
  \le C_\nu\Big(\|F\|_{L^2_\nu} + \|\hd^2 F\|_{L^2_\nu}
    + \|\D_3^2 F\|_{L^2_{\nu+2}}\Big).
\end{equation}
\end{lemma}

\begin{proof}
For the horizontal gradient $\hd F$, since $\hd\si\equiv0$ and $\T^2$ is
periodic, Plancherel's theorem on $\T^2$ and Cauchy--Schwarz give
$\|\hd F(\cdot,x_3)\|_{L^2(\T^2)}^2\le\|F(\cdot,x_3)\|_{L^2(\T^2)}\|\hd^2 F(\cdot,x_3)\|_{L^2(\T^2)}$
for every $x_3\in(-1,1)$; multiplying by $\si(x_3)^\nu$ and integrating in
$x_3$ yields $\|\hd F\|_{L^2_\nu}\le\|F\|_{L^2_\nu}^{1/2}\|\hd^2 F\|_{L^2_\nu}^{1/2}$.

For the normal derivative $\D_3 F$, fix $\delta\in(0,\frac14)$ to be chosen
shortly, and let $\chi_\delta\in C^\infty([-1,1])$ satisfy
$0\le\chi_\delta\le 1$, $\chi_\delta\equiv 1$ on $\{d\le\delta\}$, and
$\operatorname{supp}\chi_\delta\subset\{d<2\delta\}$.  Apply
Lemma~\ref{lem.hardy} to $G:=\chi_\delta\D_3 F$ with
$b=\frac{\nu+3}{2}$ (noting $b>1>\frac12$ since $\nu>-1$):
\[
  \|\si^{\frac{\nu+1}{2}}\chi_\delta\D_3 F\|_0
  \le C_\nu\Big(\|\si^{\frac{\nu+3}{2}}\chi_\delta\D_3 F\|_0
    + \|\si^{\frac{\nu+3}{2}}\chi_\delta\D_3^2 F\|_0
    + \|\si^{\frac{\nu+3}{2}}\chi_\delta'\D_3 F\|_0\Big).
\]
On $\operatorname{supp}\chi_\delta\subset\{d<2\delta\}$ we have
$\si\le 4\delta$, so
$\|\si^{\frac{\nu+3}{2}}\chi_\delta\D_3 F\|_0\le 4\delta\|\si^{\frac{\nu+1}{2}}\D_3 F\|_0$,
while $\si^{\frac{\nu+3}{2}}\le\si^{\frac{\nu+2}{2}}$ on the second term and
$\operatorname{supp}\chi_\delta'\subset\{\delta<d<2\delta\}$.  On the interior
strip $\{d>\frac{\delta}{2}\}$ where $\si\asymp_\delta 1$, standard unweighted
one-dimensional interpolation yields, for every $\eps>0$,
\[
  \|\D_3 F\|_{L^2(\{d>\delta/2\})}
  \le \eps\|\D_3^2 F\|_{L^2(\{d>\delta/2\})}
    + C_{\eps,\delta}\|F\|_{L^2(\{d>\delta/2\})}.
\]
Choosing $\delta>0$ so small that $4C_\nu\delta\le\frac14$ and combining the
boundary and interior bounds (with $\eps$ chosen small in dependence on $\delta$
and $\nu$) absorbs $\|\si^{\frac{\nu+1}{2}}\D_3 F\|_0$ into the left-hand side
and proves \eqref{interp.1}.
\end{proof}

\subsection{Anisotropic weighted \texorpdfstring{$L^\infty$}{L-infinity} embeddings and product estimates}

A key feature of the periodic slab $\Om=\T^2\times(-1,1)$ is that $L^\infty$
bounds on weighted derivatives pay only $1/2$ a power of $\si$ (in $x_3$ alone)
rather than $3/2$, which is immediately recovered by a single Hardy step.

\begin{lemma}[Weighted $L^\infty$ embedding]\label{lem.Linf}
\begin{enumerate}[label={\rm(\roman*)},leftmargin=2.2em]
  \item For every $a>0$ and $G\in C^\infty(\bar\Om)$,
    \begin{equation}\label{Linf.a}
      \|\si^a G\|_{L^\infty(\Om)}
      \le C_a\sum_{|\beta|\le 2}\Big(
        \|\si^{a+\frac12}\hd^\beta G\|_0
        + \|\si^{a+\frac12}\D_3\hd^\beta G\|_0\Big).
    \end{equation}
  \item Let $\nu>-1$ and let $M\ge 1$.  Then for every multiindex $(k_1,j_1)$
    satisfying
    \begin{equation}\label{Linf.cond}
      k_1 + j_1 + 4 + \lceil\nu_+\rceil \le M
    \end{equation}
    (in particular, for all $0\le k_1+j_1\le\lfloor M/2\rfloor$ whenever
    $M\ge 2\lceil\nu_+\rceil+7$, and for all $0\le k_1+j_1\le\lfloor N/2\rfloor$
    when $M=N-1$ and $N\ge 2\lceil\nu_+\rceil+9$), and every
    $F\in\mathcal H^M_\nu(\Om)$,
    \begin{equation}\label{Linf.HN}
      \big\|\si^{\frac{k_1}{2}}\D_3^{k_1}\hd^{j_1} F\big\|_{L^\infty(\Om)}
      \le C_{\nu,M}\,\|F\|_{\mathcal H^M_\nu}.
    \end{equation}
\end{enumerate}
\end{lemma}

\begin{proof}
For (i), by the two-dimensional Sobolev embedding $H^2(\T^2)\hookrightarrow L^\infty(\T^2)$
applied on each horizontal slice $x_3\in(-1,1)$,
\[
  \|G(\cdot,x_3)\|_{L^\infty(\T^2)}^2
  \le C\sum_{|\beta|\le 2}\|\hd^\beta G(\cdot,x_3)\|_{L^2(\T^2)}^2.
\]
For each $|\beta|\le 2$, set
$\phi_\beta(x_3):=\si(x_3)^{2a}\|\hd^\beta G(\cdot,x_3)\|_{L^2(\T^2)}^2$.
Because $a>0$, we have $\phi_\beta(\pm1)=0$.  For $x_3\in[0,1)$, integrating
$\phi_\beta'$ over $[x_3,1]$ gives
\begin{align*}
  \phi_\beta(x_3)
  &= -\int_{x_3}^1 \Big(2a\,\si^{2a-1}\si'\|\hd^\beta G\|_{L^2(\T^2)}^2
      + 2\si^{2a}\langle\hd^\beta G,\D_3\hd^\beta G\rangle_{L^2(\T^2)}\Big)\dd y\\
  &\le 4a\int_{-1}^1 \si^{2a-1}\|\hd^\beta G\|_{L^2(\T^2)}^2\dd y
      + 2\|\si^{a-\frac12}\hd^\beta G\|_0\|\si^{a+\frac12}\D_3\hd^\beta G\|_0\\
  &\le C_a\Big(\|\si^{a-\frac12}\hd^\beta G\|_0^2
      + \|\si^{a+\frac12}\D_3\hd^\beta G\|_0^2\Big),
\end{align*}
and the symmetric integration over $[-1,x_3]$ yields the identical bound for
$x_3\in(-1,0]$.  Applying Lemma~\ref{lem.hardy} to $\|\si^{a-\frac12}\hd^\beta G\|_0$
with $b=a+\frac12>\frac12$ (valid precisely because $a>0$) bounds it by
$C_a(\|\si^{a+\frac12}\hd^\beta G\|_0 + \|\si^{a+\frac12}\D_3\hd^\beta G\|_0)$,
proving \eqref{Linf.a}.

For (ii), set $s_1:=k_1+j_1$.  We distinguish two cases:
\begin{itemize}[leftmargin=1.8em]
  \item \emph{Case $k_1\ge1$.}  Apply \eqref{Linf.a} to
    $G=\D_3^{k_1}\hd^{j_1}F$ with $a=\frac{k_1}{2}\ge\frac12>0$:
    \[
      \|\si^{\frac{k_1}{2}}\D_3^{k_1}\hd^{j_1}F\|_{L^\infty}
      \le C\sum_{|\beta|\le 2}\Big(
        \|\si^{\frac{k_1+1}{2}}\D_3^{k_1}\hd^{j_1+\beta}F\|_0
        + \|\si^{\frac{k_1+1}{2}}\D_3^{k_1+1}\hd^{j_1+\beta}F\|_0\Big).
    \]
    For each term on the right, apply Lemma~\ref{lem.embed}(ii) with
    $q=\lceil\nu_+\rceil$: the weight exponent $a'=\frac{k_1+1}{2}$ and normal
    order $k'\le k_1+1$ satisfy $k'+\nu-2a'\le \nu\le q$, and the total order
    is at most $s_1+3+\lceil\nu_+\rceil < M$ by \eqref{Linf.cond}.
  \item \emph{Case $k_1=0$.}  By the three-dimensional Sobolev embedding
    $H^2(\Om)\hookrightarrow L^\infty(\Om)$,
    \[
      \|\hd^{j_1}F\|_{L^\infty(\Om)}
      \le C\sum_{r+|\beta|\le 2}\|\D_3^r\hd^{j_1+\beta}F\|_0.
    \]
    For each summand, $r\le 2$ and $r+|\beta|\le 2$.  Apply
    Lemma~\ref{lem.embed}(ii) with $a=0$ and $q=r+\lceil\nu_+\rceil$: then
    $q\ge r+\nu$, and the total order is
    $j_1+r+|\beta|+q \le j_1+2+2+\lceil\nu_+\rceil = s_1+4+\lceil\nu_+\rceil\le M$
    by \eqref{Linf.cond}.
\end{itemize}
This completes the proof of \eqref{Linf.HN}.
\end{proof}

\begin{lemma}[Using the available weight in the supremum norm]
\label{lem.weight.prod}
Let $\lambda>-1$, $\sigma=\si$, and let $e$ be a positive integer.
If $D$ has total order $p$ and normal order $k$, then
\begin{equation}
 \|\sigma^{(k+e)/2}Df\|_\infty
 \le C\|f\|_{\mathcal H^{p+3+\lceil(\lambda-e)_+\rceil}_\lambda}.
 \label{eq.weight.prod}
\end{equation}
\end{lemma}
\begin{proof}
In \eqref{Linf.a} take $a=(k+e)/2>0$. The energy terms to be
bounded have squared weight exponent $k+e+1$ and normal orders
at most $k+1$. In \eqref{hardy.select} it suffices to pay
$\lceil(\lambda-e)_+\rceil$ more normal derivatives since
$(k+1)+\lambda-(k+e+1)=\lambda-e$.
The other derivatives require at most $p+3$.
\end{proof}

\begin{lemma}[Weighted product and composition estimates]\label{lem.prod}
Let $\nu_1,\nu_2>-1$ and let $M_1,M_2,N\ge 1$ satisfy
$\lfloor N/2\rfloor + 4 + \lceil(\nu_\iota)_+\rceil \le M_\iota$ for
$\iota=1,2$ (in particular, this holds for $M_1=M_2=N$ whenever
$N\ge 2\max(\lceil(\nu_1)_+\rceil,\lceil(\nu_2)_+\rceil)+7$, and for
$M_1=M_2=N-1$ whenever
$N\ge 2\max(\lceil(\nu_1)_+\rceil,\lceil(\nu_2)_+\rceil)+9$).
\begin{enumerate}[label={\rm(\roman*)},leftmargin=2.2em]
  \item \emph{Weighted bilinear estimate:} For any multiindices
    $D_1=\D_3^{k_1}\hd^{j_1}$ and $D_2=\D_3^{k_2}\hd^{j_2}$ with
    $k_1+j_1\le M_1$, $k_2+j_2\le M_2$, and $k_1+j_1+k_2+j_2\le N$, putting
    $k:=k_1+k_2$ and $\nu:=\max(\nu_1,\nu_2)$,
    \begin{equation}\label{prod.bilin}
      \big\|\si^{\frac{k+\nu}{2}}(D_1 F_1)(D_2 F_2)\big\|_0
      \le C\,\|F_1\|_{\mathcal H^{M_1}_{\nu_1}}\|F_2\|_{\mathcal H^{M_2}_{\nu_2}}.
    \end{equation}
    In particular, $\mathcal H^M_\nu(\Om)$ is a Banach algebra for every
    $\nu>-1$ and $M\ge 2\lceil\nu_+\rceil+7$:
    \begin{equation}\label{prod.alg}
      \|F_1 F_2\|_{\mathcal H^M_\nu}
      \le C\,\|F_1\|_{\mathcal H^M_\nu}\|F_2\|_{\mathcal H^M_\nu}.
    \end{equation}
  \item \emph{Smooth composition:} Let $M\ge 2\lceil\nu_+\rceil+7$, and let
    $\Psi:\mathcal U\subset\R^d\to\R$ be smooth on an open set $\mathcal U$
    containing the range of a vector field $U\in\mathcal H^M_\nu(\Om;\R^d)$
    with $\dist(U(\bar\Om),\D\mathcal U)\ge c_0>0$.  Then for every
    $1\le k+j\le M$,
    \begin{equation}\label{comp.est}
      \big\|\si^{\frac{k+\nu}{2}}\D_3^k\hd^j\big(\Psi(U)\big)\big\|_0
      \le C\big(\|U\|_{L^\infty},c_0\big)\,P\big(\|U\|_{\mathcal H^M_\nu}\big)\|U\|_{\mathcal H^M_\nu},
    \end{equation}
    for a polynomial $P$ depending only on $M$ and $\Psi$.
\end{enumerate}
\end{lemma}

\begin{proof}
For (i), since $(k_1+j_1)+(k_2+j_2)\le N$, at least one of $k_1+j_1$ or
$k_2+j_2$ is at most $\lfloor N/2\rfloor$.  Without loss of generality assume
$k_1+j_1\le\lfloor N/2\rfloor$.  Then \eqref{Linf.cond} holds for
$(M_1,\nu_1)$, and using $\si\le1$ and $\nu\ge\nu_2$, we have
$\si^{\frac{k+\nu}{2}} = \si^{\frac{k_1}{2}}\si^{\frac{k_2+\nu}{2}}
\le \si^{\frac{k_1}{2}}\si^{\frac{k_2+\nu_2}{2}}$.  Hence H\"older's inequality
and Lemma~\ref{lem.Linf}(ii) yield
\[
  \big\|\si^{\frac{k+\nu}{2}}(D_1 F_1)(D_2 F_2)\big\|_0
  \le \big\|\si^{\frac{k_1}{2}} D_1 F_1\big\|_{L^\infty}
      \big\|\si^{\frac{k_2+\nu_2}{2}} D_2 F_2\big\|_0
  \le C\,\|F_1\|_{\mathcal H^{M_1}_{\nu_1}}\|F_2\|_{\mathcal H^{M_2}_{\nu_2}}.
\]
The symmetric bound holds when $k_2+j_2\le\lfloor N/2\rfloor$ since
$\nu\ge\nu_1$.  Summing over Leibniz splits gives \eqref{prod.alg}.

For (ii), write $\D_3^k\hd^j=D_\alpha$. Each term in the
Fa\`a di Bruno expansion of $D_\alpha(\Psi(U))$ is a multiple of
\[
 \Psi^{(r)}(U)[D_{\beta_1}U,\ldots,D_{\beta_r}U],
 \qquad \beta_1+\cdots+\beta_r=\alpha,\qquad |\beta_i|\ge1.
\]
Let $k_i$ be the normal order of $\beta_i$ and choose an index
$i_*$ of largest total order. Put that factor in $L^2_{k_{i_*}+\nu}$.
For $i\ne i_*$ the order is at most $\lfloor M/2\rfloor$, so
Lemma~\ref{lem.Linf}(ii) controls $\si^{k_i/2}D_{\beta_i}U$
in $L^\infty$. The normal orders sum to $k$, giving \eqref{comp.est}.
\end{proof}

\begin{remark}[Choice of $N$ in Theorem~\ref{thm.apriori}]\label{rem.Nchoice}
In our system \eqref{eq.h}--\eqref{eq.v}, the top-order weighted spaces have
base exponents $\nu\in\{m-1,m,m+2\}$ at order $N$, and $\nu\in\{m-1,m,m+1\}$ at
order $N-1$.  Under \eqref{N.thresh}, $N\ge 2\lceil m\rceil+11$:
\begin{enumerate}[label={\rm(\alph*)},leftmargin=2em]
  \item $N\ge 2\lceil m+2\rceil+7$ and $N\ge 2\lceil m+1\rceil+9$, so
    Lemma~\ref{lem.Linf}(ii) and Lemma~\ref{lem.prod} hold uniformly across
    $\mathcal H^N_{m-1}$, $\mathcal H^N_m$, $\mathcal H^N_{m+2}$, as well as
    across $\mathcal H^{N-1}_{m-1}$, $\mathcal H^{N-1}_m$, and
    $\mathcal H^{N-1}_{m+1}$ for products of total order up to $N$;
  \item by Lemma~\ref{lem.embed}(iii), $\mathcal H^N_m\hookrightarrow H^5(\Om)$
    (since $2\cdot 5+\lceil m\rceil\le 2\lceil m\rceil+11$) and
    $\mathcal H^N_{m+2}\hookrightarrow H^4(\Om)$ (since
    $2\cdot 4+\lceil m+2\rceil\le 2\lceil m\rceil+11$), while
    $\mathcal H^{N-1}_m\hookrightarrow H^4(\Om)$, which provides
    $W^{2,\infty}(\Om)$ bounds on $(\varphi,v,h,\mt,q,\psi,J,A,\mu)$ via
    $H^4(\Om)\hookrightarrow W^{2,\infty}(\Om)$.
\end{enumerate}
\end{remark}

\section{Alinhac Good Unknowns and Exact Symmetric Formulation}\label{sec.alinhac}

In this section we work on a time interval $[0,T]$ on which a smooth solution
$(h,v,\mt,\varphi,q,\mu)$ of \eqref{eq.h}, \eqref{eq.v}, \eqref{eq.mt},
\eqref{eq.phi}, \eqref{eq.q}, and \eqref{eq.psi.mu} satisfies the mild
nondegeneracy bound \eqref{geom.nondeg}.
Under \eqref{geom.nondeg}, we have $\frac12\le J=\D_3\varphi\le\frac32$,
$\frac12\le\psi\le\frac32$, $\frac12\le\mu\le\frac32$, $|A|+|A^{-1}|\le C$, and
by \eqref{def.psi.mu},
\begin{equation}\label{h.si.comp}
  c_1\,\si(x_3) \le h(t,x) \le c_2\,\si(x_3) \qquad\text{on }[0,T]\times\Om,
\end{equation}
for constants $0<c_1<c_2$ depending only on $\gamma$.  Consequently, the
weights $h^\alpha$ and $\si^\alpha$ in \eqref{def.EN} and \eqref{def.HN} are
equivalent for every $\alpha\in\R$.

\subsection{Exact vertical-Lagrangian Alinhac identities}

\begin{lemma}[Exact Alinhac identities]\label{lem.alinhac}
Let $\alpha=(\alpha_1,\alpha_2,k)\in\N_0^3$ with $s:=|\alpha|=k+\alpha_1+\alpha_2\ge1$,
and set $D:=D_\alpha=\D_3^k\D_1^{\alpha_1}\D_2^{\alpha_2}$.  For any smooth
scalar or vector field $F$ on $[0,T]\times\Om$, define its scalar-shift Alinhac
good unknown by
\begin{equation}\label{def.FD}
  \mathcal F_D := DF - (D\varphi)\,\D_3^\Phi F .
\end{equation}
Then the following identities hold identically on $[0,T]\times\Om$:
\begin{enumerate}[label={\rm(\roman*)},leftmargin=2.2em]
  \item \emph{Exact transport-derivative identity:}
    \begin{equation}\label{alinhac.time}
      D(\Dt F) - (D\varphi)\,\D_3^\Phi(\Dt F)
      = \Dt\mathcal F_D + \mathcal V_D\cdot\nbPhi F
        + \mathcal R_D^{\rm tr}(F),
    \end{equation}
    where the purely horizontal Leibniz commutator is
    \begin{equation}\label{def.Rtr}
      \mathcal R_D^{\rm tr}(F)
      := \sum_{0<\beta<\alpha}\binom{\alpha}{\beta}\sum_{r=1}^2
         (D_\beta v^r)\,\mathcal F_{\alpha-\beta+e_r},
    \end{equation}
    with $\mathcal F_{\alpha-\beta+e_r}
    = \D_r D_{\alpha-\beta}F - (\D_r D_{\alpha-\beta}\varphi)\D_3^\Phi F$.
  \item \emph{Spatial-gradient identity:}
    \begin{equation}\label{alinhac.space}
      D(\D_i^\Phi F) - (D\varphi)\,\D_3^\Phi(\D_i^\Phi F)
      = \D_i^\Phi\mathcal F_D + \mathcal R_{D,i}^{\rm sp}(F),
    \end{equation}
    where the remainder $\mathcal R_{D,i}^{\rm sp}(F)$ involves only the third
    row $A^3$ of $A$ and is given explicitly by
    \begin{equation}\label{def.Rsp}
      \mathcal R_{D,i}^{\rm sp}(F)
      := \sum_{0<\beta<\alpha}\binom{\alpha}{\beta}(D_\beta A^3_i)\,\D_3(D_{\alpha-\beta}F)
         + \mathcal R^{\rm low}_{A,i,D}\,\D_3 F,
    \end{equation}
    with $\mathcal R^{\rm low}_{A,i,D}:=D A^3_i + (\D_i^\Phi D\varphi)\,A^3_3$.
    Moreover, choosing any $r\in\{1,2,3\}$ with $\alpha_r\ge1$,
    \begin{equation}\label{RA.low}
      \mathcal R^{\rm low}_{A,i,D}
      = -\sum_{0<\beta\le\alpha-e_r}\binom{\alpha-e_r}{\beta}
         \Big[D_\beta(A^3_3 A^3_i)\,(D_{\alpha-\beta}J)
           + \sum_{p=1}^2 D_\beta(A^3_3 A^p_i)\,(\D_p D_{\alpha-\beta}\varphi)\Big].
    \end{equation}
  \item \emph{Adjacent-order shift identity:} Assume in addition that
    $|\alpha|\ge2$. For any coordinate direction
    $r\in\{1,2,3\}$ with $\alpha_r\ge1$, letting $D':=D_{\alpha-e_r}$ so that
    $D=\D_r D'$,
    \begin{equation}\label{alinhac.shift}
      \mathcal F_D - \D_r\mathcal F_{D'}
      = (D'\varphi)\,\D_r(\D_3^\Phi F).
    \end{equation}
\end{enumerate}
\end{lemma}

\begin{proof}
For (i), applying $\Dt=\pt+v'\cdot\hd$ to \eqref{def.FD} yields
\[
  \Dt\mathcal F_D = \Dt(DF) - (\Dt D\varphi)\,\D_3^\Phi F
  - (D\varphi)\,\Dt(\D_3^\Phi F).
\]
Expanding $D(\Dt F)=D(\pt F+v'\cdot\hd F)$ by Leibniz' rule gives
\[
  D(\Dt F) = \Dt(DF) + \sum_{r=1}^2 (Dv^r)\,\D_r F
  + \sum_{0<\beta<\alpha}\binom{\alpha}{\beta}\sum_{r=1}^2
    (D_\beta v^r)\,\D_r D_{\alpha-\beta}F.
\]
Similarly, applying $D$ to the kinematic equation $\pt\varphi+v'\cdot\hd\varphi=v^3$
yields
\[
  \Dt(D\varphi) = Dv^3 - \sum_{r=1}^2 (Dv^r)\,\D_r\varphi
  - \sum_{0<\beta<\alpha}\binom{\alpha}{\beta}\sum_{r=1}^2
    (D_\beta v^r)\,\D_r D_{\alpha-\beta}\varphi.
\]
Substituting $Dv^i=\mathcal V_D^i+(D\varphi)\D_3^\Phi v^i$ and using
$\D_r F - (\D_r\varphi)\D_3^\Phi F = \D_r^\Phi F$ ($r=1,2$), we obtain
\begin{align*}
  \sum_{r=1}^2 (Dv^r)\,\D_r F + \Big(Dv^3 - \sum_{r=1}^2(Dv^r)\,\D_r\varphi\Big)\D_3^\Phi F
  &= \sum_{r=1}^2 (Dv^r)\,\D_r^\Phi F + (Dv^3)\,\D_3^\Phi F\\
  &= \mathcal V_D\cdot\nbPhi F + (D\varphi)\,(\D_3^\Phi v^q)\,\D_q^\Phi F.
\end{align*}
Meanwhile, \eqref{comm.Dt.DPhi} gives
$(D\varphi)\Dt(\D_3^\Phi F)=(D\varphi)\D_3^\Phi(\Dt F)-(D\varphi)(\D_3^\Phi v^q)\D_q^\Phi F$.
Adding the expressions cancels $(D\varphi)(\D_3^\Phi v^q)\D_q^\Phi F$
identically and groups the intermediate Leibniz sum into
$\sum_{0<\beta<\alpha}\binom{\alpha}{\beta}\sum_{r=1}^2 (D_\beta v^r)\big(\D_r D_{\alpha-\beta}F - (\D_r D_{\alpha-\beta}\varphi)\D_3^\Phi F\big)=\mathcal R_D^{\rm tr}(F)$,
proving \eqref{alinhac.time}--\eqref{def.Rtr}.

For (ii), since $A^1_i=\delta^1_i$ and $A^2_i=\delta^2_i$ are constants,
$D_\beta A^p_i\equiv0$ whenever $p\in\{1,2\}$ and $|\beta|\ge1$.  Hence
expanding $D(\D_i^\Phi F)=D(A^p_i\D_p F)$ gives
\[
  D(\D_i^\Phi F) = \D_i^\Phi(DF) + (DA^3_i)\,\D_3 F
  + \sum_{0<\beta<\alpha}\binom{\alpha}{\beta}(D_\beta A^3_i)\,\D_3(D_{\alpha-\beta}F).
\]
Choose $r\in\{1,2,3\}$ with $\alpha_r\ge1$ and write $D=D_{\alpha-e_r}\D_r$.
Applying $D_{\alpha-e_r}$ to \eqref{kin.Ad},
$\D_r A^3_i = -A^3_3 A^p_i\D_p\D_r\varphi$, separates the top-order term
$-A^3_3 A^p_i\D_p(D\varphi)=-(\D_i^\Phi D\varphi)A^3_3$ from the lower-order
sum, yielding \eqref{RA.low} (since $\D_3 D_{\alpha-\beta}\varphi=D_{\alpha-\beta}J$).
Substituting $DA^3_i=-(\D_i^\Phi D\varphi)A^3_3+\mathcal R^{\rm low}_{A,i,D}$
into $(DA^3_i)\D_3 F$ and using $A^3_3\D_3 F=\D_3^\Phi F$ together with
$[\D_i^\Phi,\D_3^\Phi]=0$ gives
\[
  \D_i^\Phi(DF) - (\D_i^\Phi D\varphi)\,\D_3^\Phi F
  = \D_i^\Phi\big(DF - (D\varphi)\D_3^\Phi F\big) + (D\varphi)\,\D_3^\Phi(\D_i^\Phi F),
\]
which is \eqref{alinhac.space}--\eqref{def.Rsp}.

For (iii), $\D_r\mathcal F_{D'} = \D_r\big(D'F - (D'\varphi)\D_3^\Phi F\big)
= DF - (D\varphi)\D_3^\Phi F - (D'\varphi)\D_r(\D_3^\Phi F)
= \mathcal F_D - (D'\varphi)\D_r(\D_3^\Phi F)$.
\end{proof}

\subsection{The differentiated good-unknown system and tilted-surface cancellation}

Applying the operator $\mathscr D_\alpha := D_\alpha - (D_\alpha\varphi)\D_3^\Phi$
to \eqref{eq.h}, \eqref{eq.v}, and \eqref{eq.mt} removes every $(k+j+1)$-th
derivative of $\varphi$ identically.  The following proposition states the
exact differentiated system and proves the key tilted-surface acoustic
cancellation.

\begin{proposition}[Good-unknown system and tilted-surface cancellation]\label{prop.tilt}
Let $\alpha=(\alpha_1,\alpha_2,k)\in\N_0^3$ with $2\le k+j\le N$ ($j=\alpha_1+\alpha_2$),
and write $D=D_\alpha$.  Then the Alinhac good unknowns
$(\widehat{\mathcal H}_D,\mathcal V_D,\widetilde{\mathcal B}_D)$ satisfy:
\begin{subequations}\label{gu.sys}
\begin{align}
  &\Dt\widehat{\mathcal H}_D + (\gamma-1)h\,\dvPhi\mathcal V_D
    + \mathcal V_D\cdot\nbPhi h \notag\\
  &\qquad + k(\gamma-1)(\D_3 h)\Big(\dvPhi\mathcal V_{k-1,j}
    + (D_{k-1,j}\varphi)\,\D_3^\Phi(\dvPhi v)\Big)
    = \widehat{\mathfrak Q}^{(1)}_D, \label{gu.h}\\
  &\Dt\mathcal V_D^i + \D_i^\Phi\widehat{\mathcal H}_D
    - \si^2\psi^{-m}\Big((\mt\cdot\nbPhi)\widetilde{\mathcal B}_D^i
      - \mt^l\D_i^\Phi\widetilde{\mathcal B}_D^l\Big)
    = \widehat{\mathfrak Q}^{(2),i}_D, \label{gu.v}\\
  &\Dt\widetilde{\mathcal B}_D^i + (\dvPhi\mathcal V_D)\,\mt^i
    - (\mt\cdot\nbPhi)\mathcal V_D^i
    = \mathfrak Q^{(3),i}_D, \label{gu.B}
\end{align}
\end{subequations}
where (with the convention that the $k$-term in \eqref{gu.h} vanishes when
$k=0$, and $D_{k-1,j}:=D_{\alpha-e_3}$ when $k\ge1$) the remainder terms
$\widehat{\mathfrak Q}^{(1)}_D$, $\widehat{\mathfrak Q}^{(2),i}_D$, and
$\mathfrak Q^{(3),i}_D$ are determined explicitly in the proof below and
contain \emph{no} derivatives of order exceeding $k+j$.
For $k\ge1$ the expression multiplying $k(\gamma-1)\D_3 h$ in
\eqref{gu.h} satisfies the pointwise identity
\[
 \dvPhi\mathcal V_{k-1,j}
 +(D_{k-1,j}\varphi)\D_3^\Phi(\dvPhi v)
 = A_i^3\mathcal V_D^i+\sum_{r=1}^2\mathcal V_{\alpha-e_3+e_r}^r .
\]
The last sum has velocity weight $(k-1)+m=k+m-1$, the enthalpy
weight at normal order $k$.
Moreover, testing \eqref{gu.h} with $\frac{1}{\gamma-1}h^{k+m-1}J\widehat{\mathcal H}_D$
and \eqref{gu.v} with $h^{k+m}J\mathcal V_D^i$ yields the exact acoustic
cancellation identity (valid on arbitrarily curved and tilted free surfaces,
including $k=2, j=0$ where $\mathcal V_{1,0}\equiv0$):
\begin{equation}\label{tilt.cancel}
\begin{aligned}
  \int_\Om &\Big[\frac{1}{\gamma-1}h^{k+m-1}J\,\widehat{\mathcal H}_D\Big(
      (\gamma-1)h\,\dvPhi\mathcal V_D + \mathcal V_D\cdot\nbPhi h\\
    &\qquad + k(\gamma-1)(\D_3 h)\big(\dvPhi\mathcal V_{k-1,j}
      + (D_{k-1,j}\varphi)\,\D_3^\Phi(\dvPhi v)\big)\Big)
      + h^{k+m}J\,\mathcal V_D\cdot\nbPhi\widehat{\mathcal H}_D\Big]\dd x\\
  &= k\int_\Om h^{k+m-1}J\,\widehat{\mathcal H}_D\Big[
      (\D_3 h)\sum_{r=1}^2 \mathcal V_{k-1,j+e_r}^r
      - \sum_{r=1}^2(\D_r h)\,\mathcal V_D^r\Big]\dd x .
\end{aligned}
\end{equation}
In particular, when $k=0$ (purely horizontal derivatives $D=\hd^j$), the
right-hand side of \eqref{tilt.cancel} vanishes identically, and when $k\ge1$,
every index $(k-1,j+e_r)$ has total order $k+j\ge 2$ and normal order $k-1$.
\end{proposition}

\begin{proof}
For brevity denote $\mathscr D:=D-(D\varphi)\D_3^\Phi$, which satisfies the
product rule
\begin{equation}\label{D.prod}
  \mathscr D(FG) = F\,\mathscr D G + G\,\mathscr D F
  + \sum_{0<\beta<\alpha}\binom{\alpha}{\beta}(D_\beta F)(D_{\alpha-\beta}G).
\end{equation}

\emph{Step 1 (Derivation of \eqref{gu.h}).}
Applying $\mathscr D$ to $\Dt h + (\gamma-1)h\dvPhi v = 0$ via
\eqref{alinhac.time} and \eqref{D.prod} gives
\begin{align*}
  \Dt\mathcal H_D + \mathcal V_D\cdot\nbPhi h + \mathcal R_D^{\rm tr}(h)
  &+ (\gamma-1)h\,\mathscr D(\dvPhi v) + (\gamma-1)\mathcal H_D\,\dvPhi v\\
  &+ k(\gamma-1)(\D_3 h)\,D_{k-1,j}(\dvPhi v)\\
  &+ (\gamma-1)\sum_{r=1}^2 \alpha_r(\D_r h)\,D_{\alpha-e_r}(\dvPhi v)\\
  &+ (\gamma-1)\sum_{2\le|\beta|\le|\alpha|-1}\binom{\alpha}{\beta}
     (D_\beta h)\,D_{\alpha-\beta}(\dvPhi v) = 0.
\end{align*}
By \eqref{alinhac.space},
$\mathscr D(\dvPhi v)=\dvPhi\mathcal V_D+\mathcal R_{D,i}^{\rm sp}(v^i)$, and
for $k\ge1$,
$D_{k-1,j}(\dvPhi v)=\dvPhi\mathcal V_{k-1,j}+(D_{k-1,j}\varphi)\D_3^\Phi(\dvPhi v)
+\mathcal R_{k-1,j,i}^{\rm sp}(v^i)$ (when $k=2,j=0$, $\mathcal V_{1,0}\equiv0$
and $\mathcal R_{1,0,i}^{\rm sp}(v^i)\equiv0$, so the identity holds verbatim).
Next, applying \eqref{alinhac.time} to $\si(x_3)$ (using $\Dt\si\equiv0$ and
$\hd\si\equiv0$) gives
\begin{equation}\label{Dt.Ssi}
  \Dt\mathcal S_{\si,D} = -\mathcal V_D\cdot\nbPhi\si - \mathcal R_D^{\rm tr}(\si),
  \qquad
  \mathcal R_D^{\rm tr}(\si)
  = -\sum_{0<\beta<\alpha}\binom{\alpha}{\beta}\sum_{r=1}^2
     (D_\beta v^r)(\D_r D_{\alpha-\beta}\varphi)\,\D_3^\Phi\si .
\end{equation}
Differentiating \eqref{def.Hhat} along $\Dt$ therefore produces \eqref{gu.h}
with
\begin{equation}\label{def.Q1}
\begin{aligned}
  \widehat{\mathfrak Q}^{(1)}_D
  := &-\mathcal R_D^{\rm tr}(h) - (\gamma-1)\mathcal H_D\,\dvPhi v
      - (\gamma-1)h\,\mathcal R_{D,i}^{\rm sp}(v^i)
      - k(\gamma-1)(\D_3 h)\,\mathcal R_{k-1,j,i}^{\rm sp}(v^i)\\
     &- (\gamma-1)\sum_{r=1}^2\alpha_r(\D_r h)\,D_{\alpha-e_r}(\dvPhi v)
      - (\gamma-1)\sum_{2\le|\beta|\le|\alpha|-1}\binom{\alpha}{\beta}
        (D_\beta h)\,D_{\alpha-\beta}(\dvPhi v)\\
     &+ \Big(\frac{m}{2}+1\Big)\si\,\Dt\big(\psi^{-m}|\mt|^2\big)\,\mathcal S_{\si,D}
      - \Big(\frac{m}{2}+1\Big)\si\psi^{-m}|\mt|^2\big(\mathcal V_D\cdot\nbPhi\si
        + \mathcal R_D^{\rm tr}(\si)\big).
\end{aligned}
\end{equation}

\emph{Step 2 (Derivation of \eqref{gu.v} and \eqref{gu.B}).}
Applying $\mathscr D$ to \eqref{eq.v} via \eqref{alinhac.time},
\eqref{alinhac.space}, and \eqref{D.prod}, the only term involving an
order-$(k+j+1)$ derivative of $\varphi$ is
$(\frac{m}{2}+1)\si\psi^{-m}|\mt|^2\D_i^\Phi\mathcal S_{\si,D}$, which is
absorbed exactly into $\D_i^\Phi\widehat{\mathcal H}_D$ by \eqref{def.Hhat}:
\[
  \D_i^\Phi\mathcal H_D
  + \Big(\frac{m}{2}+1\Big)\si\psi^{-m}|\mt|^2\,\D_i^\Phi\mathcal S_{\si,D}
  = \D_i^\Phi\widehat{\mathcal H}_D
    - \Big(\frac{m}{2}+1\Big)\D_i^\Phi\big(\si\psi^{-m}|\mt|^2\big)\,\mathcal S_{\si,D}.
\]
Furthermore, applying $\mathscr D$ to $(m+1)\si\psi=h$ expresses
$\si\,\mathscr D(\psi^{-m})$ purely in terms of order $\le k+j$ quantities:
\begin{equation}\label{Dpsi.good}
\begin{aligned}
  \si\,\mathscr D(\psi^{-m})
  &= -m\psi^{-m-1}\Big[\frac{1}{m+1}\mathcal H_D - \psi\,\mathcal S_{\si,D}
      - \sum_{0<\beta<\alpha}\binom{\alpha}{\beta}(D_\beta\si)(D_{\alpha-\beta}\psi)\Big]\\
  &\quad + \si\,\mathcal R_{\psi^{-m},D}^{\rm low},
\end{aligned}
\end{equation}
where $\mathcal R_{\psi^{-m},D}^{\rm low}:=D(\psi^{-m})+m\psi^{-m-1}D\psi$ is a
Fa\`a di Bruno polynomial in $D_\beta\psi$ with $1\le|\beta|\le k+j-1$ (and in
the sum above only $\beta=e_3$ and $\beta=2e_3$ are nonzero because
$\si=1-x_3^2$).  Collecting all remaining terms yields \eqref{gu.v} with
\begin{equation}\label{def.Q2}
\begin{aligned}
  \widehat{\mathfrak Q}^{(2),i}_D
  := &-\mathcal V_D\cdot\nbPhi v^i - \mathcal R_D^{\rm tr}(v^i)
      - \mathcal R_{D,i}^{\rm sp}(h)
      + \si^2\psi^{-m}\mt^l\Big(\mathcal R_{D,l}^{\rm sp}(\mt^i)
        - \mathcal R_{D,i}^{\rm sp}(\mt^l)\Big)\\
     &+ \Big(\frac{m}{2}+1\Big)\D_i^\Phi\big(\si\psi^{-m}|\mt|^2\big)\,\mathcal S_{\si,D}
      - \Big(\frac{m}{2}+1\Big)\si\psi^{-m}|\mt|^2\,\mathcal R_{D,i}^{\rm sp}(\si)\\
     &+ \Big[\psi^{-m}\mathscr D(\si^2\mt^l) + \si\mt^l\cdot\si\,\mathscr D(\psi^{-m})
        + \sum_{0<\beta<\alpha}\binom{\alpha}{\beta}D_\beta(\psi^{-m})D_{\alpha-\beta}(\si^2\mt^l)\Big]\\
     &\qquad\times (\D_l^\Phi\mt^i - \D_i^\Phi\mt^l)
      + \sum_{0<\beta<\alpha}\binom{\alpha}{\beta}
        D_\beta(\si^2\psi^{-m}\mt^l)\,D_{\alpha-\beta}(\D_l^\Phi\mt^i - \D_i^\Phi\mt^l)\\
     &- \mathscr D(\si^2 q\,\mt^i)
      - \Big(\frac{m}{2}+1\Big)(\D_i^\Phi\si)\Big[|\mt|^2\,\si\,\mathscr D(\psi^{-m})
        + \psi^{-m}\mathscr D(\si|\mt|^2)\\
     &\qquad\qquad\qquad\qquad\qquad\qquad\qquad\quad
        + \sum_{0<\beta<\alpha}\binom{\alpha}{\beta}D_\beta(\psi^{-m})D_{\alpha-\beta}(\si|\mt|^2)\Big]\\
     &- \Big(\frac{m}{2}+1\Big)\sum_{0<\beta<\alpha}\binom{\alpha}{\beta}
        D_\beta(\si\psi^{-m}|\mt|^2)\,D_{\alpha-\beta}(\D_i^\Phi\si).
\end{aligned}
\end{equation}
Similarly, applying $\mathscr D$ to \eqref{eq.mt} gives \eqref{gu.B} with
\begin{equation}\label{def.Q3}
\begin{aligned}
  \mathfrak Q^{(3),i}_D
  := &-\mathcal V_D\cdot\nbPhi\mt^i - \mathcal R_D^{\rm tr}(\mt^i)
      - \widetilde{\mathcal B}_D^i\,\dvPhi v
      + \widetilde{\mathcal B}_D^l\,\D_l^\Phi v^i
      - \mt^i\mathcal R_{D,l}^{\rm sp}(v^l)
      + \mt^l\mathcal R_{D,l}^{\rm sp}(v^i)\\
     &- \sum_{0<\beta<\alpha}\binom{\alpha}{\beta}\Big(
        (D_\beta\mt^i)\,D_{\alpha-\beta}(\dvPhi v)
        - (D_\beta\mt^l)\,D_{\alpha-\beta}(\D_l^\Phi v^i)\Big).
\end{aligned}
\end{equation}

\emph{Step 3 (Proof of the tilted-surface cancellation \eqref{tilt.cancel}).}
Because $J\D_i^\Phi F = \D_p(a^p_i F)$ by the Piola identity $\D_p a^p_i=0$,
and because $h^{k+m}|_{\Ga}=0$ (as $k\ge0$ and $m=(\gamma-1)^{-1}>0$),
integration by parts on $\Om$ leaves no boundary term on $\Ga_\pm$:
\begin{align*}
  \int_\Om h^{k+m}J\,\mathcal V_D\cdot\nbPhi\widehat{\mathcal H}_D\dd x
  &= -\int_\Om h^{k+m}J\,(\dvPhi\mathcal V_D)\,\widehat{\mathcal H}_D\dd x\\
  &\quad - (k+m)\int_\Om h^{k+m-1}J\,(\mathcal V_D\cdot\nbPhi h)\,\widehat{\mathcal H}_D\dd x .
\end{align*}
Since $\frac{1}{\gamma-1}=m$, adding this to the first integral on the
left-hand side of \eqref{tilt.cancel} cancels the top-order divergence term
$\int h^{k+m}J(\dvPhi\mathcal V_D)\widehat{\mathcal H}_D\dd x$ identically, and
combines the two $\mathcal V_D\cdot\nbPhi h$ terms with net coefficient
$m-(k+m)=-k$:
\[
  \text{LHS of \eqref{tilt.cancel}}
  = k\int_\Om h^{k+m-1}J\,\widehat{\mathcal H}_D\Big(
      (\D_3 h)\big(\dvPhi\mathcal V_{k-1,j} + (D_{k-1,j}\varphi)\D_3^\Phi(\dvPhi v)\big)
      - \mathcal V_D\cdot\nbPhi h\Big)\dd x .
\]
For $k=0$ this vanishes identically.  For $k\ge1$, recall from \eqref{def.AJ}
that $A^r_i=\delta^r_i$ for $r=1,2$, so
$\nbPhi h = (\D_3 h)A^3 + \sum_{r=1}^2 (\D_r h)e_r$ and
$\dvPhi\mathcal V_{k-1,j} = A^3_i\D_3\mathcal V_{k-1,j}^i
+ \sum_{r=1}^2 \D_r\mathcal V_{k-1,j}^r$.
By Lemma~\ref{lem.alinhac}(iii) (\eqref{alinhac.shift}),
\[
  \D_3\mathcal V_{k-1,j}^i - \mathcal V_D^i
  = -(D_{k-1,j}\varphi)\,\D_3(\D_3^\Phi v^i),
  \qquad
  \D_r\mathcal V_{k-1,j}^r
  = \mathcal V_{k-1,j+e_r}^r - (D_{k-1,j}\varphi)\,\D_r(\D_3^\Phi v^r).
\]
Contract these relations with the third row of $A$ and the two
constant horizontal rows, respectively. The terms differentiating
$\D_3^\Phi v$ sum to
$-(D_{k-1,j}\varphi)\D_i^\Phi(\D_3^\Phi v^i)$.
Since $[\D_i^\Phi,\D_3^\Phi]=0$, this proves the stated pointwise
identity, including when $k=2,j=0$. In the preceding integral the
term $(\D_3 h)A_i^3\mathcal V_D^i$ thus cancels pointwise.
The two horizontal sums give \eqref{tilt.cancel}.
\end{proof}

\begin{remark}[Structural consequences of \eqref{tilt.cancel}]\label{rem.tilt}
Notice two structural consequences of \eqref{tilt.cancel}:
\begin{enumerate}[label={\rm(\alph*)},leftmargin=2em]
  \item Every $k$-th normal derivative $\D_3^k v$ multiplying $\D_3 h$ cancels
    identically for any slope $\hd\varphi$, regardless of the tilt of $\Ga(t)$.
    The first term on the right-hand side carries only $k-1$ normal derivatives
    ($\mathcal V_{k-1,j+e_r}$), and splitting
    $h^{k+m-1}=h^{\frac{(k-1)+m}{2}}\cdot h^{\frac{k+m-1}{2}}$ matches the
    energy weights of $\mathcal V_{k-1,j+e_r}$ and $\widehat{\mathcal H}_D$
    with zero weight loss.
  \item In the second term, because $\hd\si\equiv0$ and $h=(m+1)\si\psi$, the
    horizontal derivative $\D_r h = (m+1)\si\D_r\psi = O(h)$ vanishes linearly
    at $\Ga$; thus
    $h^{k+m-1}|\D_r h|\lesssim h^{k+m}=h^{\frac{k+m}{2}}h^{\frac{k+m-1}{2}}h^{\frac12}$
    has an extra $h^{1/2}$ to spare against $\mathcal V_D$ and
    $\widehat{\mathcal H}_D$.
\end{enumerate}
\end{remark}

\subsection{Elliptic-in-\texorpdfstring{$x_3$}{x3} recovery and equivalence of \texorpdfstring{$\mathscr E_N$}{E\_N} with weighted Sobolev norms}

The normal good unknown $\mathcal H_{k+1,\gamma'}$ controls a
first-order expression in $D_\gamma\psi$. The estimate below upgrades
$(\psi-1,J-1,A-\mathrm{Id})$ from $\mathcal H^{N-1}_{m+1}$ to
$\mathcal H^{N-1}_m$ without increasing the differential order.

\begin{lemma}[Exact elliptic-in-$x_3$ weighted recovery]\label{lem.elliptic}
Let $\ell>0$ and let $U\in C^1(\bar\Om)$.  Then with $\si(x_3)=1-x_3^2$, the
exact identity
\begin{equation}\label{ell.x3.id}
  \int_\Om \si^\ell\big|\si\,\D_3 U + (\ell+1)(\D_3\si)\,U\big|^2\dd x
  = \int_\Om \si^{\ell+2}|\D_3 U|^2\dd x
    + 2(\ell+1)\int_\Om \si^{\ell+1}|U|^2\dd x
\end{equation}
holds, and consequently
\begin{equation}\label{ell.x3.est}
  \|\si^{\frac{\ell}{2}} U\|_0 + \|\si^{\frac{\ell+2}{2}}\D_3 U\|_0
  \le C_\ell\,\big\|\si^{\frac{\ell}{2}}\big(\si\,\D_3 U + (\ell+1)(\D_3\si)\,U\big)\big\|_0 .
\end{equation}
\end{lemma}

\begin{proof}
Expanding the square on the left-hand side of \eqref{ell.x3.id} gives
\[
  \si^\ell\big|\si\,\D_3 U + (\ell+1)(\D_3\si)\,U\big|^2
  = \si^{\ell+2}|\D_3 U|^2 + (\ell+1)^2\si^\ell(\D_3\si)^2|U|^2
    + (\ell+1)\si^{\ell+1}(\D_3\si)\,\D_3(|U|^2).
\]
Since $\ell+1>1$, we have $\si^{\ell+1}|_{\Ga_\pm}=0$, so integrating the last term
by parts in $x_3\in(-1,1)$ leaves no boundary contribution:
\[
  \int_\Om (\ell+1)\si^{\ell+1}(\D_3\si)\,\D_3(|U|^2)\dd x
  = -(\ell+1)^2\int_\Om \si^\ell(\D_3\si)^2|U|^2\dd x
    - (\ell+1)\int_\Om \si^{\ell+1}(\D_3^2\si)|U|^2\dd x .
\]
Because $\D_3^2\si=-2$ identically, the $(\ell+1)^2\si^\ell(\D_3\si)^2|U|^2$ terms
cancel identically and yield \eqref{ell.x3.id}.  Finally, applying
Lemma~\ref{lem.hardy} to $U$ with $b=\frac{\ell+2}{2}>1>\frac12$ and noting
$\si^{\frac{\ell+2}{2}}\le\si^{\frac{\ell+1}{2}}$ gives
\[
  \|\si^{\frac{\ell}{2}} U\|_0
  \le C_\ell\big(\|\si^{\frac{\ell+2}{2}} U\|_0 + \|\si^{\frac{\ell+2}{2}}\D_3 U\|_0\big)
  \le C_\ell\big(\|\si^{\frac{\ell+1}{2}} U\|_0 + \|\si^{\frac{\ell+2}{2}}\D_3 U\|_0\big),
\]
which together with \eqref{ell.x3.id} proves \eqref{ell.x3.est}.
\end{proof}

We now show that $\mathscr E_N(t)$ controls all weighted Sobolev norms of the
solution non-circularly, including the upgraded $\mathcal H^{N-1}_m$ regularity
of $(\psi-1,J-1,A-\mathrm{Id},\D_3 h)$.

\begin{proposition}[Norm equivalence and non-circular recovery]\label{prop.equiv}
Let $N\ge 2\lceil m\rceil+11$.  There exists a small constant
$\delta_0=\delta_0(\gamma,N)\in(0,\frac12]$ such that if a smooth solution
$(h,v,\mt,\varphi,q,\mu)$ satisfies \eqref{geom.nondeg} and the higher-order
smallness of the vertical displacement
\begin{equation}\label{phi.small}
  \mathcal I_{\ge2}(t)
  := \Big(\sum_{2\le k+j\le N}
     \big\|\si^{\frac{k+m}{2}}\D_3^k\hd^j\varphi(t)\big\|_0^2\Big)^{1/2}
  \le \delta_0
\end{equation}
at time $t\in[0,T]$ (note that $\mathcal I_{\ge2}(0)=0$ identically since
$\varphi(0,x)=x_3$), then there exist a constant $C=C(\gamma,N)>0$ and
polynomials $P,P_1$ (independent of the solution and $T$) such that:
\begin{enumerate}[label={\rm(\roman*)},leftmargin=2.2em]
  \item \emph{Direct linear recovery:}
    \begin{equation}\label{equiv.raw}
      \|\varphi-x_3\|_{\mathcal H^N_m}^2 + \|v\|_{\mathcal H^N_m}^2
      + \|\mt\|_{\mathcal H^N_{m+2}}^2 + \|q\|_{\mathcal H^N_{m+2}}^2
      + \|\mu-1\|_{\mathcal H^{N-1}_m}^2
      \le C\,\mathscr E_N(t).
    \end{equation}
  \item \emph{Enthalpy and upgraded geometric recovery:}
    \begin{equation}\label{equiv.AJ}
      \|h\|_{\mathcal H^{N-1}_{m-1}} + \|\D_3 h\|_{\mathcal H^{N-1}_m}
      + \|\psi-1\|_{\mathcal H^{N-1}_m} + \|J-1\|_{\mathcal H^{N-1}_m}
      + \|A-\mathrm{Id}\|_{\mathcal H^{N-1}_m}
      \le C\,P\big(\mathscr E_N(t)\big).
    \end{equation}
  \item \emph{Unweighted Sobolev bounds:}
    \begin{equation}\label{equiv.unw}
      \begin{aligned}
        &\|\varphi-x_3\|_{H^5(\Om)} + \|v\|_{H^5(\Om)}
         + \|h\|_{H^4(\Om)} + \|\mt\|_{H^4(\Om)} + \|q\|_{H^4(\Om)}\\
        &\qquad + \|\psi\|_{H^4(\Om)} + \|J\|_{H^4(\Om)}
         + \|A\|_{H^4(\Om)} + \|\mu\|_{H^4(\Om)}
         \le C\,P_1\big(\mathscr E_N(t)\big).
      \end{aligned}
    \end{equation}
\end{enumerate}
\end{proposition}

\begin{proof}
\emph{Step 1 (Proof of \eqref{equiv.raw}).}
By \eqref{geom.nondeg} and \eqref{h.si.comp}, $h\asymp\si$, $J\asymp1$, and
$\psi\asymp1$, so the last two sums of \eqref{def.EN} immediately yield
\begin{equation}\label{direct.phi.q.mu}
  \|\varphi-x_3\|_{\mathcal H^N_m}^2 + \|q\|_{\mathcal H^N_{m+2}}^2
  + \|\mu-1\|_{\mathcal H^{N-1}_m}^2 \le C\,\mathscr E_N(t).
\end{equation}
Next, we recover $\|v\|_{\mathcal H^N_m}$ non-circularly.  At $|\alpha|=0$,
$\|v\|_{L^2_m}\le C\mathscr E_N^{1/2}$.  For every $2\le k+j\le N$,
\eqref{def.GU} gives $Dv^i = \mathcal V_D^i + (D\varphi)\D_3^\Phi v^i$, so
multiplying by $\si^{\frac{k+m}{2}}$ and summing over $2\le k+j\le N$ yields
\[
  \Big(\sum_{2\le k+j\le N}\|Dv\|_{L^2_{k+m}}^2\Big)^{1/2}
  \le C\,\mathscr E_N^{1/2} + \|\D_3^\Phi v\|_{L^\infty(\Om)}\,\mathcal I_{\ge2}(t).
\]
By Lemma~\ref{lem.interp} (\eqref{interp.1}) with $\nu=m$, the first-order
terms ($k+j=1$) are bounded by
$C(\|v\|_{L^2_m}+\|\hd^2 v\|_{L^2_m}+\|\D_3^2 v\|_{L^2_{m+2}})$, hence
\[
  \|v\|_{\mathcal H^N_m}
  \le C_1\,\mathscr E_N^{1/2} + C_1\,\|\D_3^\Phi v\|_{L^\infty(\Om)}\,\mathcal I_{\ge2}(t).
\]
By \eqref{geom.nondeg}, $H^2(\Om)\hookrightarrow L^\infty(\Om)$, and
Lemma~\ref{lem.embed}(iii) (since $2\cdot 3+\lceil m\rceil\le N$), we have
$\|\D_3^\Phi v\|_{L^\infty}\le C_2\|v\|_{H^3}\le C_2\|v\|_{\mathcal H^N_m}$.
Choosing $\delta_0\le(2C_1C_2)^{-1}$ in \eqref{phi.small} absorbs
$C_1C_2\delta_0\|v\|_{\mathcal H^N_m}\le\frac12\|v\|_{\mathcal H^N_m}$ into the
left-hand side and gives $\|v\|_{\mathcal H^N_m}\le 2C_1\mathscr E_N^{1/2}$.

The identical argument recovers $\|\mt\|_{\mathcal H^N_{m+2}}$: for
$2\le k+j\le N$, using $\si^{\frac{k+m+2}{2}}\le\si^{\frac{k+m}{2}}$,
\[
  \|D\mt\|_{L^2_{k+m+2}}
  \le \|\widetilde{\mathcal B}_D\|_{L^2_{k+m+2}}
    + \|\D_3^\Phi\mt\|_{L^\infty}\,\|D\varphi\|_{L^2_{k+m}},
\]
combining with $|\alpha|=0$, Lemma~\ref{lem.interp} ($\nu=m+2$), and
$\|\D_3^\Phi\mt\|_{L^\infty}\le C_3\|\mt\|_{H^3}\le C_3\|\mt\|_{\mathcal H^N_{m+2}}$
(since $2\cdot 3+\lceil m+2\rceil\le N$), and taking
$\delta_0\le(2C_1C_3)^{-1}$ yields $\|\mt\|_{\mathcal H^N_{m+2}}\le 2C_1\mathscr E_N^{1/2}$.
This proves \eqref{equiv.raw}.

\emph{Step 2 (Preliminary $\mathcal H^{N-1}_{m+1}$ bounds and recovery of $\|h\|_{\mathcal H^{N-1}_{m-1}}$).}
Since $J-1=\D_3(\varphi-x_3)$, every multiindex with $0\le k+j\le N-1$ gives
$\|\si^{\frac{k+m+1}{2}}\D_3^k\hd^j(J-1)\|_0 = \|\si^{\frac{(k+1)+m}{2}}\D_3^{k+1}\hd^j(\varphi-x_3)\|_0$,
whence $\|J-1\|_{\mathcal H^{N-1}_{m+1}}\le \|\varphi-x_3\|_{\mathcal H^N_m}\le C\mathscr E_N^{1/2}$.
Because $\psi=(\mu/J)^{1/m}$ with $\mu-1\in\mathcal H^{N-1}_m\hookrightarrow\mathcal H^{N-1}_{m+1}$
and $N-1\ge 2\lceil m+1\rceil+7$, Lemma~\ref{lem.prod}(ii) gives
$\|\psi-1\|_{\mathcal H^{N-1}_{m+1}}\le C P(\mathscr E_N)$.  By one-step Hardy
descent (Lemma~\ref{lem.embed}(i)), we immediately obtain the order-$(N-2)$
bound
\begin{equation}\label{psi.J.Nm2}
  \|\psi-1\|_{\mathcal H^{N-2}_m} + \|J-1\|_{\mathcal H^{N-2}_m}
  \le C\,P(\mathscr E_N),
\end{equation}
and by Lemma~\ref{lem.embed}(iii) (since $2\cdot 3+\lceil m+1\rceil\le N-1$),
$\|\psi\|_{H^3}+\|J\|_{H^3}\le C P(\mathscr E_N)$, hence
$\|\nb\psi\|_{L^\infty}\le C P(\mathscr E_N)$.

For $\|h\|_{\mathcal H^{N-1}_{m-1}}$, note that by \eqref{def.Hhat} and
\eqref{equiv.raw}, for every $2\le k+j\le N$,
\begin{equation}\label{HD.from.Hhat}
  \|\mathcal H_D\|_{L^2_{k+m-1}}
  \le \|\widehat{\mathcal H}_D\|_{L^2_{k+m-1}}
    + C\|\mt\|_{L^\infty}^2\,\|\si\,\mathcal S_{\si,D}\|_{L^2_{k+m-1}}
  \le C\,P(\mathscr E_N),
\end{equation}
because $\|\mt\|_{L^\infty}\le C\|\mt\|_{\mathcal H^N_{m+2}}\le C\mathscr E_N^{1/2}$
and $\|\si\,\mathcal S_{\si,D}\|_{L^2_{k+m-1}}=\|\mathcal S_{\si,D}\|_{L^2_{k+m+1}}
\le C(1+\|D\varphi\|_{L^2_{k+m}})\le C(1+\mathscr E_N^{1/2})$.
For $2\le k+j\le N-1$ set $b=(k+m+1)/2$. Since
$b-1/2=(k+m)/2>0$ even when $k=0$ and $0<m\le1$, Lemma~\ref{lem.hardy}
yields
\[
  \|D\varphi\|_{L^2_{k+m-1}}
  \le C\big(\|D\varphi\|_{L^2_{k+m+1}} + \|\D_3 D\varphi\|_{L^2_{k+m+1}}\big)
  \le C\,\mathcal I_{\ge2}(t),
\]
since both $D\varphi$ and $\D_3 D\varphi$ have derivative order in $[2,N]$.
Summing $Dh=\mathcal H_D+(D\varphi)\D_3^\Phi h$ over $2\le k+j\le N-1$, adding
$|\alpha|=0$ and Lemma~\ref{lem.interp} ($\nu=m-1$), and absorbing
$C_1C_4\delta_0\|h\|_{\mathcal H^{N-1}_{m-1}}\le\frac12\|h\|_{\mathcal H^{N-1}_{m-1}}$
via $\|\D_3^\Phi h\|_{L^\infty}\le C_4\|h\|_{H^3}\le C_4\|h\|_{\mathcal H^{N-1}_{m-1}}$
gives $\|h\|_{\mathcal H^{N-1}_{m-1}}\le C P(\mathscr E_N)$.

\emph{Step 3 (Elliptic-in-$x_3$ upgrade of $(\psi,J,A,\D_3 h)$ to $\mathcal H^{N-1}_m$).}
In view of \eqref{psi.J.Nm2}, to bound $\|\psi-1\|_{\mathcal H^{N-1}_m}$ it
suffices to bound $\|D_\gamma\psi\|_{L^2_{k+m}}$ for every multiindex
$\gamma=(\gamma_1,\gamma_2,k)$ of top order $|\gamma|=k+|\gamma'|=N-1$.  Set
$U_\gamma:=D_\gamma\psi$ and consider $\mathcal H_{k+1,\gamma'}$, which has
order $N$ and satisfies $\|\mathcal H_{k+1,\gamma'}\|_{L^2_{k+m}}\le C P(\mathscr E_N)$
by \eqref{HD.from.Hhat}.  Expanding
$\mathcal H_{k+1,\gamma'}=D_{k+1,\gamma'}h - (D_{k+1,\gamma'}\varphi)\D_3^\Phi h$
using $h=(m+1)\si\psi$, $D_{k+1,\gamma'}\varphi=D_\gamma J$, and
$\D_3 h = (m+1)(\D_3\si)\psi + (m+1)\si\D_3\psi$ gives
\begin{align*}
  \mathcal H_{k+1,\gamma'}
  &= (m+1)\si\,\D_3 U_\gamma + (m+1)(k+1)(\D_3\si)\,U_\gamma
     + (m+1)\binom{k+1}{2}(\D_3^2\si)\,D_{k-1,\gamma'}\psi\\
  &\quad - (m+1)(\D_3\si)\,\psi J^{-1}(D_\gamma J)
     - (m+1)\si\,J^{-1}(\D_3\psi)(D_\gamma J).
\end{align*}
Since $J=\psi^{-m}\mu$, Fa\`a di Bruno's formula gives
\[
  D_\gamma J = -m\psi^{-m-1}\mu\,U_\gamma + \psi^{-m}D_\gamma\mu
  + \mathcal R^{\rm low}_{\psi,\mu,\gamma},
\]
where $\mathcal R^{\rm low}_{\psi,\mu,\gamma}$ is a sum of products of
derivatives of $(\psi,\mu)$ of orders $\le N-2$ (total order $N-1$).  Because
$\psi J^{-1}(-m\psi^{-m-1}\mu)=-m$, substituting this into
$\mathcal H_{k+1,\gamma'}$ yields
\begin{equation}\label{ell.Ugamma}
  (m+1)\Big[\si\,\D_3 U_\gamma + (k+m+1)(\D_3\si)\,U_\gamma\Big]
  = \mathcal H_{k+1,\gamma'} + \mathfrak E_\gamma,
\end{equation}
where
\begin{align*}
  \mathfrak E_\gamma
  := &-(m+1)\binom{k+1}{2}(\D_3^2\si)\,D_{k-1,\gamma'}\psi
      + (m+1)(\D_3\si)\,\psi J^{-1}\big(\psi^{-m}D_\gamma\mu
        + \mathcal R^{\rm low}_{\psi,\mu,\gamma}\big)\\
     &+ (m+1)\si\,J^{-1}(\D_3\psi)(D_\gamma J).
\end{align*}
Every term in $\mathfrak E_\gamma$ is bounded in $L^2_{k+m}$ by $C P(\mathscr E_N)$:
\begin{itemize}[leftmargin=1.8em]
  \item $D_{k-1,\gamma'}\psi$ (when $k\ge1$) has order $N-2$ and normal order
    $k-1$, so its $L^2_{k+m}$ norm is bounded by $\|\psi-1\|_{\mathcal H^{N-2}_m}$;
  \item $D_\gamma\mu$ is bounded in $L^2_{k+m}$ directly by
    $\|\mu-1\|_{\mathcal H^{N-1}_m}\le C\mathscr E_N^{1/2}$;
  \item In $\mathcal R^{\rm low}_{\psi,\mu,\gamma}$ place the largest
    derivative in weighted $L^2$ and the others in weighted $L^\infty$
    as in Lemma~\ref{lem.prod}. Each derivative has order at most
    $N-2$, and the smaller orders satisfy
    $\lfloor(N-1)/2\rfloor+4+\lceil m\rceil\le N-2$.
    Thus \eqref{psi.J.Nm2} and the bound on $\mu-1$ suffice.
  \item For the last term, $0<\si\le1$ gives
    \[
     \|\si J^{-1}(\D_3\psi)D_\gamma J\|_{L^2_{k+m}}
       \le C\|\D_3\psi\|_\infty\|D_\gamma J\|_{L^2_{k+m+1}}
       \le C P(\mathscr E_N).
    \]
    Only the preliminary weight of $J$ is used here.
\end{itemize}
Applying Lemma~\ref{lem.elliptic} (\eqref{ell.x3.est}) with $\ell=k+m>0$ to
\eqref{ell.Ugamma} therefore gives
\[
  \|D_\gamma\psi\|_{L^2_{k+m}} + \|\D_3 D_\gamma\psi\|_{L^2_{k+m+2}}
  \le C\,P(\mathscr E_N)
  \qquad\text{for all }|\gamma|=N-1.
\]
Combining with \eqref{psi.J.Nm2} proves $\|\psi-1\|_{\mathcal H^{N-1}_m}\le C P(\mathscr E_N)$.
Since $J=\psi^{-m}\mu$, $A^3_3=J^{-1}$, $A^3_r=-J^{-1}\D_r(\varphi-x_3)$
($r=1,2$), and $\|\hd(\varphi-x_3)\|_{\mathcal H^{N-1}_m}\le \|\varphi-x_3\|_{\mathcal H^N_m}$,
the Banach algebra and composition properties of $\mathcal H^{N-1}_m$
(Lemma~\ref{lem.prod}) immediately yield
$\|J-1\|_{\mathcal H^{N-1}_m}+\|A-\mathrm{Id}\|_{\mathcal H^{N-1}_m}\le C P(\mathscr E_N)$.
Finally, for every $0\le|\gamma|\le N-1$,
$\D_3(D_\gamma h)=\mathcal H_{k+1,\gamma'}+(D_\gamma J)\D_3^\Phi h$ (for
$|\gamma|\ge1$, and $\D_3 h=(m+1)(\D_3\si)\psi+(m+1)\si\D_3\psi$ for
$|\gamma|=0$) gives $\|\D_3 h\|_{\mathcal H^{N-1}_m}\le C P(\mathscr E_N)$,
completing the proof of \eqref{equiv.AJ}.

\emph{Step 4 (Unweighted bounds \eqref{equiv.unw}).}
Under \eqref{N.thresh}, Lemma~\ref{lem.embed}(iii) yields
$\mathcal H^N_m\hookrightarrow H^5(\Om)$ ($2\cdot 5+\lceil m\rceil\le N$),
$\mathcal H^N_{m+2}\hookrightarrow H^4(\Om)$ ($2\cdot 4+\lceil m+2\rceil\le N$),
$\mathcal H^{N-1}_{m-1}\hookrightarrow H^4(\Om)$ ($2\cdot 4+\lceil(m-1)_+\rceil\le N-1$),
and $\mathcal H^{N-1}_m\hookrightarrow H^4(\Om)$ ($2\cdot 4+\lceil m\rceil\le N-1$),
so \eqref{equiv.raw}--\eqref{equiv.AJ} immediately imply \eqref{equiv.unw}.
\end{proof}

\section{Unconditional A Priori Estimates}\label{sec.apriori}

In this section we prove Theorem~\ref{thm.apriori}.  Throughout the proof, let
$(h,v,\mt,\varphi,q,\mu)$ be a smooth solution of \eqref{eq.h}, \eqref{eq.v},
\eqref{eq.mt}, \eqref{eq.phi}, \eqref{eq.q}, and \eqref{eq.psi.mu} on
$[0,T_0]\times\Om$ with initial data \eqref{data.reg} and
$(\varphi,\mu)(0,x)=(x_3,1)$.  We work on a subinterval $[0,T]\subset[0,T_0]$
on which the bootstrap assumptions \eqref{geom.nondeg}, \eqref{phi.small}, and
\begin{equation}\label{boot.E}
  \sup_{t\in[0,T]} \mathscr E_N(t) \le 4\,\mathscr E_N(0)
\end{equation}
hold, where $\delta_0=\delta_0(\gamma,N)\in(0,\frac12]$ is the constant from
Proposition~\ref{prop.equiv}.  On $[0,T]$, Proposition~\ref{prop.equiv} yields
\eqref{equiv.raw}--\eqref{equiv.unw}.  We list several immediate consequences
of \eqref{equiv.raw}--\eqref{equiv.unw}, Lemma~\ref{lem.embed}(i), and
Lemma~\ref{lem.prod} that will be used repeatedly below (here $P(\mathscr E_N)$
denotes a generic polynomial in $\mathscr E_N(t)$ with coefficients depending
only on $\gamma$ and $N$):
\begin{subequations}\label{derived.bds}
\begin{align}
  &\|\nbPhi v\|_{\mathcal H^{N-1}_{m+1}} + \|\dvPhi v\|_{\mathcal H^{N-1}_{m+1}}
   + \|\nbPhi v\|_{\mathcal H^{N-2}_m} + \|\dvPhi v\|_{\mathcal H^{N-2}_m}
   \le C\,P(\mathscr E_N), \label{bd.nbv}\\
  &\|\nbPhi\mt\|_{\mathcal H^{N-1}_{m+3}} + \|\nbPhi\mt\|_{\mathcal H^{N-2}_{m+2}}
   + \|\mt\|_{\mathcal H^{N-1}_{m+1}} + \|\mt\|_{\mathcal H^{N-2}_m}
   \le C\,P(\mathscr E_N), \label{bd.nbmt}\\
  &\|v\|_{\mathcal H^{N-1}_{m-1}} + \|\D_3 v\|_{\mathcal H^{N-1}_{m+1}}
   + \|\D_3 v\|_{\mathcal H^{N-2}_m} + \|\D_i^\Phi\si\|_{\mathcal H^{N-1}_m}
   \le C\,P(\mathscr E_N), \label{bd.v.si}\\
  &\|\psi^{-m}-1\|_{\mathcal H^{N-1}_m} + \|\mathcal S_{\si,D}\|_{L^2_{k+m}}
   + \|\Dt(\psi^{-m}|\mt|^2)\|_{L^\infty}
   \le C\,P(\mathscr E_N), \label{bd.psi.S}
\end{align}
\end{subequations}
for all $2\le k+j\le N$.  Indeed, \eqref{bd.nbv} follows from
$\|A-\mathrm{Id}\|_{\mathcal H^{N-1}_m}\le C P(\mathscr E_N)$,
$\|\nb v\|_{\mathcal H^{N-1}_{m+1}}\le \|v\|_{\mathcal H^N_m}$,
Lemma~\ref{lem.prod}(i), and one-step Hardy descent \eqref{hardy.step};
\eqref{bd.nbmt} uses the magnetic product estimate below.
The bound \eqref{bd.v.si} follows from \eqref{hardy.step} and
$\D_i^\Phi\si=A_i^3\D_3\si$.
For \eqref{bd.psi.S}, apply Lemma~\ref{lem.prod}(ii) to
$\psi^{-m}$, use
$\mathcal S_{\si,D}=D\si-(D\varphi)\D_3^\Phi\si$
with $|D\si|\le2$, and estimate the material derivative by
\eqref{eq.psi.mu}, \eqref{eq.mt}, and \eqref{equiv.unw}.

\subsection{Magnetic gradient at the endpoint.}
Put $n=\lceil m\rceil$. The ordinary gradient belongs to
$\mathcal H^{N-1}_{m+3}$ by \eqref{def.HN}. Expand a derivative
of $\D_i^\Phi\mt=A_i^r\D_r\mt$ into products
$(D_1A_i^r)(D_2\D_r\mt)$, with total orders $p_1+p_2\le N-1$
and normal orders $k_1+k_2=k$. If $p_1\le p_2$, apply
\eqref{Linf.HN} to $\si^{k_1/2}D_1A_i^r$ with loss
$p_1+4+n\le N-1$, and put $D_2\D_r\mt$ in
$L^2_{k_2+m+3}$. If $p_2<p_1$, use $L^2_{k_1+m}$ for
$D_1A_i^r$. The remaining factor is then
$\si^{(k_2+3)/2}D_2\D_r\mt$ in $L^\infty$.
Estimate it by Lemma~\ref{lem.weight.prod} with
$(\lambda,e)=(m+3,3)$ at a loss of $p_2+3+n\le N-1$.
Thus
\[
 \|\D_i^\Phi\mt\|_{\mathcal H^{N-1}_{m+3}}
 \le C\|A\|_{\mathcal H^{N-1}_m}
           \|\mt\|_{\mathcal H^N_{m+2}} .
\]
One Hardy step gives $\D_i^\Phi\mt$ at order $N-2$ and
weight $m+2$. One and two Hardy steps applied to $\mt$
give the last two norms in \eqref{bd.nbmt}.

\subsection{Base energy and exact symmetric cancellations}

\begin{lemma}[Base energy estimate, $k=j=0$]\label{lem.base}
Under the bootstrap assumptions \eqref{geom.nondeg}, \eqref{phi.small}, and
\eqref{boot.E}, the $k=j=0$ part of \eqref{def.EN} satisfies
\begin{equation}\label{est.base}
  \frac{\mathrm{d}}{\mathrm{d}t}\int_\Om\Big(
    \frac{1}{\gamma-1}\,h^{m+1}J + h^m J\,|v|^2
    + h^m\si^2\psi^{-m}J\,|\mt|^2\Big)\dd x
  \le C\,P\big(\mathscr E_N(t)\big).
\end{equation}
\end{lemma}

\begin{proof}
We first verify the exact physical energy conservation law of ideal MHD in
vertical-Lagrangian coordinates.  By \eqref{def.psi.mu},
$h^m\si^2\psi^{-m}=(m+1)^m\si^{m+2}$ satisfies $\Dt(\si^{m+2})\equiv0$.  Using
the Reynolds transport identity \eqref{reynolds}, $\Dt h = -(\gamma-1)h\dvPhi v$,
and $m(\gamma-1)=1$:
\begin{align*}
  \frac{\mathrm{d}}{\mathrm{d}t}\int_\Om \frac{2}{\gamma}\,h^{m+1}J\dd x
  &= \frac{2}{\gamma}\int_\Om\big((m+1)h^m\Dt h + h^{m+1}\dvPhi v\big)J\dd x\\
  &= -\frac{2}{m+1}\int_\Om h^{m+1}(\dvPhi v)\,J\dd x,\\
  \frac{\mathrm{d}}{\mathrm{d}t}\int_\Om h^m J\,|v|^2\dd x
  &= 2\int_\Om h^m J\,v\cdot\Dt v\dd x,\\
  \frac{\mathrm{d}}{\mathrm{d}t}\int_\Om (m+1)^m\si^{m+2}J\,|\mt|^2\dd x
  &= \int_\Om (m+1)^m\si^{m+2}J\big(2\mt\cdot\Dt\mt + |\mt|^2\dvPhi v\big)\dd x.
\end{align*}
Testing \eqref{eq.v} with $2h^m J v^i$, the pressure gradient term satisfies,
by integration by parts ($J\D_i^\Phi F=\D_p(a^p_i F)$, $h^{m+1}|_{\Ga}=0$),
\[
  2\int_\Om h^m J\,v\cdot\nbPhi h\dd x
  = \frac{2}{m+1}\int_\Om J\,v\cdot\nbPhi(h^{m+1})\dd x
  = -\frac{2}{m+1}\int_\Om h^{m+1}(\dvPhi v)\,J\dd x,
\]
which cancels $\frac{\mathrm{d}}{\mathrm{d}t}\int_\Om\frac{2}{\gamma}h^{m+1}J\dd x$
identically.  For the magnetic terms, using $h^m\si^2\psi^{-m}=(m+1)^m\si^{m+2}$
and \eqref{eq.mt}, integration by parts on the Lorentz tension and magnetic
pressure terms gives (since $\si^{m+2}|_{\Ga}=0$)
\begin{align*}
  &\int_\Om (m+1)^m\si^{m+2}J\Big[
    -2v^i\big((\mt\cdot\nbPhi)\mt^i - \mt^l\D_i^\Phi\mt^l\big)\\
  &\qquad\qquad\qquad\qquad\qquad
    + 2\mt^i\big((\dvPhi v)\mt^i - (\mt\cdot\nbPhi)v^i\big)
    - |\mt|^2\dvPhi v\Big]\dd x\\
  &\quad = \int_\Om (m+1)^m J\Big[
    2(v\cdot\mt)\,\dvPhi(\si^{m+2}\mt)
    - (m+2)\si^{m+1}(v\cdot\nbPhi\si)\,|\mt|^2\Big]\dd x .
\end{align*}
By \eqref{mt.div},
$\dvPhi(\si^{m+2}\mt) = \si^{m+2}\dvPhi\mt + (m+2)\si^{m+1}(\mt\cdot\nbPhi\si)
= \si^{m+2}\psi^m q - 2\si^{m+2}\psi^m q = -\si^{m+2}\psi^m q$.
Comparing with the right-hand side of \eqref{eq.v} multiplied by $2h^m J v^i$,
namely
\begin{align*}
  &2\int_\Om h^m J\Big(-\si^2 q\,(v\cdot\mt)
   - \Big(\frac{m}{2}+1\Big)\si\psi^{-m}|\mt|^2(v\cdot\nbPhi\si)\Big)\dd x\\
  &\quad = \int_\Om (m+1)^m J\Big(-2\si^{m+2}\psi^m q(v\cdot\mt)
    - (m+2)\si^{m+1}|\mt|^2(v\cdot\nbPhi\si)\Big)\dd x,
\end{align*}
we obtain the exact conservation identity
\begin{equation}\label{phys.cons}
  \frac{\mathrm{d}}{\mathrm{d}t}\int_\Om\Big(
    \frac{2}{\gamma}\,h^{m+1}J + h^m J\,|v|^2
    + h^m\si^2\psi^{-m}J\,|\mt|^2\Big)\dd x = 0.
\end{equation}
Finally, for the difference $\big(\frac{1}{\gamma-1}-\frac{2}{\gamma}\big)\int_\Om h^{m+1}J\dd x$,
\eqref{reynolds} and \eqref{eq.h} give
\[
  \Big|\frac{\mathrm{d}}{\mathrm{d}t}\int_\Om h^{m+1}J\dd x\Big|
  = \frac{1}{m}\Big|\int_\Om h^{m+1}(\dvPhi v)\,J\dd x\Big|
  \le C\,\|\dvPhi v\|_{L^\infty}\int_\Om h^{m+1}J\dd x
  \le C\,P(\mathscr E_N),
\]
which together with \eqref{phys.cons} proves \eqref{est.base}.
\end{proof}

\begin{lemma}[Higher-order symmetric energy identity and magnetic cancellation]\label{lem.sym}
Let $\alpha=(\alpha_1,\alpha_2,k)\in\N_0^3$ with $2\le k+j\le N$ ($j=\alpha_1+\alpha_2$),
and write $D=D_\alpha$.  Under \eqref{geom.nondeg}, \eqref{phi.small}, and
\eqref{boot.E}, we have
\begin{equation}\label{sym.ineq}
\begin{aligned}
  &\frac{\mathrm{d}}{\mathrm{d}t}\int_\Om\Big(
    \frac{1}{\gamma-1}\,h^{k+m-1}J\,|\widehat{\mathcal H}_D|^2
    + h^{k+m}J\,|\mathcal V_D|^2
    + h^{k+m}\si^2\psi^{-m}J\,|\widetilde{\mathcal B}_D|^2\Big)\dd x\\
  &\quad \le C\,P\big(\mathscr E_N(t)\big)
    + C\,\mathscr E_N(t)^{1/2}\Big(
      \|\si^{\frac{k+m-1}{2}}\widehat{\mathfrak Q}^{(1)}_D\|_0
      + \|\si^{\frac{k+m}{2}}\widehat{\mathfrak Q}^{(2)}_D\|_0
      + \|\si^{\frac{k+m+2}{2}}\mathfrak Q^{(3)}_D\|_0\Big).
\end{aligned}
\end{equation}
\end{lemma}

\begin{proof}
Set $W_k:=h^{k+m}\si^2\psi^{-m}=(m+1)^m h^k\si^{m+2}$.  Using \eqref{reynolds},
\eqref{eq.h}, $\Dt\si\equiv0$, and $m(\gamma-1)=1$, the exact time derivatives
of the three weighted quadratic integrals are
\begin{align*}
  \frac{\mathrm{d}}{\mathrm{d}t}\int_\Om \frac{1}{\gamma-1}\,h^{k+m-1}J\,|\widehat{\mathcal H}_D|^2\dd x
  &= \frac{2}{\gamma-1}\int_\Om h^{k+m-1}J\,\widehat{\mathcal H}_D\,\Dt\widehat{\mathcal H}_D\dd x\\
  &\quad + (1-k)\int_\Om h^{k+m-1}J\,(\dvPhi v)\,|\widehat{\mathcal H}_D|^2\dd x,\\
  \frac{\mathrm{d}}{\mathrm{d}t}\int_\Om h^{k+m}J\,|\mathcal V_D|^2\dd x
  &= 2\int_\Om h^{k+m}J\,\mathcal V_D\cdot\Dt\mathcal V_D\dd x
     - \frac{k}{m}\int_\Om h^{k+m}J\,(\dvPhi v)\,|\mathcal V_D|^2\dd x,\\
  \frac{\mathrm{d}}{\mathrm{d}t}\int_\Om W_k J\,|\widetilde{\mathcal B}_D|^2\dd x
  &= 2\int_\Om W_k J\,\widetilde{\mathcal B}_D\cdot\Dt\widetilde{\mathcal B}_D\dd x
     + \Big(1-\frac{k}{m}\Big)\int_\Om W_k J\,(\dvPhi v)\,|\widetilde{\mathcal B}_D|^2\dd x .
\end{align*}
Every $\dvPhi v$ weight-derivative integral is bounded by
$C\|\dvPhi v\|_{L^\infty}\mathscr E_N \le C P(\mathscr E_N)$ by \eqref{equiv.unw}.
Substituting \eqref{gu.h}, \eqref{gu.v}, and \eqref{gu.B} into the $\Dt$
integrals produces three groups of terms:

\emph{1. Acoustic terms.}  By Proposition~\ref{prop.tilt} (\eqref{tilt.cancel}),
the acoustic pairing equals $-2$ times the right-hand side of \eqref{tilt.cancel}:
\[
  -2k\int_\Om h^{k+m-1}J\,\widehat{\mathcal H}_D\Big[
    (\D_3 h)\sum_{r=1}^2 \mathcal V_{k-1,j+e_r}^r
    - \sum_{r=1}^2(\D_r h)\,\mathcal V_D^r\Big]\dd x .
\]
For $k=0$ this vanishes identically.  For $k\ge1$, splitting
$h^{k+m-1}=h^{\frac{k+m-1}{2}}\cdot h^{\frac{(k-1)+m}{2}}$ on the first term
and using $|\D_r h|=(m+1)\si|\D_r\psi|\le C h\|\hd\psi\|_{L^\infty}$ on the
second term yields
\begin{align*}
  &\Big|2k\int_\Om h^{k+m-1}J\,\widehat{\mathcal H}_D\Big[
    (\D_3 h)\sum_{r=1}^2 \mathcal V_{k-1,j+e_r}^r
    - \sum_{r=1}^2(\D_r h)\,\mathcal V_D^r\Big]\dd x\Big|\\
  &\quad \le C\,\|h^{\frac{k+m-1}{2}}\widehat{\mathcal H}_D\|_0\Big(
    \|\D_3 h\|_{L^\infty}\sum_{r=1}^2\|h^{\frac{(k-1)+m}{2}}\mathcal V_{k-1,j+e_r}\|_0
    + \|\hd\psi\|_{L^\infty}\|h^{\frac{k+m}{2}}\mathcal V_D\|_0\Big)\\
  &\quad \le C\,P(\mathscr E_N),
\end{align*}
because each index $(k-1,j+e_r)$ has total order $k+j\in[2,N]$ and normal order
$k-1$, so $\|h^{\frac{(k-1)+m}{2}}\mathcal V_{k-1,j+e_r}\|_0\le C\mathscr E_N^{1/2}$.

\emph{2. Magnetic symmetric cancellation.}  The magnetic principal terms combine
into $2\mathcal M_D$, where
\[
  \mathcal M_D := \int_\Om W_k J\Big[
    \mathcal V_D^i\big(\mt^l\D_l^\Phi\widetilde{\mathcal B}_D^i
      - \mt^l\D_i^\Phi\widetilde{\mathcal B}_D^l\big)
    - \widetilde{\mathcal B}_D^i\big((\dvPhi\mathcal V_D)\mt^i
      - \mt^l\D_l^\Phi\mathcal V_D^i\big)\Big]\dd x .
\]
Grouping the Lorentz tension terms into
$W_k J\,\mt^l\D_l^\Phi(\mathcal V_D\cdot\widetilde{\mathcal B}_D)$ and the
magnetic pressure terms into
$-W_k J\,\D_i^\Phi(\mathcal V_D^i\,\mt^l\widetilde{\mathcal B}_D^l)
+ W_k J\,(\mathcal V_D^i\D_i^\Phi\mt^l)\widetilde{\mathcal B}_D^l$, and
integrating by parts using $J\D_p^\Phi F=\D_r(a^r_p F)$ and $W_k|_{\Ga}=0$, all
top-order derivatives cancel identically:
\begin{align*}
  \mathcal M_D
  &= -\int_\Om \dvPhi(W_k\mt)\,J\,(\mathcal V_D\cdot\widetilde{\mathcal B}_D)\dd x
     + \int_\Om (\mathcal V_D\cdot\nbPhi W_k)\,J\,(\mt\cdot\widetilde{\mathcal B}_D)\dd x\\
  &\quad + \int_\Om W_k J\,(\mathcal V_D\cdot\nbPhi\mt^l)\widetilde{\mathcal B}_D^l\dd x .
\end{align*}
Since $W_k=(m+1)^m h^k\si^{m+2}\asymp\si^{k+m+2}$, we have
$|\nbPhi W_k|\le C\si^{k+m+1}(\|\nbPhi h\|_{L^\infty}+\|A\|_{L^\infty})$ and
$|\dvPhi(W_k\mt)| = |\mt\cdot\nbPhi W_k + W_k\psi^m q|
\le C\si^{k+m+1}(\|\mt\|_{L^\infty}(\|\nbPhi h\|_{L^\infty}+\|A\|_{L^\infty})
+ \|q\|_{L^\infty})$.
Splitting $\si^{k+m+1}=\si^{\frac{k+m}{2}}\cdot\si^{\frac{k+m+2}{2}}$ in every
term and applying Cauchy--Schwarz gives
\[
  |\mathcal M_D|
  \le C\,P(\mathscr E_N)\,\|\si^{\frac{k+m}{2}}\mathcal V_D\|_0
      \,\|\si^{\frac{k+m+2}{2}}\widetilde{\mathcal B}_D\|_0
  \le C\,P(\mathscr E_N).
\]

\emph{3. Remainder pairings.}  By Cauchy--Schwarz and $h\asymp\si$, $J\asymp1$,
the pairings of $\widehat{\mathfrak Q}^{(1)}_D$, $\widehat{\mathfrak Q}^{(2),i}_D$,
and $\mathfrak Q^{(3),i}_D$ with $\frac{2}{\gamma-1}h^{k+m-1}J\widehat{\mathcal H}_D$,
$2h^{k+m}J\mathcal V_D^i$, and $2W_k J\widetilde{\mathcal B}_D^i$ yield the second
line of \eqref{sym.ineq}.
\end{proof}

\subsection{Transport estimates for \texorpdfstring{$(\varphi-x_3,q,\mu-1)$}{(phi-x3, q, mu-1)}}

\begin{lemma}[Weighted transport estimates]\label{lem.trans}
Under \eqref{geom.nondeg}, \eqref{phi.small}, and \eqref{boot.E}, we have
\begin{equation}\label{est.trans}
\begin{aligned}
  &\frac{\mathrm{d}}{\mathrm{d}t}\bigg[
    \sum_{0\le k+j\le N}\int_\Om\Big(h^{k+m}J\,|D(\varphi-x_3)|^2
      + h^{k+m+2}J\,|Dq|^2\Big)\dd x\\
  &\qquad\qquad + \sum_{0\le k+j\le N-1}\int_\Om h^{k+m}J\,|D(\mu-1)|^2\dd x\bigg]
  \le C\,P\big(\mathscr E_N(t)\big).
\end{aligned}
\end{equation}
\end{lemma}

\begin{proof}
Set $\tilde\varphi=\varphi-x_3$ and $\tilde\mu=\mu-1$.
For $(f,g)=(\tilde\varphi,v^3)$ or $(q,0)$ and $0\le|\alpha|\le N$,
\[
 \Dt(D_\alpha f)=D_\alpha g-
 \sum_{0<\beta\le\alpha}\binom{\alpha}{\beta}
   (D_\beta v')\cdot\hd D_{\alpha-\beta} f .
\]
At order zero the sum is empty. In particular, \eqref{reynolds}
and \eqref{eq.h} give
\begin{align*}
 \frac{\dd}{\dd t}\int_\Om h^m J|\tilde\varphi|^2\dd x
 &=2\int_\Om h^m J\tilde\varphi v^3\dd x,\\
 \frac{\dd}{\dd t}\int_\Om h^{m+2}Jq^2\dd x
 &=-\frac2m\int_\Om h^{m+2}Jq^2\dvPhi v\dd x .
\end{align*}
These terms are bounded by \eqref{equiv.raw} and \eqref{equiv.unw}.
For $1\le|\alpha|\le N$ set $D=D_\alpha$ and separate
$\beta=\alpha$ in the displacement equation to obtain
\[
  \Dt(D\tilde\varphi) = Dv^3 - (Dv')\cdot\hd\tilde\varphi
  - \sum_{0<\beta<\alpha}\binom{\alpha}{\beta}(D_\beta v')\cdot\hd(D_{\alpha-\beta}\tilde\varphi).
\]
By \eqref{reynolds},
\[
  \frac{\mathrm{d}}{\mathrm{d}t}\int_\Om h^{k+m}J\,|D\tilde\varphi|^2\dd x
  = 2\int_\Om h^{k+m}J\,(D\tilde\varphi)\,\Dt(D\tilde\varphi)\dd x
    - \frac{k}{m}\int_\Om h^{k+m}J\,(\dvPhi v)\,|D\tilde\varphi|^2\dd x .
\]
For the right-hand side of $\Dt(D\tilde\varphi)$, the first two terms obey
$\|\si^{\frac{k+m}{2}}(Dv^3 - (Dv')\cdot\hd\tilde\varphi)\|_0
\le C(1+\|\hd\tilde\varphi\|_{L^\infty})\|v\|_{\mathcal H^N_m}\le C P(\mathscr E_N)$.
In the Leibniz sum, $\hd(D_{\alpha-\beta}\tilde\varphi)$ has normal order $k_2$
(the same normal order as $\alpha-\beta$ because $\hd$ is horizontal) and total
order $|\alpha-\beta|+1\le N$, while $D_\beta v'$ has normal order $k_1$ and
total order $|\beta|\le N-1$, with $k_1+k_2=k$ and $|\beta|+(|\alpha-\beta|+1)\le N+1$.
More precisely, since $1\le|\beta|\le N-1$ and $|\alpha-\beta|+1\le N$, we note
that $\hd\tilde\varphi\in\mathcal H^{N-1}_m$ with
$\|\hd\tilde\varphi\|_{\mathcal H^{N-1}_m}\le\|\tilde\varphi\|_{\mathcal H^N_m}$,
and $v'\in\mathcal H^N_m$.  Applying Lemma~\ref{lem.prod}(i) to
$(D_\beta v')\cdot D_{\alpha-\beta}(\hd\tilde\varphi)$ with $M_1=N$, $M_2=N-1$,
$\nu_1=\nu_2=m$, and total order $|\beta|+|\alpha-\beta|=|\alpha|\le N$ yields
\[
  \big\|\si^{\frac{k+m}{2}}(D_\beta v')\cdot\hd(D_{\alpha-\beta}\tilde\varphi)\big\|_0
  \le C\,\|v\|_{\mathcal H^N_m}\|\tilde\varphi\|_{\mathcal H^N_m}
  \le C\,P(\mathscr E_N).
\]

For $1\le|\alpha|\le N$, the corresponding equation for $q$ is
\[
  \Dt(Dq) = -(Dv')\cdot\hd q
  - \sum_{0<\beta<\alpha}\binom{\alpha}{\beta}(D_\beta v')\cdot\hd(D_{\alpha-\beta}q).
\]
Here the term with $\beta=\alpha$ is bounded in $L^2_{k+m+2}$
by $\|v\|_{\mathcal H^N_m}\|\hd q\|_\infty$.
In the remaining sum write $\beta=(\beta',k_1)$ and
$\alpha-\beta=(\delta',k_2)$, where $k_1+k_2=k$.
If $|\beta|\le\lfloor N/2\rfloor$, we place $\si^{\frac{k_1}{2}}D_\beta v'$ in
$L^\infty$ (by Lemma~\ref{lem.Linf}(ii) on $v\in\mathcal H^N_m$) and
$\si^{\frac{k_2+m+2}{2}}\hd(D_{\alpha-\beta}q)$ in $L^2$ (bounded by
$\|q\|_{\mathcal H^N_{m+2}}$).  If $|\beta|>\lfloor N/2\rfloor$, we place
$\si^{\frac{k_1+m}{2}}D_\beta v'$ in $L^2$ (bounded by $\|v\|_{\mathcal H^N_m}$)
and $\si^{\frac{k_2+2}{2}}\hd(D_{\alpha-\beta}q)$ in $L^\infty$: applying
Lemma~\ref{lem.Linf}(i) with $a=\frac{k_2+2}{2}\ge 1>0$ and
Lemma~\ref{lem.embed}(ii) with $\nu=m+2$ and $q_{\rm H}=\lceil m\rceil$
(since $(k_2+1)+(m+2)-(k_2+3)=m\le q_{\rm H}$) requires total derivative order
at most $(|\alpha-\beta|+1)+3+\lceil m\rceil\le\lceil N/2\rceil+3+\lceil m\rceil\le N$,
which holds under \eqref{N.thresh}.  Hence
\[
  \big\|\si^{\frac{k+m+2}{2}}(D_\beta v')\cdot\hd(D_{\alpha-\beta}q)\big\|_0
  \le C\,\|v\|_{\mathcal H^N_m}\|q\|_{\mathcal H^N_{m+2}}
  \le C\,P(\mathscr E_N),
\]
and \eqref{reynolds} gives $\frac{\mathrm{d}}{\mathrm{d}t}\int_\Om h^{k+m+2}J|Dq|^2\dd x\le C P(\mathscr E_N)$.

Finally, applying $D=D_\alpha$ ($0\le k+j\le N-1$) to
$\Dt\tilde\mu = -\mu(\hd\cdot v')$ gives
\[
  \Dt(D\tilde\mu) = -\mu\,D(\hd\cdot v')
  - \sum_{0<\beta\le\alpha}\binom{\alpha}{\beta}\Big(
    (D_\beta v')\cdot D_{\alpha-\beta}(\hd\tilde\mu)
    + (D_\beta\mu)\,D_{\alpha-\beta}(\hd\cdot v')\Big).
\]
Here $\|\si^{\frac{k+m}{2}}\mu D(\hd\cdot v')\|_0\le C\|\mu\|_{L^\infty}\|v\|_{\mathcal H^N_m}$.
In the first sum (where $\beta=\alpha$ contributes $-(Dv')\cdot\hd\tilde\mu$,
bounded by $\|\hd\tilde\mu\|_{L^\infty}\|v\|_{\mathcal H^N_m}$), for
$0<\beta<\alpha$ we have $|\beta|\le N-2$ and $|\alpha-\beta|+1\le N-1$, so
Lemma~\ref{lem.prod}(i) on $v'\in\mathcal H^{N-1}_m$ and
$\tilde\mu\in\mathcal H^{N-1}_m$ bounds every term in $L^2_{k+m}$.  In the second sum, $D_\beta\mu$ and
$D_{\alpha-\beta}(\hd\cdot v')$ have total order at most $N-1$
on the fields $\mu$ and $\hd\cdot v'$, both of which belong
to $\mathcal H^{N-1}_m$. Apply Lemma~\ref{lem.prod}(i),
including $\beta=\alpha$. If $|\alpha|=0$ the sum is empty.
Applying
\eqref{reynolds} completes the proof of \eqref{est.trans}.
\end{proof}

\subsection{Complete remainder estimates}

We now bound every term in $\widehat{\mathfrak Q}^{(1)}_D$,
$\widehat{\mathfrak Q}^{(2),i}_D$, and $\mathfrak Q^{(3),i}_D$.  First we note
the universal weighted bounds on the Alinhac spatial commutators
$\mathcal R_{D,i}^{\rm sp}(F)$ from \eqref{def.Rsp}--\eqref{RA.low}.

\begin{lemma}[Spatial commutator bounds]\label{lem.Rsp}
Under \eqref{geom.nondeg}, \eqref{phi.small}, and \eqref{boot.E}, for every
multiindex $\alpha=(\alpha_1,\alpha_2,k)$ with $2\le k+j\le N$ and every
$i\in\{1,2,3\}$:
\begin{subequations}\label{Rsp.bds}
\begin{align}
  &\|\si^{\frac{k+m}{2}}\mathcal R^{\rm low}_{A,i,D}\|_0
   + \|\si^{\frac{k+m}{2}}\mathcal R_{D,i}^{\rm sp}(h)\|_0
   + \|\si^{\frac{k+m}{2}}\mathcal R_{D,i}^{\rm sp}(\si)\|_0
   \le C\,P(\mathscr E_N), \label{Rsp.h}\\
  &\|\si^{\frac{k+m+1}{2}}\mathcal R_{D,i}^{\rm sp}(v)\|_0
   + \|\si^{\frac{k+m+4}{2}}\mathcal R_{D,i}^{\rm sp}(\mt)\|_0
   \le C\,P(\mathscr E_N), \label{Rsp.vB}
\end{align}
\end{subequations}
and whenever $k\ge1$ (so that $1\le(k-1)+j\le N-1$),
\begin{equation}\label{Rsp.v.km1}
  \|\si^{\frac{k+m-1}{2}}\mathcal R_{k-1,j,i}^{\rm sp}(v)\|_0
  \le C\,P(\mathscr E_N).
\end{equation}
\end{lemma}

\begin{proof}
\emph{1. Bound on $\mathcal R^{\rm low}_{A,i,D}$.}
In \eqref{RA.low}, every summand has $0<\beta\le\alpha-e_r$, so
$1\le|\beta|\le N-1$, $1\le|\alpha-\beta|\le N-1$, and
$|\beta|+|\alpha-\beta|=|\alpha|\le N$.  By Proposition~\ref{prop.equiv}
(\eqref{equiv.raw}--\eqref{equiv.AJ}),
$A^3_3 A^p_i-\delta^3_3\delta^p_i\in\mathcal H^{N-1}_m$,
$J-1\in\mathcal H^{N-1}_m$, and
$\hd(\varphi-x_3)\in\mathcal H^{N-1}_m$.  Since $N\ge 2\lceil m\rceil+9$,
Lemma~\ref{lem.prod}(i) with $M_1=M_2=N-1$ and $\nu_1=\nu_2=m$ directly bounds
every term of \eqref{RA.low} in $L^2_{k+m}$, giving
$\|\si^{\frac{k+m}{2}}\mathcal R^{\rm low}_{A,i,D}\|_0\le C P(\mathscr E_N)$.
Since $\D_3 h,\D_3\si,\D_3 v,\D_3\mt\in L^\infty$ by \eqref{equiv.unw}, the
final term $\mathcal R^{\rm low}_{A,i,D}\D_3 F$ in \eqref{def.Rsp} obeys all
bounds in \eqref{Rsp.bds}--\eqref{Rsp.v.km1} immediately (note that for
\eqref{Rsp.v.km1}, $k-1$ has weight $\si^{\frac{(k-1)+m}{2}}=\si^{\frac{k+m-1}{2}}$).

\emph{2. Bound on the sum $\sum_{0<\beta<\alpha}\binom{\alpha}{\beta}(D_\beta A^3_i)\D_3(D_{\alpha-\beta}F)$.}
For every $0<\beta<\alpha$, set $\beta=(\beta',k_1)$ and
$\alpha-\beta=(\delta',k_2)$, so $k_1+k_2=k$, $1\le|\beta|\le N-1$,
$1\le|\alpha-\beta|\le N-1$, and $|\beta|+|\alpha-\beta|\le N$:
\begin{itemize}[leftmargin=1.8em]
  \item For $F=h$: by \eqref{equiv.AJ}, both $A^3_i-\delta^3_i$ and $\D_3 h$
    lie in $\mathcal H^{N-1}_m$.  Lemma~\ref{lem.prod}(i) ($M_1=M_2=N-1$,
    $\nu_1=\nu_2=m$) gives
    $\|\si^{\frac{k+m}{2}}(D_\beta A^3_i)D_{\alpha-\beta}(\D_3 h)\|_0\le C P(\mathscr E_N)$.
  \item For $F=\si$: $\D_3\si=-2x_3$ is linear in $x_3$, so
    $D_{\alpha-\beta}(\D_3\si)$ is nonzero only for $\alpha-\beta=e_3$
    (leaving $D_{\alpha-e_3}A^3_i\in L^2_{(k-1)+m}\subset L^2_{k+m}$).
  \item For $F=v$ at order $|\alpha|\le N$: $A^3_i-\delta^3_i\in\mathcal H^{N-1}_m$
    and $\D_3 v\in\mathcal H^{N-1}_{m+1}$ by \eqref{bd.v.si}.  Because
    $N\ge 2\lceil m+1\rceil+9$, Lemma~\ref{lem.prod}(i) ($M_1=M_2=N-1$,
    $\nu_1=m$, $\nu_2=m+1$) gives
    $\|\si^{\frac{k+m+1}{2}}(D_\beta A^3_i)D_{\alpha-\beta}(\D_3 v)\|_0\le C P(\mathscr E_N)$.
  \item For $F=v$ at order $|\alpha'|=k-1+j\le N-1$ (\eqref{Rsp.v.km1}): every
    summand has $|\beta|\le N-2$ and $|\alpha'-\beta|\le N-2$.  Since
    $A^3_i-\delta^3_i\in\mathcal H^{N-2}_m$ and $\D_3 v\in\mathcal H^{N-2}_m$ by
    \eqref{bd.v.si}, Lemma~\ref{lem.prod}(i) ($M_1=M_2=N-2$, $\nu_1=\nu_2=m$,
    total order $\le N-1$, noting $\lfloor(N-1)/2\rfloor+4+\lceil m\rceil\le N-2$)
    bounds every term in $L^2_{(k-1)+m}=L^2_{k+m-1}$.
  \item For $F=\mt$ with weight $\si^{\frac{k+m+4}{2}}$:
    if $|\beta|\le\lfloor N/2\rfloor$, we place $\si^{\frac{k_1}{2}}D_\beta A^3_i$
    in $L^\infty$ (by Lemma~\ref{lem.Linf}(ii) on $\mathcal H^{N-1}_m$) and
    $\si^{\frac{k_2+m+4}{2}}D_{\alpha-\beta}(\D_3\mt)$ in $L^2$ (bounded by
    $\|\D_3\mt\|_{\mathcal H^{N-1}_{m+3}}\le\|\mt\|_{\mathcal H^N_{m+2}}$ with
    $\si^{\frac12}$ to spare).  If $|\beta|>\lfloor N/2\rfloor$, we place
    $\si^{\frac{k_1+m}{2}}D_\beta A^3_i$ in $L^2$ (from
    $A^3_i-\delta^3_i\in\mathcal H^{N-1}_m$) and
    $\si^{\frac{k_2+4}{2}}\D_3 D_{\alpha-\beta}\mt$ in $L^\infty$: applying
    Lemma~\ref{lem.Linf}(i) with $a=\frac{k_2+4}{2}\ge 2>0$ gives
    $\sum_{|\beta'|\le2,r\in\{0,1\}}\|\si^{\frac{k_2+5}{2}}\D_3^{k_2+1+r}\hd^{\delta'+\beta'}\mt\|_0$,
    and Lemma~\ref{lem.embed}(ii) with $\nu=m+2$ and
    $q_{\rm H}=\lceil(m-1)_+\rceil\le\lceil m\rceil$ (since
    $(k_2+2)+(m+2)-(k_2+5)=m-1\le q_{\rm H}$) requires total order at most
    $(|\alpha-\beta|+1)+3+\lceil m\rceil\le\lceil N/2\rceil+3+\lceil m\rceil\le N$,
    which holds under \eqref{N.thresh}.
\end{itemize}
This proves \eqref{Rsp.bds}--\eqref{Rsp.v.km1}.
\end{proof}

\begin{lemma}[Full remainder estimates]\label{lem.Q}
Under \eqref{geom.nondeg}, \eqref{phi.small}, and \eqref{boot.E}, for every
multiindex $\alpha=(\alpha_1,\alpha_2,k)$ with $2\le k+j\le N$,
\begin{equation}\label{est.Q}
  \|\si^{\frac{k+m-1}{2}}\widehat{\mathfrak Q}^{(1)}_D\|_0
  + \|\si^{\frac{k+m}{2}}\widehat{\mathfrak Q}^{(2)}_D\|_0
  + \|\si^{\frac{k+m+2}{2}}\mathfrak Q^{(3)}_D\|_0
  \le C\,P\big(\mathscr E_N(t)\big).
\end{equation}
\end{lemma}

\begin{proof}
We estimate each term in \eqref{def.Q1}, \eqref{def.Q2}, and \eqref{def.Q3}
systematically.

\emph{Step 1 (Estimate of $\|\si^{\frac{k+m-1}{2}}\widehat{\mathfrak Q}^{(1)}_D\|_0$).}
Inspect the terms of \eqref{def.Q1} in order:
\begin{enumerate}[label={\rm(\arabic*)},leftmargin=2.2em]
  \item $-\mathcal R_D^{\rm tr}(h) = -\sum_{0<\beta<\alpha}\binom{\alpha}{\beta}\sum_{r=1}^2(D_\beta v^r)\mathcal H_{\alpha-\beta+e_r}$.
    Write $\beta=(\beta',k_1)$ and $\alpha-\beta=(\delta',k_2)$ ($k_1+k_2=k$).
    Note that $2\le|\alpha-\beta+e_r|\le N$, so $\mathcal H_{\alpha-\beta+e_r}$
    is controlled in $L^2_{k_2+m-1}$ by \eqref{HD.from.Hhat}.  If
    $|\beta|\le\lfloor N/2\rfloor$, place $\si^{\frac{k_1}{2}}D_\beta v^r$ in
    $L^\infty$ (by Lemma~\ref{lem.Linf}(ii) on $v\in\mathcal H^N_m$) and
    $\si^{\frac{k_2+m-1}{2}}\mathcal H_{\alpha-\beta+e_r}$ in $L^2$.  If
    $|\beta|>\lfloor N/2\rfloor$, then $|\beta|\le N-1$ and
    $|\alpha-\beta|+1\le\lceil N/2\rceil$; place
    $\si^{\frac{k_1+m-1}{2}}D_\beta v^r$ in $L^2$ (using
    $\|v\|_{\mathcal H^{N-1}_{m-1}}\le C\|v\|_{\mathcal H^N_m}$ from
    \eqref{bd.v.si}) and
    $\si^{\frac{k_2}{2}}\mathcal H_{\alpha-\beta+e_r}
    = \si^{\frac{k_2}{2}}\big(\D_r D_{\alpha-\beta}h - (\D_r D_{\alpha-\beta}\varphi)\D_3^\Phi h\big)$
    in $L^\infty$.  For the two terms inside $\mathcal H_{\alpha-\beta+e_r}$,
    Lemma~\ref{lem.Linf}(ii) applies directly to $h\in\mathcal H^{N-1}_{m-1}$
    (since $\lceil N/2\rceil+4+\lceil(m-1)_+\rceil\le N-1$ under
    \eqref{N.thresh}) and to $\varphi-x_3\in\mathcal H^N_m$ (since
    $\lceil N/2\rceil+4+\lceil m\rceil\le N$).
  \item $-(\gamma-1)\mathcal H_D\dvPhi v$: bounded by
    $C\|\dvPhi v\|_{L^\infty}\|\mathcal H_D\|_{L^2_{k+m-1}}\le C P(\mathscr E_N)$
    via \eqref{HD.from.Hhat} and \eqref{equiv.unw}.
  \item $-(\gamma-1)h\,\mathcal R_{D,i}^{\rm sp}(v^i)$ and
    $-k(\gamma-1)(\D_3 h)\mathcal R_{k-1,j,i}^{\rm sp}(v^i)$: since $h\asymp\si$
    and $\D_3 h\in L^\infty$, these are bounded directly by \eqref{Rsp.vB} and
    \eqref{Rsp.v.km1}.
  \item $-(\gamma-1)\sum_{r=1}^2\alpha_r(\D_r h)D_{\alpha-e_r}(\dvPhi v)$: since
    $\D_r h=(m+1)\si\D_r\psi$, we have
    $\si^{\frac{k+m-1}{2}}|\D_r h|\le C\|\hd\psi\|_{L^\infty}\si^{\frac{k+m+1}{2}}$,
    and $\|D_{\alpha-e_r}(\dvPhi v)\|_{L^2_{k+m+1}}\le\|\dvPhi v\|_{\mathcal H^{N-1}_{m+1}}\le C P(\mathscr E_N)$
    by \eqref{bd.nbv}.
  \item $-(\gamma-1)\sum_{2\le|\beta|\le|\alpha|-1}\binom{\alpha}{\beta}(D_\beta h)D_{\alpha-\beta}(\dvPhi v)$:
    here $|\beta|\le N-1$ and $|\alpha-\beta|\le N-2$.  If
    $|\beta|>\lfloor N/2\rfloor$, then $|\alpha-\beta|\le\lceil N/2\rceil-1$;
    placing $\si^{\frac{k_1+m-1}{2}}D_\beta h$ in $L^2$ (from
    $h\in\mathcal H^{N-1}_{m-1}$) and
    $\si^{\frac{k_2}{2}}D_{\alpha-\beta}(\dvPhi v)$ in $L^\infty$ (by
    Lemma~\ref{lem.Linf}(ii) on $\dvPhi v\in\mathcal H^{N-1}_{m+1}$, since
    $\lceil N/2\rceil-1+4+\lceil m+1\rceil\le N-1$) gives $C P(\mathscr E_N)$.
    If $2\le|\beta|\le\lfloor N/2\rfloor$, we distinguish two subcases:
    \begin{itemize}[leftmargin=1.6em]
      \item $k_1=0$: because $\hd\si\equiv0$, we have
        $D_\beta h=(m+1)\si D_\beta\psi$, hence
        $\si^{\frac{k+m-1}{2}}|D_\beta h|\le C\|D_\beta\psi\|_{L^\infty}\si^{\frac{k_2+m+1}{2}}$,
        which is bounded by
        $\|\psi-1\|_{\mathcal H^{N-1}_m}\|\dvPhi v\|_{\mathcal H^{N-1}_{m+1}}$.
      \item $k_1\ge1$: split
        $\si^{\frac{k+m-1}{2}}=\si^{\frac{k_1-1}{2}}\cdot\si^{\frac{k_2+m}{2}}$.
        Place $\si^{\frac{k_2+m}{2}}D_{\alpha-\beta}(\dvPhi v)$ in $L^2$ (using
        $\|\dvPhi v\|_{\mathcal H^{N-2}_m}\le C P(\mathscr E_N)$ from
        \eqref{bd.nbv}) and $\si^{\frac{k_1-1}{2}}D_\beta h$ in $L^\infty$:
        expanding $D_\beta((m+1)\si\psi)=(m+1)\big[\si D_\beta\psi
        + k_1(\D_3\si)D_{\beta-e_3}\psi + \binom{k_1}{2}(\D_3^2\si)D_{\beta-2e_3}\psi\big]$,
        each piece multiplied by $\si^{\frac{k_1-1}{2}}$ is bounded in $L^\infty$
        by Lemma~\ref{lem.Linf}(ii) on $\psi-1\in\mathcal H^{N-1}_m$.
    \end{itemize}
  \item The final two terms of \eqref{def.Q1} carry an explicit factor of $\si$,
    so their $L^2_{k+m-1}$ norms equal their $L^2_{k+m+1}$ norms:
    $\|\si^{\frac{k+m+1}{2}}\Dt(\psi^{-m}|\mt|^2)\mathcal S_{\si,D}\|_0
    +\|\si^{\frac{k+m+1}{2}}\psi^{-m}|\mt|^2(\mathcal V_D\cdot\nbPhi\si+\mathcal R_D^{\rm tr}(\si))\|_0
    \le C P(\mathscr E_N)$,
    where $\mathcal R_D^{\rm tr}(\si)$ is bounded in $L^2_{k+m}$ by
    Lemma~\ref{lem.prod}(i) on $v'\in\mathcal H^N_m$ and
    $\hd(\varphi-x_3)\in\mathcal H^{N-1}_m$ exactly as in Lemma~\ref{lem.trans}.
\end{enumerate}

\emph{Step 2 (Estimate of $\|\si^{\frac{k+m}{2}}\widehat{\mathfrak Q}^{(2),i}_D\|_0$).}
Inspect the terms of \eqref{def.Q2} in order:
\begin{enumerate}[label={\rm(\arabic*)},leftmargin=2.2em]
  \item $-\mathcal V_D\cdot\nbPhi v^i - \mathcal R_D^{\rm tr}(v^i)$: the first
    term is bounded by $\|\nbPhi v\|_{L^\infty}\|\mathcal V_D\|_{L^2_{k+m}}$;
    in $\mathcal R_D^{\rm tr}(v^i)$, writing
    $\mathcal V_{\alpha-\beta+e_r}^i=\D_r D_{\alpha-\beta}v^i-(\D_r D_{\alpha-\beta}\varphi)\D_3^\Phi v^i$,
    both terms lie in $L^2_{k+m}$ by Lemma~\ref{lem.prod}(i) on
    $v,\varphi-x_3\in\mathcal H^N_m$.
  \item $-\mathcal R_{D,i}^{\rm sp}(h) + \si^2\psi^{-m}\mt^l(\mathcal R_{D,l}^{\rm sp}(\mt^i)-\mathcal R_{D,i}^{\rm sp}(\mt^l))$
    and $-(\frac{m}{2}+1)\si\psi^{-m}|\mt|^2\mathcal R_{D,i}^{\rm sp}(\si)$:
    all bounded in $L^2_{k+m}$ directly by Lemma~\ref{lem.Rsp}.
  \item $(\frac{m}{2}+1)\D_i^\Phi(\si\psi^{-m}|\mt|^2)\mathcal S_{\si,D}$:
    bounded by $C\|\D_i^\Phi(\si\psi^{-m}|\mt|^2)\|_{L^\infty}\|\mathcal S_{\si,D}\|_{L^2_{k+m}}\le C P(\mathscr E_N)$.
  \item The quantity $\si\,\mathscr D(\psi^{-m})$ from \eqref{Dpsi.good}:
    in \eqref{Dpsi.good}, $\|\mathcal H_D\|_{L^2_{k+m}}\le\|\mathcal H_D\|_{L^2_{k+m-1}}\le C P(\mathscr E_N)$,
    $\|\mathcal S_{\si,D}\|_{L^2_{k+m}}\le C P(\mathscr E_N)$, the only nonzero
    terms in $\sum(D_\beta\si)(D_{\alpha-\beta}\psi)$ are $\beta=e_3$ (order
    $k+j-1\le N-1$, weight $\si^{\frac{k+m}{2}}\le\si^{\frac{(k-1)+m}{2}}$) and
    $\beta=2e_3$ (order $k+j-2\le N-2$, weight $\si^{\frac{k+m}{2}}\le\si^{\frac{(k-2)+m}{2}}$),
    both bounded by $\|\psi-1\|_{\mathcal H^{N-1}_m}$, and
    $\|\si\,\mathcal R_{\psi^{-m},D}^{\rm low}\|_{L^2_{k+m}}\le C P(\mathscr E_N)$
    by Lemma~\ref{lem.prod}(i) on $\psi-1\in\mathcal H^{N-1}_m$ (since every
    factor in $\mathcal R_{\psi^{-m},D}^{\rm low}$ has order $\le k+j-1\le N-1$).
    Hence
    \begin{equation}\label{Dpsi.L2}
      \|\si^{\frac{k+m}{2}}\cdot\si\,\mathscr D(\psi^{-m})\|_0 \le C\,P(\mathscr E_N).
    \end{equation}
  \item Terms $\mathscr D(\si^2\mt^l)$, $\mathscr D(\si^2 q\mt^i)$, and
    $\mathscr D(\si|\mt|^2)$: for any $F\in\mathcal H^N_{m+2}$ (such as $\mt^l$,
    $q\mt^i$, or $|\mt|^2$ by \eqref{prod.alg}), expanding
    $D(\si^2 F)$ uses $0\le l\le\min(4,k)$.
The factor $\D_3^l\si^2$ is $O(\si^{(2-l)_+})$.
In the $l$-th term the available squared weight exponent is
$k-l+m+l+2(2-l)_+\ge k-l+m+2$. This bounds the sum by
$C\|F\|_{\mathcal H^N_{m+2}}$.
    Similarly, for $D(\si|\mt|^2)=\si D(|\mt|^2)+k(\D_3\si)D_{k-1,j}(|\mt|^2)
    +\binom{k}{2}(\D_3^2\si)D_{k-2,j}(|\mt|^2)$: the $l=0$ term has weight
    $\si^{\frac{k+m+2}{2}}$ (bounded by $\||\mt|^2\|_{\mathcal H^N_{m+2}}$),
    the $l=1$ term has order $\le N-1$ and weight $\si^{\frac{(k-1)+(m+1)}{2}}$
    (bounded by $\||\mt|^2\|_{\mathcal H^{N-1}_{m+1}}\le C\|\mt\|_{\mathcal H^{N-1}_{m+1}}^2$
    via \eqref{bd.nbmt}), and the $l=2$ term has order $\le N-2$ and weight
    $\si^{\frac{(k-2)+m+2}{2}}$ (bounded by $\||\mt|^2\|_{\mathcal H^N_{m+2}}$).
    The shift pieces $-(D\varphi)\D_3^\Phi(\si^2 F)$ and
    $-(D\varphi)\D_3^\Phi(\si|\mt|^2)$ are bounded in $L^2_{k+m}$ directly by
    $\|\varphi-x_3\|_{\mathcal H^N_m}$ and \eqref{equiv.unw}.
  \item Remaining Leibniz sums in \eqref{def.Q2}:
    \begin{itemize}[leftmargin=1.6em]
      \item In the mixed products of derivatives of $\psi^{-m}$
        and of $\si^2\mt^l$ or $\si|\mt|^2$, the latter fields are
        bounded in $\mathcal H^N_m$ by the preceding expansions.
        Both differentiated orders are at most $N-1$.
        Apply Lemma~\ref{lem.prod}(i) in weight $m$.
      \item For the mixed tension term let $P=\nbPhi$, $d=\psi^{-m}$,
        $n=\lceil m\rceil$, and let $t$ normal derivatives hit $\si^2$
        in $D_\beta(\si^2 d\mt^l)$. In general, with target $L^2_{k+w}$,
        a factor $\D_3^t\si^a$ leaves the squared weight exponent
        $k_1+k_2+w_t$ for the other two factors, where
        \[
          k_1+k_2=k-t,\qquad w_t=w+t+2(a-t)_+ .
        \]
        Indeed, $|\D_3^t\si^a|\le C_a\si^{(a-t)_+}$ for $a=1,2$.
        Here $w=m$, $a=2$. With $(r,\lambda)$ denoting
        $\mathcal H^r_\lambda$, use the following allocations.
        The column $e$ is the surplus available to $P\mt$ when
        it has the smaller differential order.
        \[
        \begin{array}{c|c|c|c|c}
        t&w_t&d\mt&P\mt&e\\ \hline
        0&m+4&(N-1,m+1)&(N-1,m+3)&3\\
        1&m+3&(N-1,m+1)&(N-1,m+3)&2\\
        2&m+2&(N-2,m)&(N-2,m+2)&2\\
        3,4&m+t&(N-2,m)&(N-2,m+2)&t
        \end{array}
        \]
        These norms follow from \eqref{bd.nbmt}, \eqref{bd.psi.S},
        the algebra estimate at $(N-1,m+1)$ and Hardy descent.
        The derivative orders $p_1=|\beta|-t$ and
        $p_2=|\alpha-\beta|$ sum to at most $N-t$. Each is at
        most $N-1$, and for $t\ge2$ each is at most $N-2$.
        If $p_2\le p_1$, use the stated $L^2$ weight of $d\mt$
        and apply \eqref{eq.weight.prod} to $P\mt$. Its total order
        including the offset from $N$ is at most $p_2+n+5$.
        If $p_1<p_2$, the $L^2$ weight of $P\mt$ is available
        since $w_t$ is at least its base exponent. Apply
        \eqref{Linf.HN} to $d\mt$ at a loss of at most $p_1+n+6$
        including the offset. Both estimates follow from
        $\lfloor N/2\rfloor+n+6\le N$.
      \item $\sum_{0<\beta<\alpha}\binom{\alpha}{\beta}D_\beta(\si\psi^{-m}|\mt|^2)\,D_{\alpha-\beta}(\D_i^\Phi\si)$:
        by \eqref{bd.v.si}, $\D_i^\Phi\si\in\mathcal H^{N-1}_m$.  Expanding
        $D_\beta$ on $\si\cdot(\psi^{-m}|\mt|^2)$ with $l\in\{0,1,2\}$
        derivatives on $\si$ gives an upper bound with weight
        $\si^{((k_1-l)+k_2+w_l)/2}$, where
        $w_l=m+l+2(1-l)_+$. For $l=0,1$ the respective bases
        $m+2,m+1$ give a weight at most $\si^{((k_1-l)+k_2+m+1)/2}$. This
        matches $\psi^{-m}|\mt|^2\in\mathcal H^{N-1}_{m+1}$ (\eqref{bd.nbmt}
        and \eqref{bd.psi.S}) and $\D_i^\Phi\si\in\mathcal H^{N-1}_m$ via
        Lemma~\ref{lem.prod}(i) ($N\ge 2\lceil m+1\rceil+9$). For $l=2$
        we can bound the term using the stronger norm with base $m$ in place of $w_2=m+2$ since $0<\si\le1$.
        Then $|\beta|-2\le N-3$, and $\psi^{-m}|\mt|^2\in\mathcal H^{N-2}_m$ matches
        the weight $\si^{\frac{(k_1-2)+k_2+m}{2}}$ via Lemma~\ref{lem.prod}(i).
    \end{itemize}
\end{enumerate}

\emph{Step 3 (Estimate of $\|\si^{\frac{k+m+2}{2}}\mathfrak Q^{(3),i}_D\|_0$).}
Inspect the terms of \eqref{def.Q3} in order:
\begin{enumerate}[label={\rm(\arabic*)},leftmargin=2.2em]
  \item $-\mathcal V_D\cdot\nbPhi\mt^i - \widetilde{\mathcal B}_D^i\dvPhi v + \widetilde{\mathcal B}_D^l\D_l^\Phi v^i$:
    bounded directly by
    $C(\|\nbPhi\mt\|_{L^\infty}\|\mathcal V_D\|_{L^2_{k+m}}
    + \|\nbPhi v\|_{L^\infty}\|\widetilde{\mathcal B}_D\|_{L^2_{k+m+2}})\le C P(\mathscr E_N)$.
  \item $-\mathcal R_D^{\rm tr}(\mt^i)$: writing
    $\widetilde{\mathcal B}_{\alpha-\beta+e_r}^i=\D_r D_{\alpha-\beta}\mt^i-(\D_r D_{\alpha-\beta}\varphi)\D_3^\Phi\mt^i$,
    both pieces are bounded in $L^2_{k+m+2}$ by the identical argument used for
    $\mathcal R_D^{\rm tr}(q)$ in Lemma~\ref{lem.trans} (using $v,\varphi-x_3\in\mathcal H^N_m$
    and $\mt\in\mathcal H^N_{m+2}$).
  \item $-\mt^i\mathcal R_{D,l}^{\rm sp}(v^l) + \mt^l\mathcal R_{D,l}^{\rm sp}(v^i)$:
    bounded in $L^2_{k+m+1}\subset L^2_{k+m+2}$ directly by \eqref{Rsp.vB}.
  \item $-\sum_{0<\beta<\alpha}\binom{\alpha}{\beta}\big((D_\beta\mt^i)D_{\alpha-\beta}(\dvPhi v)-(D_\beta\mt^l)D_{\alpha-\beta}(\D_l^\Phi v^i)\big)$:
    here $|\beta|\le N-1$ and $|\alpha-\beta|\le N-1$, with
    $\mt\in\mathcal H^{N-1}_{m+1}$ (\eqref{bd.nbmt}) and
    $\nbPhi v\in\mathcal H^{N-1}_{m+1}$ (\eqref{bd.nbv}).  Since
    $N\ge 2\lceil m+1\rceil+9$, Lemma~\ref{lem.prod}(i) bounds every term in
    $L^2_{k+m+1}\subset L^2_{k+m+2}$.
\end{enumerate}
Combining Steps 1--3 completes the proof of \eqref{est.Q}.
\end{proof}

\subsection{Proof of Theorem~\ref{thm.apriori}}

\begin{proof}[Proof of Theorem~\ref{thm.apriori}]
Let $\delta_0=\delta_0(\gamma,N)\in(0,\frac12]$ be the constant of
Proposition~\ref{prop.equiv}.  At $t=0$, we have $\varphi(0,x)=x_3$,
$\psi(0,x)=\mu(0,x)=1$, so the left-hand side of \eqref{geom.nondeg} equals $0$,
$\mathcal I_{\ge2}(0)=0$, and $\mathscr E_N(0)<\infty$.  By smoothness of the
solution on $[0,T_0]$, there exists a maximal time $T_*\in(0,T_0]$ such that
the bootstrap assumptions \eqref{geom.nondeg}, \eqref{phi.small}, and
\eqref{boot.E} hold on $[0,T_*]$.

On $[0,T_*]$, summing \eqref{est.base} (Lemma~\ref{lem.base}), \eqref{sym.ineq}
over all $2\le k+j\le N$ (Lemma~\ref{lem.sym}), \eqref{est.trans}
(Lemma~\ref{lem.trans}), and substituting \eqref{est.Q} (Lemma~\ref{lem.Q}),
we obtain the closed differential inequality
\begin{equation}\label{gronwall.EN}
  \frac{\mathrm{d}}{\mathrm{d}t}\mathscr E_N(t)
  \le C_0\,P\big(\mathscr E_N(t)\big)
  \qquad \text{for all }t\in[0,T_*],
\end{equation}
where $C_0$ and the polynomial $P$ depend only on $\gamma$ and $N$.  In
particular, under \eqref{boot.E}, setting
$M_0:=C_0 P(4\mathscr E_N(0))>0$, integrating \eqref{gronwall.EN} gives
\[
  \mathscr E_N(t) \le \mathscr E_N(0) + M_0\,t
  \qquad \text{for all }t\in[0,T_*].
\]
Moreover, from the proof of Lemma~\ref{lem.trans} (summing only over
$2\le k+j\le N$ with $\mathcal I_{\ge2}(0)=0$) and from \eqref{eq.phi},
\eqref{eq.psi.mu}, and \eqref{equiv.unw}, there exists a constant
$M_1=M_1(\gamma,N,\mathscr E_N(0))>0$ such that for all $t\in[0,T_*]$,
\begin{align*}
  \mathcal I_{\ge2}(t)^2
  &\le C\int_0^t P\big(\mathscr E_N(s)\big)\dd s \le M_1\,t,\\
  \|\nb(\varphi-x_3)(t)\|_{L^\infty} &+ \|\psi(t)-1\|_{L^\infty}
   + \|\mu(t)-1\|_{L^\infty}\\
  &\le \int_0^t\Big(\|\pt\nb\varphi\|_{L^\infty} + \|\pt\psi\|_{L^\infty}
   + \|\pt\mu\|_{L^\infty}\Big)\dd s \le M_1\,t .
\end{align*}
Choose
\[
  T := \min\Big(T_0,\;\frac{\mathscr E_N(0)}{M_0},\;
        \frac{\delta_0^2}{4M_1},\;\frac{1}{4M_1}\Big) > 0,
\]
which depends only on $\gamma$, $N$, and $\mathscr E_N(0)$ (apart from the
trivial cap $T_0$).  Then on $[0,\min(T,T_*)]$, we have the strictly improved
bounds $\mathscr E_N(t)\le 2\mathscr E_N(0)<4\mathscr E_N(0)$,
$\mathcal I_{\ge2}(t)\le\frac12\delta_0<\delta_0$, and
$\|\nb(\varphi-x_3)\|_{L^\infty}+\|\psi-1\|_{L^\infty}+\|\mu-1\|_{L^\infty}\le\frac14<\frac12$.
By continuity and maximality of $T_*$, it follows that $T_*\ge T$, establishing
\eqref{apriori.est}.  Finally, \eqref{equiv.unw} in Proposition~\ref{prop.equiv}
immediately yields \eqref{unw.reg}.
\end{proof}

\section{Linearized System, Spectral Calculus, and Compatible Data}\label{sec.lwp}

We now develop the linear, spectral, and data-approximation framework
needed for the local well-posedness construction. First we formulate the
linearized degenerate symmetric hyperbolic system in the good unknowns
and establish its triangular equivalence with raw variations. Next we
introduce the degenerate elliptic Jacobi--Fourier calculus and smooth
spectral cutoffs. Finally we construct smooth divergence-free
approximations of finite-order compatible data.

\subsection{Linearized degenerate symmetric hyperbolic system}

Let $\bar U=(\bar h,\bar v,\bar\mt,\bar\varphi,\bar q)$ be a smooth
background state on $[0,T]\times\Om$ satisfying \eqref{geom.nondeg} with
$\bar h=(m+1)\si\bar\psi$, $\bar J=\D_3\bar\varphi$,
$\bar A=(\nb\bar\Phi)^{-1}$, $\bar\Dt=\pt+\bar v'\cdot\hd$, and
$\pt\bar\varphi+\bar v'\cdot\hd\bar\varphi=\bar v^3$.  Linearizing the closed
system \eqref{eq.h}, \eqref{eq.v}, \eqref{eq.mt}, \eqref{eq.phi}, and
\eqref{eq.q} around $\bar U$ and introducing the linearized Alinhac good
unknowns
\begin{equation}\label{lin.GU}
\begin{gathered}
  s := \delta h - (\delta\varphi)\,\D_3^{\bar\Phi}\bar h,\qquad
  w^i := \delta v^i - (\delta\varphi)\,\D_3^{\bar\Phi}\bar v^i,\qquad
  \beta^i := \delta\mt^i - (\delta\varphi)\,\D_3^{\bar\Phi}\bar\mt^i,\\
  \widehat s := s - \Big(\frac{m}{2}+1\Big)\si\bar\psi^{-m}|\bar\mt|^2
                (\delta\varphi)\,\D_3^{\bar\Phi}\si,
\end{gathered}
\end{equation}
every first derivative of $\delta\varphi$ cancels identically from the
principal part, yielding the first-order degenerate symmetric hyperbolic
system $\mathcal L_{\bar U} V = G$ for
$V:=(\widehat s,w,\beta,\delta\varphi,\delta q)$:
\begin{subequations}\label{lin.sys}
\begin{align}
  &\bar\Dt\widehat s + (\gamma-1)\bar h\,\dv_{\bar\Phi} w
    + w\cdot\nb_{\bar\Phi}\bar h + \mathcal C_1(\bar U)\,V = G_1, \label{lin.h}\\
  &\bar\Dt w^i + \D_i^{\bar\Phi}\widehat s
    - \si^2\bar\psi^{-m}\Big((\bar\mt\cdot\nb_{\bar\Phi})\beta^i
      - \bar\mt^l\D_i^{\bar\Phi}\beta^l\Big) + \mathcal C_2^i(\bar U)\,V = G_2^i,
    \label{lin.v}\\
  &\bar\Dt\beta^i + (\dv_{\bar\Phi} w)\,\bar\mt^i
    - (\bar\mt\cdot\nb_{\bar\Phi})w^i + \mathcal C_3^i(\bar U)\,V = G_3^i,
    \label{lin.B}\\
  &\bar\Dt(\delta\varphi) - w^3 + w'\cdot\hd\bar\varphi
    + \mathcal C_4(\bar U)\,\delta\varphi = G_4, \label{lin.phi}\\
  &\bar\Dt(\delta q) + w'\cdot\hd\bar q
    + \mathcal C_5(\bar U)\,\delta\varphi = G_5, \label{lin.q}
\end{align}
\end{subequations}
where the lower-order operators $\mathcal C_j(\bar U)$ incorporate
derivatives of the background residuals and the right-hand sides $G_j$
include the fourth forcing component. At intermediate trial states where
the background residuals need not vanish, suppressing bars and setting
$Z=\D_3^\Phi$, $R=\Dt h+(\gamma-1)h\dvPhi v$, $\rho_*=R/h$, and
$K=\Dt\varphi-v^3$, the displacement coefficient in the first row
contains
\[
 ZR-(ZK)Zh=hZ\rho_*+(\rho_*-ZK)Zh .
\]
At $K=0$ the second summand can retain a nonzero boundary trace,
producing an obstruction from $L^2_m$ to $L^2_{m-1}$; normalizing the
enthalpy residual by $\psi^{-1}R$ cancels this term at $K=0$ and leaves
a displacement coefficient divisible by $\si$. The precise residual
formulas, admissibility conditions, and normalized inverse are derived
in the next section.

Define the weighted $L^2$ Hilbert space
\[
  \mathcal X_0 := L^2_{m-1}(\Om)\times L^2_m(\Om;\R^3)
  \times L^2_{m+2}(\Om;\R^3)\times L^2_m(\Om)\times L^2_{m+2}(\Om),
\]
equipped with the time-dependent equivalent inner product
\begin{equation}\label{def.X0}
  \langle V,\widetilde V\rangle_{\mathcal X_0(t)}
  := \int_\Om\Big(\frac{1}{\gamma-1}\bar h^{m-1}\bar J\,\widehat s\tilde s
     + \bar h^m\bar J\,w\cdot\tilde w
     + \bar W_0\bar J\,\beta\cdot\tilde\beta
     + \bar h^m\bar J\,\delta\varphi\,\delta\tilde\varphi
     + \bar h^{m+2}\bar J\,\delta q\,\delta\tilde q\Big)\dd x,
\end{equation}
where $\bar W_0:=\bar h^m\si^2\bar\psi^{-m}=(m+1)^m\si^{m+2}$.
More generally, for any integer $s\ge0$, equip the product space
\[
  \mathcal X_s := \mathcal H^s_{m-1}(\Om)\times\mathcal H^s_m(\Om;\R^3)
  \times\mathcal H^s_{m+2}(\Om;\R^3)\times\mathcal H^s_m(\Om)\times\mathcal H^s_{m+2}(\Om)
\]
with the natural norm
\[
  \|V\|_{\mathcal X_s}^2
  := \|\widehat s\|_{\mathcal H^s_{m-1}}^2 + \|w\|_{\mathcal H^s_m}^2
   + \|\beta\|_{\mathcal H^s_{m+2}}^2 + \|\delta\varphi\|_{\mathcal H^s_m}^2
   + \|\delta q\|_{\mathcal H^s_{m+2}}^2 ,
\]
and set $s_0:=2\lceil m\rceil+11$.

\begin{proposition}[Triangular recovery of raw and good variations]\label{prop.lin.GU.iso}
Let $\bar U$ be a smooth background satisfying \eqref{geom.nondeg}, and let
$\delta U=(\delta h,w_{\rm raw},\beta_{\rm raw},\delta\varphi,\delta q)$
be a raw variation.  Define $V=(\widehat s,w,\beta,\delta\varphi,\delta q)$ by
\eqref{lin.GU}.  Then the transformation is pointwise triangular and has the
explicit inverse
\begin{align}\label{lin.GU.inverse}
 \delta h&=\widehat s+\delta\varphi\,\D_3^{\bar\Phi}\bar h
 +\Big(\frac m2+1\Big)\si\bar\psi^{-m}|\bar\mt|^2
       (\delta\varphi)\D_3^{\bar\Phi}\si,\\
 w_{\rm raw}^i&=w^i+(\delta\varphi)\D_3^{\bar\Phi}\bar v^i,
 \qquad
 \beta_{\rm raw}^i=\beta^i+(\delta\varphi)\D_3^{\bar\Phi}\bar\mt^i.
\end{align}
In particular, no inversion of a coefficient vanishing at $\Ga_\pm$ is
required. For fixed smooth backgrounds and integer $s\ge0$,
\begin{equation}\label{lin.GU.tame}
\begin{aligned}
 \|V\|_{\mathcal X_s}
 &\le C_{s,\bar U}\big(\|\delta U\|_{\mathcal X_s^{\rm raw}}
 +\|\delta\varphi\|_{\mathcal H^{s+1}_m}\big),\\
 \|\delta U\|_{\mathcal X_s^{\rm raw}}
 &\le C_{s,\bar U}\big(\|V\|_{\mathcal X_s}
 +\|\delta\varphi\|_{\mathcal H^{s+1}_m}\big).
\end{aligned}
\end{equation}
Here $\mathcal X_s^{\rm raw}$ uses the same weights on raw variations.
\end{proposition}

\begin{proof}
The inverse formulas follow by solving the definitions in \eqref{lin.GU} in
the order $\delta\varphi$, then $(w_{\rm raw},\beta_{\rm raw})$, and finally
$\delta h$.  This is triangular: the coefficient of each raw component is
exactly one.  In particular, the transformation does not require division by
$\si$, $\bar h$, or a normal component of the magnetic field.  Applying the Leibniz rule to the three products in \eqref{lin.GU} and
\eqref{lin.GU.inverse}, and using bounded derivatives of the fixed
coefficients together with \eqref{hardy.step} to place $\delta\varphi$ in
$\mathcal H^s_{m-1}$, gives \eqref{lin.GU.tame}.
\end{proof}

\subsection{Weighted spectral calculus}

For any $\nu>-1$, consider the self-adjoint degenerate elliptic operator on
$L^2_\nu(\Om)$:
\begin{equation}\label{def.Lnu}
  \mathcal L_\nu F := -\si^{-\nu}\D_3\big(\si^{\nu+1}\D_3 F\big) - \Delta_{\T^2} F
  = -\si\D_3^2 F - (\nu+1)(\D_3\si)\D_3 F - \Delta_{\T^2} F .
\end{equation}
Its eigenfunctions are the products
$\phi_{\ell,\xi'}^{(\nu)}(x) := c_{\ell,\nu} P_\ell^{(\nu,\nu)}(x_3)\,e^{i\xi'\cdot x'}$
with $c_{\ell,\nu}>0$ chosen for unit $L^2_\nu$ norm
($\ell\in\N_0$, $\xi'\in\mathbb{Z}^2$), where $P_\ell^{(\nu,\nu)}$ are the
symmetric Jacobi polynomials of degree $\ell$ on $[-1,1]$, with eigenvalues
$\lambda_{\ell,\xi'}^{(\nu)} = \ell(\ell+2\nu+1) + |\xi'|^2 \ge 0$.
Differentiating \eqref{def.Lnu} inductively in $x_3$ and $x'$ gives the exact
commutation relation
\begin{equation}\label{Lnu.comm}
  \D_3^k\hd^j\big(\mathcal L_\nu F\big)
  = \mathcal L_{\nu+k}\big(\D_3^k\hd^j F\big) + k(2\nu+k+1)\,\D_3^k\hd^j F
  \qquad (k,j\in\N_0).
\end{equation}
Consequently, the eigenbasis $\{\phi_{\ell,\xi'}^{(\nu)}\}$ is
\emph{simultaneously orthogonal} in $\mathcal H^s_\nu(\Om)$ for every $s\ge0$,
with norm equivalence
\begin{equation}\label{Lnu.norm}
  \|F\|_{\mathcal H^s_\nu}^2
  \asymp_{\nu,s} \sum_{\ell\in\N_0,\,\xi'\in\mathbb{Z}^2}
    \big(1 + \lambda_{\ell,\xi'}^{(\nu)}\big)^s\,|\hat F_{\ell,\xi'}^{(\nu)}|^2,
\end{equation}
where $\hat F_{\ell,\xi'}^{(\nu)}$ are the coefficients in the
orthonormal basis. To see this equivalence also for weak derivatives,
write $p_\ell^\nu$ for the normalized Jacobi polynomial with
positive leading coefficient. By orthogonality and integration by parts,
\[
 \D_3 p_\ell^\nu=\sqrt{\ell(\ell+2\nu+1)}\,p_{\ell-1}^{\nu+1}
 \quad(\ell\ge1).
\]
Indeed, testing the derivative against a polynomial of degree
below $\ell-1$ transfers the derivative to the product of that
polynomial and $\si^{\nu+1}$, giving $\si^\nu$ times a polynomial
of degree below $\ell$. The eigenvalue identity fixes the norm.
For a weak derivative the same coefficient rule follows by testing
against $\si^{\nu+1}p_j^{\nu+1}$ times a cutoff removing collars of
width $\epsilon$. The derivative of the cutoff contributes at most
$C_j\epsilon^{(\nu+1)/2}\|F\|_{L^2_\nu}$ by Cauchy--Schwarz,
since $\si=O(\epsilon)$ there. The other terms converge by weighted
integrability. Iteration and Parseval give the derivative factors
\[
 \prod_{a=0}^{k-1}(\ell-a)(\ell+2\nu+1+a)
 \qquad(\ell\ge k)
\]
in the squared norm at normal order $k$, with zero contribution
for $\ell<k$. Including the horizontal Fourier factors and summing
through order $s$ gives \eqref{Lnu.norm}, since for $\ell\ge s$
the $s$-th normal factor is comparable to $(1+\ell)^{2s}$
and bounded degrees are covered by the lower orders.
Conversely finite spectral sums of a sequence with finite right
side converge with every indicated derivative in its weighted
space, hence also distributionally in the interior.
This proves density of the finite sums and the equivalence for
each nonnegative integer $s$. We use the self-adjoint realization
defined by this basis, including when $-1<\nu<0$.

For any $\theta\ge1$, defining the spectral projection

\[
  \Pi_\theta^{(\nu)} F
  := \sum_{\lambda_{\ell,\xi'}^{(\nu)}\le \theta^2}
     \hat F_{\ell,\xi'}^{(\nu)}\,\phi_{\ell,\xi'}^{(\nu)} \in C^\infty(\bar\Om),
\]
\eqref{Lnu.norm} immediately yields the exact Nash--Moser smoothing estimates
for all $s_2\ge s_1\ge0$:
\begin{equation}\label{NM.smooth}
  \|\Pi_\theta^{(\nu)} F\|_{\mathcal H^{s_2}_\nu}
  \le C\,\theta^{s_2-s_1}\|F\|_{\mathcal H^{s_1}_\nu},
  \qquad
  \|(\mathrm{Id}-\Pi_\theta^{(\nu)})F\|_{\mathcal H^{s_1}_\nu}
  \le C\,\theta^{-(s_2-s_1)}\|F\|_{\mathcal H^{s_2}_\nu}.
\end{equation}

\begin{lemma}[Finite-band Jacobi commutator on the spectral boundary shell]
\label{lem.jacobi.shell}
Fix $\nu>-1$, an integer $N\ge0$, and $\theta\ge1$.  Let
$\Pi_\theta^{(\nu)}$ be the joint Fourier--Jacobi projection defined above,
and choose $C_\nu>0$ sufficiently large.  Define the spectral shell projection
$Q_{\theta}^{(\nu)}$ by retaining precisely those modes for which
\[
  \big|\lambda_{\ell,\xi'}^{(\nu)}-\theta^2\big|
       \le C_\nu(1+\theta).
\]
Then, initially for finite Jacobi--Fourier sums and hence by density for
$F\in\mathcal H^{N+1}_\nu(\Om)$,
\begin{equation}\label{jacobi.shell.comm}
  \big\|[\si\D_3,\Pi_\theta^{(\nu)}]F\big\|_{\mathcal H^N_\nu}
  \le C_{\nu,N}\big\|Q_{\theta}^{(\nu)}F\big\|_{\mathcal H^{N+1}_\nu}.
\end{equation}
In particular, for each fixed $F\in\mathcal H^{N+1}_\nu$,
\[
  \big\|[\si\D_3,\Pi_\theta^{(\nu)}]F\big\|_{\mathcal H^N_\nu}
       \longrightarrow0\qquad(\theta\to\infty).
\]
The convergence is a tail statement for each fixed datum; it is not uniform
on the unit ball of $\mathcal H^{N+1}_\nu$.
\end{lemma}

\begin{proof}
Write the normalized one-dimensional Jacobi basis as
$\{p_\ell^{(\nu)}\}_{\ell\ge0}$.  The standard symmetric Jacobi recurrence
for multiplication by $1-x_3^2$ followed by differentiation gives
\[
  (1-x_3^2)\partial_3p_\ell^{(\nu)}
   =c_{\ell,+}^{(\nu)}p_{\ell+1}^{(\nu)}
    +c_{\ell,-}^{(\nu)}p_{\ell-1}^{(\nu)},
  \qquad
  |c_{\ell,+}^{(\nu)}|+|c_{\ell,-}^{(\nu)}|
       \le C_\nu(1+\ell),
\]
with the second term omitted for $\ell=0$.  Thus $\si\D_3$ preserves each
horizontal Fourier frequency and changes the Jacobi degree by exactly one.
For a coefficient connecting degrees $\ell$ and $\ell\pm1$, the commutator
coefficient is the recurrence coefficient multiplied by
\[
  \mathbf 1_{\{\lambda_{\ell,\xi'}^{(\nu)}\le\theta^2\}}
  -\mathbf 1_{\{\lambda_{\ell\pm1,\xi'}^{(\nu)}\le\theta^2\}}.
\]
It vanishes unless the two adjacent eigenvalues lie on opposite sides of the
cutoff.  Since
\[
 |\lambda_{\ell\pm1,\xi'}^{(\nu)}-
       \lambda_{\ell,\xi'}^{(\nu)}|
       \le C_\nu(1+\ell),
\]
a crossing pair necessarily lies in the shell defined above after increasing
$C_\nu$.  On this shell, the adjacent spectral weights are comparable and
$1+\ell\le C_\nu(1+\lambda_{\ell,\xi'}^{(\nu)})^{1/2}$.
Consequently, each commutator coefficient, multiplied by the target
$\mathcal H^N_\nu$ spectral weight, is bounded by the corresponding source
$\mathcal H^{N+1}_\nu$ spectral weight.  The finite overlap of the two
neighboring-degree shifts and the norm equivalence \eqref{Lnu.norm} yield
\eqref{jacobi.shell.comm}.  Finally, the shell escapes to infinity as
$\theta\to\infty$, so its $\mathcal H^{N+1}_\nu$ tail tends to zero for each
fixed $F\in\mathcal H^{N+1}_\nu$.
\end{proof}

\subsection{The magnetic data norm.}
Write $\kappa=m/2+1$, $\lambda=m+2$ and $\si'=\D_3\si$.
For instance, on the $2\pi$-periodic torus the field
\[
 \tilde b_0=\big(-(\kappa+1)\si'\sin x_1,\,0,\,\si\cos x_1\big)
\]
has $\dv\tilde b_0=-\kappa\si'\cos x_1$ and
$\dv(\si^\kappa\tilde b_0)=0$. One can add any smooth field
$(\D_2 G,-\D_1 G,0)$, with $G$ depending on all three coordinates.

The divergence norm in \eqref{data.reg} imposes additional regularity
even under the weighted divergence constraint. To see this, fix a
nonzero $\eta\in C_c^\infty((1,2))$. For large dyadic integers $j$ put
\[
 \begin{aligned}
 g_j&=j^{\lambda+1-N}\eta(j^2(1-x_3)),\qquad
 b_j^3=\si g_j\cos(jx_1),\quad b_j^2=0,\\
 b_j^1&=-j^{-1}\big(\si\D_3g_j+(\kappa+1)\si'g_j\big)\sin(jx_1).
 \end{aligned}
\]
Then $\dv b_j=-\kappa\si'g_j\cos(jx_1)$ and $\dv(\si^\kappa b_j)=0$.
On the support, $\si\asymp j^{-2}$. The square root of the base
weight and the square root of the layer thickness contribute
$j^{-\lambda-1}$. Each horizontal derivative uses $j$, and each
normal derivative takes $j^2$ with a compensating $j^{-1}$ from the
weight. The same scaling applies to $\si\D_3g_j$ as to
$g_j$. Thus
\[
 \|b_j\|_{\mathcal H^N_\lambda}\lesssim j^{-1},\qquad
 \|\dv b_j\|_{\mathcal H^N_\lambda}\asymp1 ,
\]
where the lower bound follows from $\D_1^N$ and $|\si'|\gtrsim1$
on the layers. Their disjoint supports show that $\sum_j b_j$
belongs to $\mathcal H^N_\lambda$ and satisfies the constraint, while
its divergence fails to belong to $\mathcal H^N_\lambda$.
\begin{lemma}[Smooth divergence-free data approximation]\label{lem.data.approx}
Let $(u_0,\tilde b_0)$ satisfy \eqref{data.reg} with $N\ge 2\lceil m\rceil+11$.
Then there exists a sequence of smooth data
$(u_0^\delta,\tilde b_0^\delta)\in C^\infty(\bar\Om;\R^3)\times C^\infty(\bar\Om;\R^3)$
($\delta\in(0,1]$) satisfying $\dv(\si^{\frac{m}{2}+1}\tilde b_0^\delta)\equiv0$
on $\Om$ such that as $\delta\to0$,
\begin{equation}\label{data.conv}
  \|u_0^\delta - u_0\|_{\mathcal H^N_m}
  + \|\tilde b_0^\delta - \tilde b_0\|_{\mathcal H^N_{m+2}}
  + \|\dv\tilde b_0^\delta - \dv\tilde b_0\|_{\mathcal H^N_{m+2}} \longrightarrow 0 .
\end{equation}
\end{lemma}

\begin{proof}
Set $u_0^\delta := \Pi_{1/\delta}^{(m)} u_0 \in C^\infty(\bar\Om;\R^3)$; by
\eqref{Lnu.norm}, $u_0^\delta\to u_0$ in $\mathcal H^N_m$.  For $\tilde b_0$,
recall from \eqref{b0.tang} that $\tilde b_0^3|_{\Ga_\pm}=0$ and
$\dv\tilde b_0 = -(\frac{m}{2}+1)(\D_3\si)\tilde b_0^3/\si$.  Setting
$\hat b_0^3 := \tilde b_0^3/\si$, we have $\hat b_0^3\in\mathcal H^N_{m+2}(\Om)$
(near $\Ga_\pm$, $\hat b_0^3=-\dv\tilde b_0/((\frac{m}{2}+1)\D_3\si)$ where
$|\D_3\si|\ge1$, while in the interior $\si\ge\frac12$).  Moreover, integrating
$\D_1\tilde b_0^1+\D_2\tilde b_0^2 = -\si^{-\frac{m}{2}-1}\D_3(\si^{\frac{m}{2}+1}\tilde b_0^3)$
over $\T^2$ shows that $\int_{\T^2}\hat b_0^3(x',x_3)\dd x'\equiv0$.
Decompose the horizontal field $\tilde b_0'=(\tilde b_0^1,\tilde b_0^2)$ on
$\T^2$ for each $x_3\in(-1,1)$ via its two-dimensional Helmholtz decomposition
$\tilde b_0' = \tilde b_{0,\rm df}' + \hd\Delta_{\T^2}^{-1}(\hd\cdot\tilde b_0')$,
where $\hd\cdot\tilde b_{0,\rm df}'\equiv0$.  Define
\[
  \hat b_0^{3,\delta} := J_{m+2,0}\hat b_0^3,\qquad
  \tilde b_0^{3,\delta} := \si\,\hat b_0^{3,\delta},\qquad
  \tilde b_0'^{,\delta} := J_{m+2,0}\tilde b_{0,\rm df}'
    - \hd\Delta_{\T^2}^{-1}\Big(\D_3\tilde b_0^{3,\delta}
      + \Big(\frac{m}{2}+1\Big)(\D_3\si)\,\hat b_0^{3,\delta}\Big).
\]
Here $J_{\lambda,0}=\chi(\mathcal L_\lambda/\theta^2)$,
$\lambda=m+2$, $\theta=1/\delta$, with $\chi$ smooth, compactly
supported and equal to one near zero. It preserves the subspace
of functions with zero horizontal mean and commutes with the
horizontal Helmholtz operators. Hence the divergence
constraint holds exactly, and $\dv\tilde b_0^\delta$ converges in
$\mathcal H^N_{m+2}$ by the formula in terms of $\hat b_0^{3,\delta}$.

We detail the horizontal convergence, since the right side of
\eqref{jacobi.shell.comm} would require one extra order on the argument.
Put $L=\si\D_3$ and $J_\theta=J_{\lambda,0}$. For every
$F\in\mathcal H^N_\lambda$ we have
\[
 [L,J_\theta]F\longrightarrow0\quad\text{in }\mathcal H^N_\lambda .
\]
Indeed, the recurrence in Lemma~\ref{lem.jacobi.shell} couples only
neighboring degrees at each horizontal frequency. Its entries are
$O(1+\ell)$. A nonzero cutoff difference requires
$\ell+|\xi'|\le C\theta$, and the mean value theorem bounds this
difference by $C(1+\ell)\theta^{-2}$. Their product is uniformly
bounded. The neighboring spectral weights in \eqref{Lnu.norm}
are comparable, and each row and column has at most two entries.
This proves a uniform bound on $\mathcal H^N_\lambda$.
The commutator vanishes eventually on each finite sum, proving the
claim by density.

Set $g=\hat b_0^3$ and $T=\hd\Delta_{\T^2}^{-1}$ on functions of
zero horizontal mean. The constraint gives
\[
 TLg=-T\hd\cdot\tilde b_0'-(\kappa+1)T(\si'g)
       \in\mathcal H^N_\lambda .
\]
Hence $TLJ_\theta g=J_\theta TLg+T[L,J_\theta]g\to TLg$ at this
order. The identity holds first for finite sums and then by
approximation at order $N-1$, since $L$ loses at most one order.
The remaining profile term converges by boundedness of multiplication
by $\si'$. This proves \eqref{data.conv}.
\end{proof}

\section{Coupled Jacobi regularization and the linearized enthalpy equation}
\label{sec.reg}
Throughout this section and the remainder of the paper we write
$\sigma=\si$ and $\mathscr L_\nu=\mathcal L_\nu$ for the realization
defined by the basis in Section~\ref{sec.lwp}.
\subsection{Scalar spectral estimates}

\begin{lemma}[Smooth spectral-cutoff commutator identity]
\label{lem.smooth.spectral.commutator}
Let $\mathscr L_\nu$ be the nonnegative self-adjoint realization in
$L^2_\nu(\Om)$ of
\[
 \mathscr L_\nu=-\si^{-\nu}\D_3(\si^{\nu+1}\D_3)-\Delta_{\T^2},
\]
with the Jacobi--Fourier eigenbasis and eigenvalues
$\lambda_{\ell,\xi'}^{(\nu)}$ specified above.  Let
$\chi\in C_c^\infty([0,\infty))$ be constant near $0$, and set
\[
 J_\theta^{(\nu)}=\chi(\mathscr L_\nu/\theta^2),\qquad \theta\ge1.
\]
For the Fourier representation below choose a smooth compactly
supported extension of $\chi$ to $\R$, possible since $\chi$ is
constant near zero. Only its restriction to $[0,\infty)$ enters
the spectral multiplier. For a smooth coefficient $a$ and finite spectral sums
$F$, the matrix elements satisfy the exact identity
\[
 \big([J_\theta^{(\nu)},a]F\big)_\lambda
 =\sum_\mu\left[
 \chi\!\left(\frac{\lambda_\lambda}{\theta^2}\right)
 -\chi\!\left(\frac{\lambda_\mu}{\theta^2}\right)
 \right]a_{\lambda\mu}F_\mu.
\]
In particular,
\[
 \left|
 \chi\!\left(\frac{\lambda_\lambda}{\theta^2}\right)
 -\chi\!\left(\frac{\lambda_\mu}{\theta^2}\right)
 \right|
 \le
 \|\chi'\|_{L^\infty}
 \frac{|\lambda_\lambda-\lambda_\mu|}{\theta^2}.
\]
Moreover, on the common operator core,
\[
 [J_\theta^{(\nu)},a]
 =\frac{i}{\theta^2}\int_{\mathbb R}
   \widehat\chi(t)\int_0^t
 e^{i(t-r)\mathscr L_\nu/\theta^2}
 [\mathscr L_\nu,a]\,
 e^{ir\mathscr L_\nu/\theta^2}\,dr\,dt,
\]
where the Fourier transform convention is chosen so that
$\chi(z)=\int_{\mathbb R}\widehat\chi(t)e^{itz}\,dt$.
The identity is understood first on finite spectral sums and then on any
domain on which the right-hand side is bounded.
\end{lemma}

\begin{proof}
The matrix formula follows by applying the spectral multiplier to the
target and source indices separately.  The scalar estimate is the mean
value theorem.  For the integral identity, use the Fourier representation
of $\chi$ and the Duhamel commutator formula
\[
 [e^{itA},a]
 =i\int_0^t e^{i(t-r)A}[A,a]e^{irA}\,dr
\]
with $A=\mathscr L_\nu/\theta^2$.  This gives the stated formula on the
common core.  No boundedness assertion for the right-hand side is implicit
in the identity.
\end{proof}

\begin{remark}[Structure of the degenerate elliptic commutator]
\label{rem.Lnu.mult.comm}
For smooth $a$ and smooth $F$, direct differentiation gives
\[
 [\mathscr L_\nu,a]F
 =-2\si\,(\D_3a)\D_3F
  -\left(\si\,\D_3^2a+(\nu+1)(\D_3\si)\D_3a\right)F
  -2\nabla'a\cdot\nabla'F-(\Delta'a)F.
\]
The commutator therefore uses one weighted derivative of the argument.
To apply the scalar cutoff bound to $\si\D_3F$ we must control its
form norm. At energy order, where no derivative of the argument is
available, the coupled acoustic and magnetic operators must be estimated
jointly.
\end{remark}

\begin{lemma}[Weighted first-order bound for the elliptic multiplication commutator]
\label{lem.Lnu.a.form}
Fix $\nu>-1$ and let
\[
 \|F\|_{\mathfrak V_\nu}^2
 :=\|F\|_{L^2_\nu}^2
   +\|\si^{1/2}\D_3F\|_{L^2_\nu}^2
   +\|\nabla'F\|_{L^2_\nu}^2,
 \qquad
 \|F\|_{L^2_\nu}^2:=\int_\Om \si^\nu |F|^2\,dx.
\]
If $a\in W^{2,\infty}(\Om)$, then for every smooth $F$,
\[
 \|[\mathscr L_\nu,a]F\|_{L^2_\nu}
 \le C_{\nu}\|a\|_{W^{2,\infty}}\,
       \|F\|_{\mathfrak V_\nu}.
\]
The constant is independent of any spectral cutoff.
\end{lemma}

\begin{proof}
Use the exact formula in Remark~\ref{rem.Lnu.mult.comm}.  Since
$0\le\si\le1$ and $|\D_3\si|\le2$, the principal normal term satisfies
\[
 \|\si(\D_3a)\D_3F\|_{L^2_\nu}^2
 \le \|\D_3a\|_{L^\infty}^2
       \int_\Om\si^{\nu+2}|\D_3F|^2\,dx
 \le \|\D_3a\|_{L^\infty}^2
       \|\si^{1/2}\D_3F\|_{L^2_\nu}^2.
\]
The horizontal first-order term is bounded by
$2\|\nabla'a\|_{L^\infty}\|\nabla'F\|_{L^2_\nu}$.
The two zeroth-order terms are bounded by
$C_\nu\|a\|_{W^{2,\infty}}\|F\|_{L^2_\nu}$.
Combining these estimates proves the claim.
\end{proof}

\begin{corollary}[A graph-domain estimate for the smooth spectral commutator]
\label{cor.smooth.comm.graph}
Let $\chi\in C_c^\infty([0,\infty))$ be as in
Lemma~\ref{lem.smooth.spectral.commutator} and let
$a\in W^{2,\infty}(\Om)$. Then
\[
 \|[J_\theta^{(\nu)},a]F\|_{L^2_\nu}
 \le C_{\chi,\nu}\theta^{-2}
       \|a\|_{W^{2,\infty}}\|F\|_{\mathfrak V_\nu},
 \qquad \theta\ge1.
\]
\end{corollary}

\begin{proof}
First pair two finite spectral sums. The matrix elements of
$[\mathscr L_\nu,a]$ are the eigenvalue differences times those
of multiplication by $a$, by integration by parts with vanishing
normal flux $\si^{\nu+1}$. This calculation is valid for
$W^{2,\infty}$ coefficients by the weak product rule. The scalar
Fourier formula for each pair of eigenvalues gives the Duhamel
formula of Lemma~\ref{lem.smooth.spectral.commutator} in this
pairing. The group
$e^{ir\mathscr L_\nu/\theta^2}$ is unitary on $L^2_\nu$ and preserves the
quadratic-form norm $\mathfrak V_\nu$, since it is generated by the
self-adjoint operator associated with that form.  Lemma~\ref{lem.Lnu.a.form}
therefore bounds the integrand by
$C_\nu\|a\|_{W^{2,\infty}}\|F\|_{\mathfrak V_\nu}$, uniformly in $r$.
Taking absolute values in the $t,r$ integrals gives
\[
 \|[J_\theta^{(\nu)},a]F\|_{L^2_\nu}
 \le C_\nu\theta^{-2}\|a\|_{W^{2,\infty}}
       \|F\|_{\mathfrak V_\nu}
       \int_{\mathbb R}|t|\,|\widehat\chi(t)|\,dt,
\]
and the last integral is finite because $\chi$ is smooth and compactly
supported. The estimate first follows by duality against finite
sums. By \eqref{Lnu.norm} these sums are dense in the form norm,
and the integral defines a continuous map from the form space to
$L^2_\nu$. The left side is continuous there as well, since $a$
is bounded. Thus the identity and estimate extend by density.
\end{proof}

\begin{lemma}[Form norm of the normal transport field]
\label{lem.reg.base.normal.transport.base.graph}
Let $\nu>-1$ and let $F$ be smooth. Set $G=\sigma\D_3F$ and
\[
\|G\|_{\mathfrak V_\nu}^2
=\|G\|_{L^2_\nu}^2+\|\sigma^{1/2}\D_3G\|_{L^2_\nu}^2
+\|\nabla'G\|_{L^2_\nu}^2.
\]
Then
\begin{equation}
\|\sigma\D_3F\|_{\mathfrak V_\nu}
\le C_\nu\|F\|_{\mathcal H^2_\nu}.
\label{eq.reg.base.base.graph}
\end{equation}
\end{lemma}
\begin{proof}
Since $0\le\sigma\le1$,
\[
\|G\|_{L^2_\nu}
=\|\D_3F\|_{L^2_{\nu+2}}
\le\|\D_3F\|_{L^2_{\nu+1}}.
\]
Also $\D_3G=(\D_3\sigma)\D_3F+\sigma\D_3^2F$, whence
\[
\begin{aligned}
\|\sigma^{1/2}\D_3G\|_{L^2_\nu}
&\le2\|\D_3F\|_{L^2_{\nu+1}}
+\|\D_3^2F\|_{L^2_{\nu+3}}\\
&\le2\|\D_3F\|_{L^2_{\nu+1}}
+\|\D_3^2F\|_{L^2_{\nu+2}}.
\end{aligned}
\]
Finally,
\[
\|\nabla'G\|_{L^2_\nu}
=\|\nabla'\D_3F\|_{L^2_{\nu+2}}
\le\|\nabla'\D_3F\|_{L^2_{\nu+1}}.
\]
All right-hand terms are components of $\mathcal H^2_\nu$
by \eqref{def.HN}. This proves the claim.
\end{proof}

\begin{lemma}[Multiplication on the Jacobi form domain]
\label{lem.reg.base.mult.form}
Let $\nu>-1$ and $a\in W^{2,\infty}(\Om)$. Multiplication by $a$
maps $\mathfrak V_\nu$ continuously into itself, and
\begin{equation}
\|[\mathscr L_\nu,a]G\|_{L^2_\nu}
\le C_\nu\|a\|_{W^{2,\infty}}\|G\|_{\mathfrak V_\nu}.
\label{eq.reg.base.form.comm}
\end{equation}
\end{lemma}
\begin{proof}
The product rule controls $\|aG\|_{\mathfrak V_\nu}$ by
$C\|a\|_{W^{1,\infty}}\|G\|_{\mathfrak V_\nu}$ on smooth arguments.
By \eqref{Lnu.norm} at order one, finite spectral sums are dense
in this form space. Lemma~\ref{lem.Lnu.a.form} therefore extends
the commutator from finite sums to a bounded map
$\mathfrak V_\nu\to L^2_\nu$. The two extensions agree with their
distributional formulas in the interior.
\end{proof}

\begin{theorem}[Scalar normal coefficient commutator]
\label{thm.reg.base.base.normal.offdiag}
Let $\nu>-1$, $\chi\in C_c^\infty([0,\infty))$ be constant near zero,
and $J_\theta^{(\nu)}=\chi(\mathscr L_\nu/\theta^2)$, $\theta\ge1$.
For $a\in W^{2,\infty}(\Om)$ and smooth $F$,
\begin{equation}
\|[J_\theta^{(\nu)},a]\sigma\D_3F\|_{L^2_\nu}
\le C_{\nu,\chi}\theta^{-2}
\|a\|_{W^{2,\infty}}\|F\|_{\mathcal H^2_\nu}.
\label{eq.reg.base.base.normal.offdiag}
\end{equation}
\end{theorem}
\begin{proof}
Set $G=\sigma\D_3F$. Lemma~\ref{lem.reg.base.normal.transport.base.graph}
places $G$ in $\mathfrak V_\nu$ with the stated norm bound.
Corollary~\ref{cor.smooth.comm.graph} gives
\[
\|[J_\theta^{(\nu)},a]G\|_{L^2_\nu}
\le C_{\nu,\chi}\theta^{-2}
\|a\|_{W^{2,\infty}}\|G\|_{\mathfrak V_\nu},
\]
which proves \eqref{eq.reg.base.base.normal.offdiag}.
\end{proof}

\begin{corollary}[Application to the geometric normal coefficients]
\label{cor.reg.base.geometric.normal}
Suppose $\bar J\ge1/2$ and
$\|\bar\varphi-x_3\|_{\mathcal H^{s_0}_m}\le M$.
Then for $a=\bar A_i^3$ and $\nu\in\{m-1,m,m+2\}$,
\begin{equation}
\|[J_\theta^{(\nu)},\bar A_i^3]\sigma\D_3F\|_{L^2_\nu}
\le C_{m,M,\chi}\theta^{-2}\|F\|_{\mathcal H^2_\nu}.
\label{eq.reg.base.geometric.normal}
\end{equation}
\end{corollary}
\begin{proof}
By \eqref{unw.embed}, $\bar\varphi-x_3$ is bounded in $H^5$.
The embedding $H^4\hookrightarrow W^{2,\infty}$,
the lower bound on $\bar J$, and the explicit inverse matrix in
\eqref{def.AJ} give $\|\bar A_i^3\|_{W^{2,\infty}}\le C_{m,M}$.
Apply Theorem~\ref{thm.reg.base.base.normal.offdiag}.
\end{proof}

\subsection{The coupled estimate at energy order}

Here and below $\sigma=\si$, $\alpha=\gamma-1=1/m$, $H=\bar h/\sigma$,
$b=\bar\mt$, $d=\bar\psi^{-m}$, and $A_i^r=\bar A_i^r$.
Write $E_\nu=L^2_\nu$, $V_\nu=\mathfrak V_\nu$ and use $E_\nu$
as pivot for $V_\nu^*$. Take a real smooth compactly supported
$\chi$ with $\chi=1$ near zero. The shifts in
\[
 J_{\nu,c}=\chi((\mathscr L_\nu+c)/\theta^2),\qquad c\ge0,
\]
are fixed independently of $\theta\ge1$. Constants may depend on these
shifts. The cutoff here acts on the good unknowns. In particular,
$\widehat s$ need not vanish on a face even when $\delta h$ does.
These cutoffs regularize the energy equations.

\begin{lemma}[One derivative in the receiving space]\label{lem.reg.coup.res}
For $\nu>-1$ and $a\in W^{2,\infty}$,
\begin{equation}
 \|[J_{\nu,c},a]\|_{E_\nu\to V_\nu}
 +\|[J_{\nu,c},a]\|_{V_\nu^*\to E_\nu}
 \le C\|a\|_{W^{2,\infty}}.
 \label{eq.reg.coup.res}
\end{equation}
Both maps converge strongly to zero in the indicated spaces.
\end{lemma}
\begin{proof}
Put $R=(1+(\mathscr L_\nu+c)/\theta^2)^{-1}$.
By the eigenvalue formula, $\|R\|_{E_\nu\to V_\nu}\le C\theta$.
The form identity from \eqref{eq.reg.base.form.comm} gives
\[
 [R,a]=-\theta^{-2}R[\mathscr L_\nu,a]R .
\]
Indeed, one may test between finite sums and integrate by parts
with the vanishing factor $\sigma^{\nu+1}$, then extend by density.
Thus $[R,a]$ maps $E_\nu$ into $V_\nu$ uniformly. On $[0,1]$ set
$f(y)=\chi(y^{-1}-1)$ for $y>0$ and $f(0)=0$.
It is zero near zero and constant near one, so extend it smoothly
with compact support to the line. Now $J_{\nu,c}=f(R)$.
The Fourier commutator formula of Lemma~\ref{lem.smooth.spectral.commutator}
with generator $R$ requires only $\int |t\widehat f(t)|\,dt$,
since $e^{itR}$ is isometric on both spaces. Duality with $\bar a$
gives the other bound. For functions in $V_\nu$ the first convergence
follows from form boundedness of multiplication and spectral convergence
in $V_\nu$. For functions in $E_\nu$ the second follows by convergence
in $E_\nu$. Use density in the two source spaces.
\end{proof}

\begin{lemma}[Forward and reverse derivatives]\label{lem.reg.coup.pairs}
Let $\lambda=\nu+p$, $\nu>-1$, $p=1,2$, and $r=1,2,3$.
Between $E_\nu$ and $E_\lambda$ take the forward map $T_r=\D_r$
and the reverse map $S_r=-T_r^*$ on smooth functions. Thus
\begin{equation}
 S_r=\sigma^p\D_r+\mathbf1_{r=3}\lambda\sigma^{p-1}\sigma',
 \qquad \sigma'=\D_3\sigma .
 \label{eq.reg.coup.pair}
\end{equation}
For either direction $T$, writing $i,o$ for source and target exponents,
\begin{equation}
 \|J_{o,c_o}aT-aT J_{i,c_i}\|_{E_i\to E_o}
 \le C\|a\|_{W^{2,\infty}}.
 \label{eq.reg.coup.pair.bound}
\end{equation}
These differences tend strongly to zero. The conclusion also holds for
horizontal derivatives with $i=o$ and equal shifts.
\end{lemma}
\begin{proof}
Use normalized Jacobi polynomials. The inclusion $E_\nu\to E_{\nu+p}$
has norm at most one. Its column of degree $n$ can only have rows
$n,n-2,\ldots,n-2p$ with nonnegative index. Indeed, the target
inner product inserts the polynomial $\sigma^p$ of degree $2p$ in
the source weight, and parity removes odd differences. This argument
also works for $-1<\nu\le0$. Normal differentiation into $E_{\nu+1}$
has just row $n-1$, with coefficient of modulus
$\sqrt{n(n+2\nu+1)}$ by \eqref{def.Lnu} and \eqref{Lnu.comm}.
For $p=2$ follow it by one inclusion. Horizontal differentiation
is multiplication by $i\xi_r$ followed by inclusion.

For each nonzero entry the shifted eigenvalues differ by at most
$C(1+n)$ since the horizontal frequency is unchanged. If the cutoffs
differ, $n+|\xi'|\le C\theta$ by compact support and the bounded
degree displacement. Thus for $a=1$ the modulus of a forward
defect entry is bounded by
\[
 C(1+n+|\xi'|)(1+n)\theta^{-2}\le C .
\]
The number of entries in each row and column is bounded. This proves
the forward estimate, and taking adjoints proves the reverse one
since $\lambda>0$ eliminates the face term. Both defects eventually
vanish on any fixed finite spectral sum. Moreover the same bands,
without cutoff differences, show $T:V_i\to E_o$ and
$T:E_i\to V_o^*$ continuously, by the first-order size of the
entries and comparability of one plus the two eigenvalues.
For general $a$ use
\[
 J_{o,c_o}aT-aT J_{i,c_i}
 =[J_{o,c_o},a]T+a(J_{o,c_o}T-TJ_{i,c_i})
\]
and \eqref{eq.reg.coup.res}. Horizontal differentiation in a single
space commutes with its own cutoff and has the same two mapping
properties.
\end{proof}

\begin{theorem}[Coupled defects in the symmetrizer pairing]\label{thm.reg.coup.coupled}
Write $u=\widehat s$, $\zeta=\delta\varphi$, $z=\delta q$.
For $k\ge0$ put $l=m+k$ and use the product $\mathbb E_k$ with
exponents $(l-1,l,l+2,l,l+2)$ and multiplicities as in $\mathcal X_0$.
Let $\mathbb V_k$ be the corresponding product of form spaces.
Define $B_k$ by horizontal transport $\bar v'\cdot\hd$ on all components
plus the following entries in the first three rows, with $r=1,2,3$
summed and $b_A^r=b^j A_j^r$,
\begin{equation}
\begin{aligned}
 (B_k^{\rm ac}W)_1
 &=\alpha H A_i^r(\sigma\D_r+\mathbf1_{r=3}l\sigma')w^i,\\
 (B_k^{\rm ac}W)_2^i&=A_i^r\D_r u,\\
 (B_k^{\rm mag}W)_2^i
 &=d\sigma^2(A_i^r b^j\D_r\beta^j-b_A^r\D_r\beta^i),\\
 (B_k^{\rm mag}W)_3^j&=b^j A_i^r\D_r w^i-b_A^r\D_r w^j .
\end{aligned}
\label{eq.reg.coup.blocks}
\end{equation}
Let $\mathbb J_k$ act by $J_{\nu,c}$ in each component of exponent
$\nu$, with any fixed nonnegative shifts. Set
$\bar U_{\rm ref}=((m+1)\sigma,0,0,x_3,0)$.
If \eqref{geom.nondeg} holds and
$\sup_{0\le t\le T}\|\bar U(t)-\bar U_{\rm ref}\|_{\mathcal X_{s_0}}\le M$,
then
\begin{equation}
 \|[\mathbb J_k,B_k]W\|_{\mathbb E_k}\le C_{k,m,M,\chi,c}\|W\|_{\mathbb E_k},
 \qquad [\mathbb J_k,B_k]W\longrightarrow0\quad\text{in }\mathbb E_k .
 \label{eq.reg.coup.coupled}
\end{equation}
In particular, at $k=0$ and zero shifts the entire grouped principal
defect, including the leading enthalpy gradient term, is controlled
with no derivative of the argument. The dual norm here is
\begin{equation}
 \|F\|_{\mathcal Y_0(t)}
 =\sup_{\|Z\|_{\mathcal X_0(t)}=1}
 |\langle F,Z\rangle_{\mathcal X_0(t)}|
 \asymp \|F\|_{\mathbb E_0}.
 \label{eq.reg.coup.dual}
\end{equation}
\end{theorem}
\begin{proof}
The acoustic reverse term uses $p=1$ in \eqref{eq.reg.coup.pair}.
At $k=0$ the exact first coupling in \eqref{lin.h} equals this
term plus $\sigma w^i A_i^r\D_r H$ since $\alpha m=1$.
This extra map is bounded $E_m\to E_{m-1}$. For the reverse
magnetic terms use $p=2$ and subtract
$\mathbf1_{r=3}(l+2)\sigma\sigma'$ from $S_r$.
That correction is bounded $E_{l+2}\to E_l$.
The defect of any bounded entry $K:E_i\to E_o$ is uniformly
bounded and strongly null by inserting $K$ between the two terms.
All other entries follow from Lemma~\ref{lem.reg.coup.pairs}.
This covers both the tension and the magnetic pressure parts
of the momentum and induction blocks in \eqref{eq.reg.coup.blocks}.

The coefficient bounds follow from \eqref{unw.embed} with $s=4$
for $\bar v,b$, and $s=5$ for $\bar h,\bar\varphi-x_3$,
since $10+\lceil m\rceil\le s_0$ and $8+\lceil m+2\rceil\le s_0$.
Division of $\bar h$ by $\sigma$ requires one ordinary derivative.
Near $x_3=1$ use
\[
 H(x)=-\frac1{1+x_3}\int_0^1
 \D_3\bar h(x',1+t(x_3-1))\,dt .
\]
Differentiation through order four and a change of variable require
at most $C\int_0^1 t^{-1/2}\,dt$ in $L^2$.
Use the other face formula near $-1$ and ordinary division inside.
Hence $H$ is bounded in $H^4$, and $H^4\hookrightarrow W^{2,\infty}$
and \eqref{geom.nondeg} give all required multiplier bounds.
Finally \eqref{def.X0} gives \eqref{eq.reg.coup.dual} by Riesz duality.
\end{proof}

\begin{remark}[Grouping before estimation]\label{rem.reg.group}
The isolated term $m\sigma' w$ is unbounded from $E_m$ to
$E_{m-1}$, as tests supported on $\{\epsilon<1-x_3<2\epsilon\}$
show. The reverse acoustic derivative must retain this term.
We use \eqref{eq.reg.coup.coupled} on the grouped operator
with a smooth cutoff. For the same-weight transport
$\sigma\D_3$ one may compose the forward derivative into $E_{\nu+1}$
with multiplication by $\sigma$ back to $E_\nu$. The latter is the
adjoint of inclusion, so the product has finite bandwidth and entries
of size $O(1+n)$. The preceding proof gives the same uniform,
strongly null estimate for $[J_{\nu,c},a\sigma\D_3]$ on $E_\nu$.
\end{remark}

\subsection{Regularity transfer for fixed smooth coefficients}

A precise class of lower order matrices is needed. Denote the base
exponents of \eqref{def.X0} by $\nu_i$ (repeated on vector components).
Consider
\begin{equation}
 L=B_0+C,\qquad C_{ij}=\sigma^{q_{ij}}a_{ij},\qquad
 q_{ij}=\max\{0,\lceil(\nu_j-\nu_i)/2\rceil\}.
 \label{eq.reg.fixed.admissible}
\end{equation}
The $a_{ij}$ and backgrounds are smooth up to the faces and in time,
with \eqref{geom.nondeg}. Include the extra acoustic multiplication
described after \eqref{eq.reg.coup.dual} in $C$. This is a sufficient hypothesis on the
actual entries, not a consequence of smoothness alone. For example
a map from the magnetic to the enthalpy row needs two powers of
$\sigma$ under this criterion. Constants in this subsection may
depend on the full fixed coefficients through finitely many derivatives.

\begin{lemma}[Differentiated rows]\label{lem.reg.fixed.rows}
For $D=\D_3^k\hd^\eta$ with $k+|\eta|\le s$,
\begin{equation}
 D L V=B_k DV+R_D V,\qquad
 \|R_D V\|_{\mathbb E_k}\le C_s\|V\|_{\mathcal X_s}.
 \label{eq.reg.fixed.rows}
\end{equation}
With $\mathbb J=\mathbb J_0$ unshifted, let $\mathbb J_k$ use the
shift $k(2\nu_i+k+1)$ on the component of exponent $\nu_i+k$.
Then
\begin{equation}
 \|[\mathbb J,L]V\|_{\mathcal X_s}\le C_s\|V\|_{\mathcal X_s},
 \qquad [\mathbb J,L]V\to0\ \text{in }\mathcal X_s .
 \label{eq.reg.fixed.high}
\end{equation}
\end{lemma}
\begin{proof}
For a product $\sigma^a f\D_r V_j$, suppose $b$ derivatives
hit its coefficient, $u$ of them normal, and $t\le u$ of these
fall on $\sigma^a$. Put $e=\mathbf1_{r=3}$.
The remaining squared weight exponent is at least
$\nu_i+k+2(a-t)_+$, while the differentiated argument needs
$\nu_j+k-u+e$. A positive deficit
\[
 \delta=\nu_j-\nu_i+e-u-2(a-t)_+
\]
can be supplied by \eqref{hardy.step} if $\delta\le b-1$, since the
argument order is at most $s+1-b$. All target exponents exceed $-1$.
For $b=0$ retain the principal derivatives. For $b\ge1$ the
following checks exhaust the differentiated first-order entries.
\begin{itemize}[leftmargin=1.5em]
\item Horizontal transport, the acoustic gradient and induction have
$a=0$ and respectively $\nu_j-\nu_i+e=0,-1+e,-2+e$.
\item For magnetic feedback $a=2$ and $\nu_j-\nu_i=2$.
For $t=0,1$ the deficit is nonpositive, and for $t\ge2$
it is at most one with $b\ge2$.
\item For reverse acoustics $a=1$ and $\nu_j-\nu_i=1$.
Only $t=u=e=b=1$ can exceed the budget. That contribution is
$k\alpha H A_i^3\sigma' Dw^i$, precisely the change from $m$
to $m+k$ in \eqref{eq.reg.coup.blocks}.
\end{itemize}
For a multiplication entry the budget is $b$ and $e=0$.
With $a=q_{ij}$ one has $\delta\le 2t-u\le b$.
The separate term $\alpha m H A_i^3\sigma' w^i$ is retained
when $b=0$ and has deficit at most one when $b\ge1$.
This proves \eqref{eq.reg.fixed.rows} including mixed derivatives.

By \eqref{Lnu.comm}, $D\mathbb J=\mathbb J_kD$.
Consequently
\[
 D[\mathbb J,L]V=[\mathbb J_k,B_k]DV
       +\mathbb J_k R_D V-R_D\mathbb J V .
\]
Use \eqref{eq.reg.coup.coupled}, boundedness of $R_D$ and strong
spectral convergence in \eqref{Lnu.norm}. This also defines the
left side by continuous extension from smooth fields.
\end{proof}

\begin{theorem}[Fixed-background energy solution]\label{thm.reg.fixed.fixed}
Under \eqref{eq.reg.fixed.admissible}, for integer $s\ge0$,
$V_0\in\mathcal X_s$ and $G\in L^1_t\mathcal X_s$, the problem
$\pt V+LV=G$, $V(0)=V_0$, has a solution in $C_t\mathcal X_s$ with
\begin{equation}
 \sup_{0\le t\le T}\|V(t)\|_{\mathcal X_s}
 \le C_s e^{C_s T}\big(\|V_0\|_{\mathcal X_s}
                       +\|G\|_{L^1_t\mathcal X_s}\big).
 \label{eq.reg.fixed.fixed}
\end{equation}
Uniqueness holds in $L^\infty_t\mathcal X_0$ for the weak formulation
tested against smooth functions up to both faces, using the fixed
$\mathbb E_0$ pairing and the weighted formal adjoint of $L$, with
the initial term included. All differentiated energy identities through
order $s$ pass to the limit without a defect in this class.
\end{theorem}
\begin{proof}
Let $M_k$ be the diagonal matrix in the fixed $\mathbb E_k$ pairing
obtained by multiplying the integrand weights of \eqref{def.X0}
by $\bar h^k$ and dividing each by $\sigma^{\nu_i+k}$.
Its entries and inverses are smooth and bounded. For smooth $W$,
\begin{equation}
 |2\operatorname{Re}(M_k W,B_k W)_{\mathbb E_k}|
 \le C_k\|W\|_{\mathbb E_k}^2.
 \label{eq.reg.fixed.sym}
\end{equation}
Indeed, the acoustic divergence and gradient have common density
$\bar J\bar h^l A_i^r$, $l=m+k$. When differentiated, its term
$l\sigma^{l-1}\sigma'\bar J H^l A_i^3$ cancels the drift in
\eqref{eq.reg.coup.blocks}. The remaining coefficients are
$O(\sigma^l)$, bounded against $\sigma^{l-1/2}$.
In the magnetic pair the common density is
$\bar J\bar h^l d\sigma^2$ multiplying transposed derivative
matrices. Differentiation leaves $O(\sigma^{l+1})$, exactly
the geometric mean of the two weights. Horizontal transport is
integrated on the torus. Both normal fluxes vanish for smooth test
fields since $l>0$. Thus the real quadratic form on the left
before absolute values extends continuously to $\mathbb E_k$.
More explicitly, let $Q_k(W)=2\operatorname{Re}(M_k W,B_k W)_{\mathbb E_k}$.
Polarize over the reals and apply the bound to
$\tau U\pm\tau^{-1}V$, optimizing over $\tau>0$. The symmetric
bilinear form is bounded by $C_k\|U\|_{\mathbb E_k}\|V\|_{\mathbb E_k}$.
By density its extension satisfies
\[
 |Q_k(U)-Q_k(V)|\le C_k
 (\|U\|_{\mathbb E_k}+\|V\|_{\mathbb E_k})\|U-V\|_{\mathbb E_k}.
\]
Only the symmetric part is extended in this argument.
Also $B_k:\mathbb E_k\to\mathbb V_k^*$ is bounded by the proof of
Lemma~\ref{lem.reg.coup.pairs}, including bounded multiplication
on the receiving form space. Its fixed weighted adjoint maps
smooth tests into $\mathbb E_k$.

Solve the finite-dimensional equation
\begin{equation}
 \pt V_\theta+\mathbb J L\mathbb J V_\theta=\mathbb J G,
 \qquad V_\theta(0)=\mathbb J V_0 .
 \label{eq.reg.fixed.ode}
\end{equation}
For $W=DV_\theta$ the leading term is $\mathbb J_k B_k\mathbb J_k W$.
Moving the outer self-adjoint cutoff onto $M_kW$ gives the form
\eqref{eq.reg.fixed.sym} on $\mathbb J_kW$ and a remainder bounded by
\[
 \|[\mathbb J_k,M_k]W\|_{\mathbb V_k}
 \|B_k\mathbb J_k W\|_{\mathbb V_k^*}\le C_k\|W\|_{\mathbb E_k}^2
\]
by \eqref{eq.reg.coup.res}. The other term is
$\mathbb J_k R_D\mathbb J V_\theta$, controlled by
\eqref{eq.reg.fixed.rows}. Sum over $D$, include $\pt M_k$,
and use Gronwall on the square root of the energy (by positive
regularization at zero). This proves the uniform bound
\eqref{eq.reg.fixed.fixed} for \eqref{eq.reg.fixed.ode}.

Take a weak-star limit in $L^\infty_t\mathcal X_s$.
Against a smooth test $\Phi$ vanishing at $T$, the adjoint term
$\mathbb J L^*\mathbb J\Phi$ converges in $L^1_t\mathbb E_0$ to
$L^*\Phi$ because $L^*:\mathbb V_0\to\mathbb E_0$ is bounded
and $\mathbb J\Phi\to\Phi$ in the form norm. This gives the stated
weak equation including its initial term. For any such weak solution
in $L^\infty_t\mathcal X_s$, test with the finite modes to obtain
\[
 (\pt+L)\mathbb J V=\mathbb J G-[\mathbb J,L]V,\qquad
 (\mathbb J V)(0)=\mathbb J V_0 .
\]
The identity for the commutator extends by spatial density because
$L:\mathbb E_0\to\mathbb V_0^*$ and the cutoff has finite rank.
The right side converges in $L^1_t\mathcal X_s$ by
\eqref{eq.reg.fixed.high} and dominated convergence.
Apply the unregularized smooth energy estimate from
\eqref{eq.reg.fixed.rows} and \eqref{eq.reg.fixed.sym} to differences
of two such cutoffs. They are smooth in space and absolutely
continuous in time. Indeed, write $P=\mathbb J_\theta-\mathbb J_\eta$ for the
difference of two unshifted cutoffs. Subtracting the two equations
for the regularizations of the \emph{same weak solution} gives
\[
 \begin{aligned}
 \|PV\|_{C_t\mathcal X_s}\le C_{s,T}\big(&\|PV_0\|_{\mathcal X_s}
 +\|PG\|_{L^1_t\mathcal X_s}\\
 &+\|[\mathbb J_\theta,L]V\|_{L^1_t\mathcal X_s}
 +\|[\mathbb J_\eta,L]V\|_{L^1_t\mathcal X_s}\big).
 \end{aligned}
\]
The constant uses the unregularized energy estimate and is independent
of both cutoffs. No convergence uniform on the unit ball is required.
Hence $\mathbb J V$ is Cauchy in $C_t\mathcal X_s$
and its limit represents $V$. For $s=0$ this proves uniqueness by
the same estimate on a difference of solutions. In the integrated
identities for each $D$, the leading quadratic form is continuous
by the calculation of \eqref{eq.reg.fixed.sym}, and all other terms
converge by \eqref{eq.reg.fixed.rows} and the strong convergences just
proved. No trace of a general $L^2$ function is used.
\end{proof}

\begin{lemma}[Weighted $L^2$ duality and weak well-posedness of \eqref{lin.sys}]\label{lem.lin.L2}
Let $\bar U\in C^\infty([0,T]\times\bar\Om)$ satisfy \eqref{geom.nondeg} and
$\pt\bar\varphi+\bar v'\cdot\hd\bar\varphi=\bar v^3$. Assume
\eqref{eq.reg.fixed.admissible} for the grouped system. Then for
$V_0\in\mathcal X_0$ and $G\in L^1(0,T;\mathcal X_0)$ there is a unique
energy solution $V\in C([0,T];\mathcal X_0)$ in the weak formulation of
Theorem~\ref{thm.reg.fixed.fixed}. For a constant $C_0$ depending on the
fixed coefficients, nondegeneracy, and the time derivative of the
symmetrizer, it satisfies
\begin{equation}\label{lin.L2.est}
  \sup_{t\in[0,T]}\|V(t)\|_{\mathcal X_0(t)}
  \le e^{C_0 T}\Big(\|V_0\|_{\mathcal X_0(0)}
    + \int_0^T \|G(t)\|_{\mathcal X_0(t)}\dd t\Big).
\end{equation}
\end{lemma}

\begin{proof}
Apply Theorem~\ref{thm.reg.fixed.fixed} with $s=0$. Its proof uses the
grouped acoustic drift and the complete magnetic pair. Applying
\eqref{eq.reg.fixed.sym} to the resulting energy identity with $\pt M_0$
and $C$ included, and then Gronwall's inequality to the square root of
the energy in \eqref{def.X0}, gives \eqref{lin.L2.est}.
\end{proof}

\subsection{Linearization and the enthalpy residual}

In this subsection and the next, suppress bars on the background
and put $P_i=\D_i^\Phi$, $Z=P_3$, $D_t=\pt+v'\cdot\hd$,
$H=h/\sigma$, $d=\psi^{-m}$, $b=\mt$ and $\kappa=m/2+1$.
Keep both residuals
\begin{equation}
 R=D_t h+\alpha h P_i v^i,\qquad
 K=D_t\varphi-v^3,\qquad
 \rho_*=\frac{R}{h}=\frac{D_t H}{H}+\alpha P_i v^i .
 \label{eq.reg.lin.residuals}
\end{equation}
In particular $\rho_*$ is smooth for a smooth nondegenerate
background. Write $\mathcal F(U)$ for the left sides of
\eqref{eq.h}, \eqref{eq.v}, \eqref{eq.mt}, \eqref{eq.phi} and
\eqref{eq.q}, in this order, after moving all terms to the left.
We regard $q$ as an independent variable when differentiating.
The first and fourth entries are $R$ and $K$. Write
$\mathcal F'(U)\delta U=g$ for the raw linearized equation.
Set
\[
 a=\kappa\sigma d|b|^2 Z\sigma,\quad
 s=u+a\zeta,\quad \delta h=s+\zeta Zh,\quad
 p=w^3-w'\cdot\hd\varphi,\quad
 c=Zv^3-(Zv')\cdot\hd\varphi .
\]
The fourth row gives $D_t\zeta=p+c\zeta+g_4$.

\begin{proposition}[Residual in the enthalpy row]\label{prop.reg.lin.res}
The exact first row of the raw derivative becomes
\begin{equation}
\begin{aligned}
 D_tu+\alpha hP_iw^i+w^iP_i h
 &+\alpha uP_i v^i+a p\\
 &+\zeta\big(D_t a+a c+\alpha a P_i v^i+ ZR-(ZK)Zh\big)
 =g_1-(Zh+a)g_4 .
\end{aligned}
\label{eq.reg.lin.row}
\end{equation}
The coefficient of $\zeta$ in this row obeys
\eqref{eq.reg.fixed.admissible} if and only if
$(\rho_*-ZK)|_{\Ga_\pm}=0$.
\end{proposition}
\begin{proof}
For $f^\circ=\delta f-\zeta Zf$, the inverse matrix derivative and
the product rule give
\begin{equation}
 \delta(P_i f)=P_i f^\circ+\zeta ZP_i f,\qquad
 \delta(D_t f)=D_t f^\circ+w^iP_i f+\zeta ZD_t f+(g_4-\zeta ZK)Zf .
 \label{eq.reg.lin.variation}
\end{equation}
Indeed $[D_t,Z]f=-(Zv^i)P_i f-(ZK)Zf$, by differentiating
$D_t\varphi=v^3+K$. Insert $f=h$, use the spatial formula on
$P_iv^i$, and expand $D_t(a\zeta)$. Since $a$ and $D_t a$
are divisible by $\sigma$, the only possible obstruction is
\[
 ZR-(ZK)Zh=h Z\rho_*+(\rho_*-ZK)Zh .
\]
At either face $Zh=H\sigma'/J$ is nonzero. Smooth vanishing
there is equivalent to divisibility by $\sigma$.
\end{proof}

\begin{proposition}[Failure of the unrestricted multiplication bound]
\label{prop.reg.lin.counter}
Even with $K=0$, the geometry and smooth spatial bounds in
the smooth coefficient class do not imply the
$\mathcal X_0$ mapping property of the enthalpy zeroth-order row.
\end{proposition}
\begin{proof}
Take $\varphi=x_3$, $v=b=0$, $q=0$ and
$h=(m+1)\sigma(1+\epsilon t)$ with small $\epsilon>0$ on a
short interval. These backgrounds satisfy \eqref{geom.nondeg}
with $\mu=(1+\epsilon t)^m$. Then $a=0$ and
$ZR=(m+1)\epsilon\sigma'$. For a nonzero
$\eta\in C_c^\infty((1,2))$, put
$\zeta_\delta=\delta^{-(m+1)/2}\eta((1-x_3)/\delta)$.
The substitution $y=(1-x_3)/\delta$ gives
\begin{equation}
 \|\zeta_\delta\|_{E_m}\asymp1,\qquad
 \|(ZR)\zeta_\delta\|_{E_{m-1}}\asymp\epsilon\delta^{-1/2}.
 \label{eq.reg.lin.counter}
\end{equation}
Each test even vanishes near the faces. Taking the other good
components zero disproves the multiplication bound. The same tests
show why the raw recovery $\zeta\mapsto\zeta Zh$ cannot be bounded
at equal base orders. This counterexample concerns the claimed
operator estimate, and gives no ill-posedness result for the PDE.
\end{proof}

\begin{lemma}[The remaining rows]\label{lem.reg.lin.remaining}
After eliminating $D_t\zeta$, all other lower order entries of the
raw derivative satisfy \eqref{eq.reg.fixed.admissible} on smooth
nondegenerate backgrounds. The transformed forcing in rows two
through five is
$(g_2-g_4 Zv,g_3-g_4 Zb,g_4,g_5)$.
\end{lemma}
\begin{proof}
For clarity set
\[
 T_i=b^j(P_jb^i-P_i b^j),\qquad
 B=\beta+\zeta Zb,\quad V'=w'+\zeta Zv',\quad
 D_*=-m\,d\,\delta h/H .
\]
Here $\delta d=D_*/\sigma$ in the interior. In the variation of
the momentum residual $D_tv^i+P_i h-\sigma^2 d T_i+
\sigma^2 qb^i+\kappa\sigma d|b|^2P_i\sigma$ the nonprincipal terms,
after moving the forcing to the right, are exactly
\begin{equation}
\begin{aligned}
 &w^jP_jv^i+\zeta(ZD_tv^i-(ZK)Zv^i)
      +\zeta(P_i a+ZP_i h)\\
 &-\sigma D_* T_i-\sigma^2 d
  \big[B^j(P_j b^i-P_i b^j)+\zeta b^j Z(P_j b^i-P_i b^j)\big]\\
 &+\sigma^2(z b^i+q B^i)
   +\kappa\big(D_*|b|^2+2\sigma d\,b\cdot B\big)P_i\sigma .
\end{aligned}
\label{eq.reg.lin.momentum}
\end{equation}
Indeed $aP_i\zeta$ cancels
$\kappa\sigma d|b|^2\delta(P_i\sigma)=-aP_i\zeta$.
Every $\beta$ or $z$ entering this row carries at least one
$\sigma$. The induction remainder is
\[
 w^jP_j b^i+\zeta(ZD_t b^i-(ZK)Zb^i)
 +(P_jv^j) B^i-B^j P_jv^i
 +\zeta\big(b^i ZP_jv^j-b^j ZP_jv^i\big).
\]
This row receives all components at the largest weight exponent.
The last two rows follow from $D_t\zeta=p+c\zeta+g_4$
and $D_t z+V'\cdot\hd q=g_5$. These formulas use
\eqref{eq.reg.lin.variation} without assuming that any residual
vanishes.
\end{proof}

\subsection{Normalized residual and constrained inverse}

Replace only the first component of $\mathcal F$ by
\begin{equation}
 \mathcal N_1(U)=\psi^{-1}R,\qquad
 \mathcal N_j(U)=\mathcal F_j(U),\quad 2\le j\le5 .
 \label{eq.reg.norm.normalization}
\end{equation}
This is a new choice of nonlinear residual on the same smooth
physical-vacuum class. Its zero set is unchanged. The distinction
between the two derivatives away from that zero set is essential.

\begin{theorem}[Exact inverse for a fixed smooth kinematic background]
\label{thm.reg.norm.inverse}
Assume \eqref{geom.nondeg}, smooth coefficients up to the faces,
$K=0$, and zero initial variation. For smooth $f$ with
$f_1|_{\Ga_\pm}=0$, the equation $\mathcal N'(U)\delta U=f$
has a unique smooth solution, and $\delta h|_{\Ga_\pm}=0$.
For every integer $r\ge0$,
\begin{equation}
\begin{aligned}
 \|V\|_{C_t\mathcal X_r}
 &\le C_{r,U,T}\left(\|f\|_{L^1_t\mathcal X_r}
             +\|f_4\|_{L^1_t\mathcal H^r_{m-1}}\right),\\
 \|\delta U\|_{C_t\mathcal X_r^{\rm raw}}
 &\le C_{r,U,T}\left(\|f\|_{L^1_t\mathcal X_{r+1}}
             +\|f_4\|_{L^1_t\mathcal H^{r+1}_{m-1}}\right).
\end{aligned}
\label{eq.reg.norm.fixed}
\end{equation}
For $f_4=0$ only one extra spatial order occurs on the raw
right side. The same fixed-background estimates apply to
$\mathcal F'$ if $K=0$ and $\rho_*|_{\Ga_\pm}=0$.
\end{theorem}
\begin{proof}
The product rule and $\delta\psi/\psi=\delta h/h$ give
\begin{equation}
 \psi\,\mathcal N_1'(U)\delta U=\delta R-\rho_*\delta h .
 \label{eq.reg.norm.identity}
\end{equation}
For $K=0$ the first row \eqref{eq.reg.lin.row} is therefore replaced by
\begin{equation}
\begin{aligned}
 D_t u+\alpha hP_i w^i+w^iP_i h
 &+(\alpha P_i v^i-\rho_*)u+a p\\
 &+\zeta\big(D_t a+a c+(\alpha P_i v^i-\rho_*)a+h Z\rho_*\big)
 =\psi f_1-(Zh+a)f_4 .
\end{aligned}
\label{eq.reg.norm.row}
\end{equation}
All coefficients of $\zeta$ here contain $\sigma$.
By Lemma~\ref{lem.reg.lin.remaining} the other rows are admissible
as well. The forcing is bounded in $\mathcal X_r$ by the first
right side of \eqref{eq.reg.norm.fixed}, using the smooth
multiplier rule. The extra norm of $f_4$ is necessary for this
particular forcing estimate since $Zh$ need not vanish.
Apply Theorem~\ref{thm.reg.fixed.fixed} at every order.
Uniqueness identifies the solutions, \eqref{unw.embed} gives
arbitrarily high spatial regularity, and the equations give
successive time derivatives. The inverse \eqref{lin.GU.inverse}
and \eqref{hardy.step} on $\zeta$ give the second inequality.
For general $f_4$ one may bound its last norm using
$\mathcal H^{r+2}_m$ by \eqref{hardy.step}.

On a face the raw first row reduces to
\[
 D_t\delta h+(\alpha P_i v^i-\rho_*)\delta h=0 ,
\]
because $h=\hd h=f_1=0$ there. Horizontal transport of the zero
initial value proves the trace assertion. For $\mathcal F'$ under
the extra hypothesis use Proposition~\ref{prop.reg.lin.res}
directly, with $g=f$ and with $\rho_*$ absent from the raw boundary
equation. The same proof applies.
\end{proof}

\noindent
The constant in \eqref{eq.reg.norm.fixed} may involve high norms of
the fixed background; the tame dependence on a varying background is
established in the next section.

\begin{proposition}[Preservation of the kinematic constraint]\label{prop.reg.norm.update}
At a state $U$ with $K=0$, take a step $\delta U$ from
Theorem~\ref{thm.reg.norm.inverse} with $f_4=0$. Define
\begin{equation}
 Q=(0,(0,0,\delta v'\cdot\hd\zeta),0,0,0),\qquad
 U_+=U+\delta U+Q .
 \label{eq.reg.norm.update}
\end{equation}
Then $K(U_+)=0$ and $h_+$ has zero trace. If the segment stays
nondegenerate, the exact residual increment, with $Y=\delta U+Q$, is
\begin{equation}
 \mathcal N(U_+)-\mathcal N(U)-f
 =\mathcal N'(U)Q
   +\int_0^1(1-t)\mathcal N''(U+tY)[Y,Y]\,dt .
 \label{eq.reg.norm.error}
\end{equation}
For every smooth trial state $\widetilde U$, changing its third
velocity component by $+K(\widetilde U)$ restores $K=0$ exactly.
\end{proposition}
\begin{proof}
Expansion gives $K(U+\delta U)=K(U)+K'(U)\delta U+
\delta v'\cdot\hd\zeta$. The correction enters with a minus sign
in $K$ and alters neither $h$ nor $\varphi$. Taylor's formula
gives \eqref{eq.reg.norm.error}. The last assertion follows from
the affine dependence of $K$ on $v^3$.
\end{proof}

\begin{lemma}[Tame bound for the kinematic correction]\label{lem.reg.norm.q}
Write $|F|_{s,\nu}=\|F\|_{\mathcal H^s_\nu}$ and let $s\ge s_0$.
For $Q$ in \eqref{eq.reg.norm.update}, set $q_c=\delta v'\cdot\hd\zeta$ and
\[
\begin{aligned}
 X_s&=|\delta v'|_{s+1,m}+|\zeta|_{s+2,m}
      +|\pt\delta v'|_{s,m}+|\pt\zeta|_{s+1,m},\\
 B_s^*&=1+|A|_{s,m+1}+|b|_{s,m+2}+|v'|_{s,m}.
\end{aligned}
\]
At each fixed time one has
\begin{equation}
 \|\mathcal N'(U)Q\|_{\mathcal X_s}
 \le C_{s,m}(B_{s_0}^*)\big(X_{s_0}X_s+B_s^* X_{s_0}^2\big).
 \label{eq.reg.norm.qbound}
\end{equation}
The same estimate applies to the bilinear product with two distinct
factors, with the two low--high terms and the product of the low norms.
\end{lemma}
\begin{proof}
For $\nu\in\{m,m+1,m+2\}$ we first note
\[
 |fg|_{s,\nu}\le C_{s,m}
 (|f|_{s_0,\nu}|g|_{s,\nu}+|f|_{s,\nu}|g|_{s_0,\nu}).
\]
In each Leibniz term take the factor with fewer derivatives, say
$j\le s/2$ on $f$, in weighted $L^\infty$ by \eqref{Linf.HN}.
As in \eqref{prod.bilin}, this requires $j+c_\nu$ derivatives on
$f$ and at most $s-j$ on $g$, $c_\nu=4+\lceil\nu\rceil$.
Both indices are at most $s$ since $2c_\nu\le s_0+1$
and $j$ is integral. After raising each to at least $s_0$, their
sum is at most $s+s_0$. When $s>s_0$, interpolate by
\eqref{Lnu.norm} and H\"older. The two interpolation fractions
sum to at most one, so weighted arithmetic--geometric mean gives
the stated two terms. For $s=s_0$ use the algebra estimate directly.
This proves
\[
 |q_c|_{s+1,m}+|\pt q_c|_{s,m}\le C_{s,m}X_{s_0}X_s
\]
by applying the product bound also to both terms of $\pt q_c$.
Direct differentiation in the purely vertical velocity direction gives
\begin{equation}
 \mathcal N'(U)Q=
 \left(\alpha(m+1)\sigma Zq_c,\ e_3D_tq_c,\
 b Zq_c-e_3 b^jP_jq_c,\ -q_c,\ 0\right).
 \label{eq.reg.norm.qformula}
\end{equation}
Here $e_3$ is the vertical unit vector. All coordinate derivatives
of $q_c$ belong to $\mathcal H^s_{m+1}$, and its horizontal ones
also to $\mathcal H^s_m$. Multiplication by $\sigma$ maps
$\mathcal H^s_{m+1}$ into $\mathcal H^s_{m-1}$ by the multiplication
case of \eqref{eq.reg.fixed.rows}. Use the product estimate at $m+1$
before that multiplication, at $m+2$ in the induction row, and at
$m$ in the transport row. This gives \eqref{eq.reg.norm.qbound}.
The same proof keeps the two factors distinct.
\end{proof}

\section{A constrained iteration with a finite high-regularity lifespan}
\label{sec.iter}

This section works in one common scale for the nonlinear iteration.
It keeps the three distinct energy weights for the linear solve.
This distinction makes it possible to obtain a lifespan at an explicit
higher index by a constrained iteration.
We use $\sigma=\si$, $\alpha=1/m$, $\kappa=m/2+1$ and the
background notation of \eqref{eq.reg.lin.residuals}.
All constants below are uniform for $0<T\le1$ unless stated otherwise.

\subsection{Time-dependent spaces and tame coefficient bounds}

Put $n_m=\lceil m\rceil$, $\nu=m-1$, $s_b=s_0+6=2n_m+17$.
Write $W^r=\mathcal H^r_\nu$, $|f|_r=\|f\|_{W^r}$ and retain
$|f|_{r,\lambda}$ for other weights. The following choices allow
some slack in the losses. The low index here is higher than
\eqref{N.thresh} at its endpoint.

\begin{lemma}[Common scale calculus]\label{lem.iter.calc.calc}
For nonnegative integers $r$, one has
\begin{equation}
 \|\nabla f\|_{W^r}\le C_r|f|_{r+2},\quad
 |f|_r\le C_r|f|_{r+j,\nu+j}\quad (j=0,1,2,3).
 \label{eq.iter.calc.descent}
\end{equation}
If $g$ is smooth with zero trace at both faces, then
\begin{equation}
 |g/\sigma|_r\le C_r|g|_{r+d_0},\qquad d_0=1+n_m .
 \label{eq.iter.calc.quot}
\end{equation}
For $r\ge s_b$, products in $W^r$ have the two-term tame
bound of Lemma~\ref{lem.reg.norm.q} with low index $s_b$.
On compact subsets of the domain of a smooth finite-dimensional
function $F$, for $|Y|_{s_b}\le M$,
\begin{equation}
 |F(Y)|_r\le C_{r,F,M}(1+|Y|_r).
 \label{eq.iter.calc.comp}
\end{equation}
Here and below vector norms can be summed componentwise.
\end{lemma}
\begin{proof}
For $\D_3$ use differentiation into weight $\nu+1$ followed by
\eqref{hardy.step}. Horizontal differentiation uses only one.
Iteration gives the other descents. Near a face let $x$ denote
distance to it. Up to smooth nonvanishing factors, the quotient
is $g(x)/x$. Its $k$-th normal derivative after horizontal
differentiation is
\[
 \int_0^1 t^k(\D_x^{k+1}\hd^\eta g)(tx)\,dt .
\]
On a fixed collar the target squared weight is comparable to
$x^{\nu+k}$. Set $a_k=\min\{k,k+\nu\}>-1$.
Up to a fixed constant we may enlarge the weight to $x^{a_k}$.
Minkowski and the change of variable $y=tx$ yield
$\int_0^1t^{k-(a_k+1)/2}\,dt<\infty$.
The differentiated argument has native exponent $k+1+\nu=k+m$.
If $m\ge1$ lower it to $k$ by first enlarging the exponent to
$k+n_m$ and then taking $n_m$ Hardy steps. For this last argument
one must also control the higher derivatives in the enlarged
weight, which follows from \eqref{def.HN} by monotonicity.
For $m<1$ one step gives $k+\nu$. Each step is applied to the
differentiated argument on the full slab before restricting to the
collar. This requires at most $k+|\eta|+1+n_m$ orders. Smooth
cutoffs and division away from the faces give \eqref{eq.iter.calc.quot}.

For products repeat the split of Lemma~\ref{lem.reg.norm.q}
using $c_\nu=4+\lceil\nu_+\rceil$ in \eqref{Linf.HN}.
For composition, put the factor of greatest differential order
$j_1$ in weighted $L^2$ and the others, of orders $j_i\le r/2$,
in weighted $L^\infty$. The normal powers split exactly as in
\eqref{prod.bilin}. The indices needed are $j_1$ and $j_i+c_\nu$
for $i>1$, each at most $r$. Their total excess over $s_b$,
summing only positive excesses, is at most $r-s_b$.
Indeed, if $j_1\ge s_b$ this follows by summing the orders.
If $j_1<s_b$ and some other index exceeds $s_b$, then
$j_1\ge j_i>s_b-c_\nu\ge c_\nu$, which supplies the missing
$c_\nu$ in that first excess. All other excesses are at most
their differential orders. Interpolation by \eqref{Lnu.norm}
proves \eqref{eq.iter.calc.comp}, including the endpoint by the
low bound. The undifferentiated term is bounded by compactness.
\end{proof}

\begin{proposition}[Tame version of the differentiated rows]
\label{prop.iter.calc.rows}
In \eqref{eq.reg.coup.blocks} and \eqref{eq.reg.fixed.admissible}
list as $f$ the smooth coefficients after taking out the stated
powers of $\sigma$. Include the acoustic drift with $\sigma'$
absorbed into its coefficient. Let $A_r^*=1+\sum_f|f|_r$.
For $s\ge s_b$ the remainders in \eqref{eq.reg.fixed.rows} obey
\begin{equation}
 \sum_{|D|\le s}\|R_D V\|_{\mathbb E_{k(D)}}
 \le C_s\big(A_{s_b}^*\|V\|_{\mathcal X_s}
                  +A_s^*\|V\|_{\mathcal X_{s_b}}\big).
 \label{eq.iter.calc.rows}
\end{equation}
\end{proposition}
\begin{proof}
Take a differentiated term from $\sigma^a f\D_r V_j$ in row $i$,
using the identity in place of $\D_r$ for a multiplication entry.
Let $d=1$ for a derivative and $d=0$ otherwise, and $e=1$ only
for a normal derivative. Write $t$ for derivatives on $\sigma^a$,
$p$ for those on $f$, and $q$ for those on the argument before
$\D_r$. Thus $t+p+q\le s$. The $t$ derivatives are normal and
leave at least $(a-t)_+$ powers of $\sigma$. If $p_3,q_3$
are the normal allocations, the total normal order is $t+p_3+q_3$.

If $p\le s/2$, put the coefficient in $L^\infty$ with factor
$\sigma^{p_3/2}$ by \eqref{Linf.HN}. The residual weight deficit
for the argument after removing this factor is
\[
 h_*=\big(\nu_j-\nu_i+e-t-2(a-t)_+\big)_+ .
\]
In every remainder $q+d+h_*\le s$. For the gradient, transport
and induction the deficit is zero. For magnetic feedback it is
zero unless $t\ge2$, when it is at most one. For reverse acoustics
it can be one only at $t=e=1$. The case $p=0$ there was retained
in $B_k$, so $p\ge1$ in that remainder. For the ordinary
multiplication entries $h_*\le t$ by \eqref{eq.reg.fixed.admissible}.
For the separate drift $h_*=1$ and $p\ge1$.
Moreover $h_*\le t+1$ in all cases, and for $d=1$ any
positive deficit requires $t\ge1$. Lower the argument weight by
$h_*$ steps as in \eqref{hardy.step}. The indices charged are
$p+c_\nu$ and $q+d+h_*$, with sum at most $s+c_\nu+2$.

If $p>s/2$, put the coefficient in $L^2$ with squared weight
$\sigma^{\nu+p_3}$. The remaining exponent is at least $q_3$,
since $\nu_i\ge\nu$. Apply \eqref{Linf.HN} to the $q$ derivatives
of $\D_r V_j$, using one Hardy step for a normal $\D_r$.
The indices charged are $p$ and at most $q+2+c_{\nu_j}$,
where $c_{\nu_j}=4+\lceil(\nu_j)_+\rceil\le n_m+6$.
The latter is at most $s$ by $s\ge2n_m+17$.
In both cases each index is at most $s$, and after raising each
to at least $s_b$ their sum is at most $s+s_b$.
Interpolation separately in the two native scales and the
weighted arithmetic--geometric mean give \eqref{eq.iter.calc.rows}.
In particular at $s=s_b$ only the low coefficient norm occurs.
\end{proof}

\subsection{Kinematic constraint and tame inverse}
\label{sub.iter.inv}

Use the independent fields and reconstruction
\begin{equation}
 y=(H,v',b,\varphi,q),\quad
 \mathcal R(y)=(\sigma H,(v',D_t\varphi),b,\varphi,q),
 \qquad D_t=\pt+v'\cdot\hd .
 \label{eq.iter.inv.chart}
\end{equation}
Here $H=(m+1)\psi$. All geometric conditions refer to the
reconstructed fields, with $\mu=(H/(m+1))^m\D_3\varphi$.
Write $\|y\|_r$ for the sum of the $C^1([0,T];W^r)$ norms of all
independent fields and $\|\pt^2\varphi\|_{C_t W^r}$.
Denote this space by $Y_r$. Write $[f]_r$ for the sum of the
$C_t W^r$ norms of the residuals. Define the reduced operator
\begin{equation}
 \mathcal P(y)=(\rho_*,\,\mathcal F_2,\,\mathcal F_3,\,\mathcal F_5)
                      (\mathcal R(y)),\qquad
 \rho_*=D_t H/H+\alpha P_i v^i .
 \label{eq.iter.inv.operator}
\end{equation}
The first component of $\mathcal N\circ\mathcal R$ is
$(m+1)\sigma\rho_*$ and its fourth is zero. Thus $\mathcal P=0$
is exactly the augmented system in these coordinates.
The homogeneous initial conditions on an increment $\xi$ are
$\xi(0)=0$ and $\pt\xi_\varphi(0)=0$.
The time norm includes $\pt^2\varphi$ because the third
momentum component differentiates $D_t\varphi$.
For clarity the chain rule gives
\[
 \mathcal N'(\mathcal R(y))\mathcal R'(y)\xi
   =\big((m+1)\sigma f_h,f_v,f_b,0,f_q\big),
 \qquad f=\mathcal P'(y)\xi .
\]
Indeed, $\delta v^3=D_t\xi_\varphi+\xi_{v'}\cdot\hd\varphi$
is precisely the zero fourth-row condition. A fixed-background
solve in Theorem~\ref{thm.reg.norm.inverse} permits a fourth
forcing component at the expense of an additional weight. On the chart this
component vanishes, and the first forcing component has zero trace.
Smoothing the independent variables before reconstruction keeps
both features at every step.
\begin{lemma}[Forward and quadratic bounds]\label{lem.iter.inv.forward}
Let $p_0=3$, $s\ge s_b$, and suppose $\|y\|_{s_b+p_0}\le M$
and \eqref{geom.nondeg} holds. Then, with $C=C_{s,m,M}$,
\begin{equation}
\begin{aligned}
 \relax[\mathcal P(y)]_s&\le C(1+\|y\|_{s+p_0}),\\
 [\mathcal P'(y)\xi]_s
 &\le C\big(\|\xi\|_{s+p_0}+(1+\|y\|_{s+p_0})\|\xi\|_{s_b+p_0}\big),\\
 [\mathcal P''(y)[\xi,\eta]]_s
 &\le C\big(\|\xi\|_{s+p_0}\|\eta\|_{s_b+p_0}
            +\|\eta\|_{s+p_0}\|\xi\|_{s_b+p_0}\\
 &\hspace{32mm}+(1+\|y\|_{s+p_0})\|\xi\|_{s_b+p_0}\|\eta\|_{s_b+p_0}\big).
\end{aligned}
\label{eq.iter.inv.forward}
\end{equation}
\end{lemma}
\begin{proof}
The expressions in \eqref{eq.iter.inv.operator} are smooth functions
of finitely many linear derivatives of $y$ and of $x_3$.
Apart from one spatial derivative on the independent variables,
the reconstruction contributes $\nabla\hd\varphi$,
$\nabla\pt\varphi$, $\hd\pt\varphi$, $\pt v'$ and $\pt^2\varphi$.
No pair of spatial normal derivatives occurs in these expressions.
Each spatial normal derivative requires two by \eqref{eq.iter.calc.descent}
and each horizontal one uses one. The denominators are powers of
$H$ and $\D_3\varphi$, bounded away from zero. Apply
Lemma~\ref{lem.iter.calc.calc} to the coefficient functions and
then to the products of one or two varied derivatives.
This accounts also for the second variation of $v^3$, namely
$\xi_{v'}\cdot\hd\eta_\varphi+\eta_{v'}\cdot\hd\xi_\varphi$.
Its time derivative includes precisely the product terms isolated
in \eqref{eq.reg.norm.qformula}.
\end{proof}

\begin{lemma}[Background bounds in the good system]\label{lem.iter.inv.coeff}
For $K=0$ and $U=\mathcal R(y)$ take the coefficients of
\eqref{eq.reg.norm.row} and Lemma~\ref{lem.reg.lin.remaining}.
If $\|y\|_{s_b+5}\le M$ and \eqref{geom.nondeg} holds, then
\begin{equation}
 A_s^*\le C_{s,m,M}(1+\|y\|_{s+5}),\qquad
 \|M_k^{\pm1}\|_\infty+\|\pt M_k\|_\infty+
 \|\nabla M_k\|_\infty\le C_{k,m,M}.
 \label{eq.iter.inv.coeff}
\end{equation}
Here $M_k$ is the reduced energy matrix of
Theorem~\ref{thm.reg.fixed.fixed}.
\end{lemma}
\begin{proof}
Write $a=\sigma a_0$ with $a_0=\kappa d|b|^2\sigma'/J$.
In the first row remove the drift as in \eqref{eq.reg.coup.blocks}.
The remaining terms from $w\cdot\nabla_\Phi h$ contain $\sigma$.
After taking out the required power, the $\zeta$ coefficient is
\[
 D_t a_0+a_0c+(\alpha P_i v^i-\rho_*)a_0+H Z\rho_* .
\]
The following are upper bounds on the additional spatial index,
counting only derivatives of independent variables. Time derivatives
are included in the definition of $Y_s$.
\[
\begin{array}{l|c}
 \text{expressions}&\text{additional index}\\ \hline
 v^3,\ \pt v^3 &1\\
 A,\ Z\sigma,\ a_0,\ \pt J,\ Zh,\ Zb &2\\
 D_ta_0,\ P_i v^j,\ c,\ \rho_* &3\\
 ZP_i h,\ P_i a,\ ZP_j b^i,\ ZD_t b^i &4\\
 ZD_t v^i,\ ZP_j v^i,\ Z\rho_* &5
\end{array}
\]
Indeed, $Z$ requires at most two on its argument and $D_t$ adds
at most one spatial order when its time derivative is available.
For $ZD_t v^3$ the time derivative of the reconstruction involves
$\pt^2\varphi$, $\pt v'$ and $\hd\pt\varphi$ only.
In \eqref{eq.reg.lin.momentum} expand
$D_*=-m d(u+(a+Zh)\zeta)/H$ and $B=\beta+\zeta Zb$.
After removing one $\sigma$ from the arguments $\beta,z$ in the velocity
row there is no singular quotient.

In the induction row the coefficient of $\zeta$ includes
$b^i ZP_j v^j-b^j ZP_j v^i$. Expanding
\[
 ZP_j v^i=(ZA_j^r)\D_r v^i+A_j^r Z\D_r v^i
\]
entails a loss of at most four orders for $ZA_j^r$ and at most
three for $\D_r v^i$. The term $Z\D_r v^i$ requires at most
four orders on $v^i$. For $i=3$, substitute
$v^3=\pt\varphi+v'\cdot\hd\varphi$. In the term
$\D_3^2(v'\cdot\hd\varphi)$, the two normal derivatives and
the horizontal derivative require at most $2+2+1=5$ orders.
For $\D_3^2\pt\varphi$ the time norm in $Y_{s+4}$ suffices.
The product and composition bounds in Lemma~\ref{lem.iter.calc.calc}
therefore bound this coefficient in $W^s$ by
$C_{s,m,M}(1+\|y\|_{s+5})$. The induction row has base exponent
$m+2$, so the entry from $\zeta$ requires no factor of $\sigma$
in \eqref{eq.reg.fixed.admissible}. The transport entries use
coefficients already covered by the table.

Finally $M_k$ depends smoothly on $H,J$. Apply
\eqref{eq.iter.calc.comp} and \eqref{Linf.HN} to its entries
and their indicated derivatives. This also controls the spatial
coefficient derivatives in \eqref{eq.reg.fixed.sym}.
\end{proof}

\begin{theorem}[Tame inverse with homogeneous initial values]
\label{thm.iter.inv.inverse}
Set
\begin{equation}
 d_1=\max\{3,d_0+1\},\qquad L_*=d_1+7,\qquad D_*=L_*+p_0 .
 \label{eq.iter.inv.loss}
\end{equation}
Here $D_*$ is the total index loss for the inverse followed by
the quadratic estimate. The symbol in \eqref{eq.reg.lin.momentum}
was local to that formula.
For smooth $y$ satisfying \eqref{geom.nondeg} and
$\|y\|_{s_b+L_*}\le M$, every smooth $f$ has a unique smooth
solution $\xi=\mathcal I(y)f$ of
$\mathcal P'(y)\xi=f$ with homogeneous initial conditions.
For $s\ge s_b$,
\begin{equation}
 \|\xi\|_s\le C_{s,m,M}
 \big([f]_{s+L_*}+(1+\|y\|_{s+L_*})[f]_{s_b+L_*}\big).
 \label{eq.iter.inv.inverse}
\end{equation}
In particular the constants here are independent of higher background
norms. The following lower estimate holds when $\xi$ has homogeneous
initial conditions and $y,\xi\in Y_{s_b+D_*}$, with a strict margin
in \eqref{geom.nondeg}:
\begin{equation}
 \|\xi\|_{s_b}\le C_{m,M}[\mathcal P'(y)\xi]_{s_b+L_*}.
 \label{eq.iter.inv.lower}
\end{equation}
\end{theorem}
\begin{proof}
Write $f=(f_h,f_v,f_b,f_q)$ and solve for the full variation by
Theorem~\ref{thm.reg.norm.inverse} with source
$((m+1)\sigma f_h,f_v,f_b,0,f_q)$ for $\mathcal N'$.
The good forcing is $(h f_h,f_v,f_b,0,f_q)$.
The fourth row identifies the full variation with
$\mathcal R'(y)\xi$ upon setting $\xi_H=\delta h/\sigma$.
At $t=0$ the extra initial derivative is zero by that row.
Conversely every reduced solution gives this full variation, proving
uniqueness. The trace argument of Theorem~\ref{thm.reg.norm.inverse}
makes the division legitimate.

Let $E_r$ be the square root of the summed differentiated
symmetrizer energy of $V$ through order $r$. Its equivalence
constants with $\|V\|_{\mathcal X_r}$ are controlled by the low
bounds. By \eqref{eq.reg.fixed.sym}, \eqref{eq.iter.calc.rows}
and \eqref{eq.iter.inv.coeff}, setting $Y_j^*=1+\|y\|_j$,
\[
 E_r'\le C_{r,m,M}
 \big(E_r+[f]_r+Y_{r+5}^*(E_{s_b}+[f]_{s_b})\big).
\]
This uses the two-term product bound on $h f_h$ and the inclusion
$W^r\subset\mathcal H^r_{\nu_i}$ for each component.
At $r=s_b$ the coefficient $Y_{s_b+5}^*$ is bounded.
Apply Gronwall first there and then at $r\ge s_b$. Thus
\begin{equation}
 \|V\|_{C_t\mathcal X_r}\le C_{r,m,M}T
 \big([f]_r+Y_{r+5}^*[f]_{s_b}\big).
 \label{eq.iter.inv.good}
\end{equation}

For the spatial part, define $Z_r^*$ as the sum of the $C_t W^r$
norms of $\delta H,\delta v,\delta b,\zeta,\delta q$, including
the dependent vertical velocity. Recover $\delta H$ from
$(u+(Zh+a)\zeta)/\sigma$. By \eqref{eq.iter.calc.quot} its numerator
needs order $r+d_0$ in $W$. The descent for $\zeta$ uses one,
and the coefficient $Zh+a$ uses at most $r+d_0+2$ on $y$.
In the other rows the maximum descent is three for $\beta,z$,
and $Zv,Zb$ require at most three on $y$. In all products take
one factor high and all others at the low index, using
\eqref{eq.iter.inv.good} through $s_b+d_1$ for the low factors.
This gives
\begin{equation}
 Z_r^*\le C_{r,m,M}T\big([f]_{r+d_1}
                  +Y_{r+d_1+5}^*[f]_{s_b+L_*}\big)
 \quad(r\ge s_b).
 \label{eq.iter.inv.spatial}
\end{equation}
Here the low forcing norm is taken at $s_b+L_*$.
For example when $Zh$ is differentiated to high order, its companion
$\zeta$ can use the low good estimate at $s_b+1$. In the quotient
estimate we may use \eqref{eq.iter.inv.good} through $s_b+d_1$
on any low factor. This avoids any interpolation between the forcing
and a highest-order background coefficient.

For the time derivatives regard $V_{\rm full}=(H,v,b,\varphi,q)$
temporarily as independent raw fields. Multiply the varied
$\rho_*$ equation by $H$ to obtain
\[
 D_t\delta H=H f_h-\delta v'\cdot\hd H
     +(D_tH/H)\delta H-\alpha H\,\delta(P_i v^i).
\]
The remaining velocity, induction and $q$ equations have identity
time matrix. Their variations give $\pt\delta v,\pt\delta b,\pt\delta q$
by products of at most first spatial derivatives of the full fields
and their variations, together with the forcing. For example
$\delta(P_i v^j)=P_i\delta v^j-(P_i\zeta)Zv^j$.
The only additional background time derivative in the given
enthalpy formula is $\pt H$. The varied kinematic equation gives
\[
 \pt\zeta=\delta v^3-\delta v'\cdot\hd\varphi-v'\cdot\hd\zeta .
\]
Take the preceding velocity and scalar time derivatives in $W^s$,
and $\pt\zeta$ in $W^{s+1}$. Differentiating the last identity in
time now controls $\pt^2\zeta$ in $W^s$ using $\pt\delta v$,
$\delta v'$, $\pt v'$, $\hd\pt\varphi$ and $\hd\pt\zeta$,
without differentiating the forcing. The product bound gives in total
\[
 \|\xi\|_s\le C_{s,m,M}
 \big([f]_s+Z_{s+2}^*+Y_{s+3}^*([f]_{s_b}+Z_{s_b+2}^*)\big).
\]
Insert \eqref{eq.iter.inv.spatial}. The largest background index is
$s+2+d_1+5=s+L_*$ and the low factor uses $s_b+L_*$.
This proves \eqref{eq.iter.inv.inverse}. There is no factor $T$
on the full time norm. In particular the quantity $X_s$ from
Lemma~\ref{lem.reg.norm.q} is bounded by $C\|\xi\|_{s+2}$,
so \eqref{eq.iter.inv.inverse} also supplies the missing time norms
there at a stated additional loss of two orders.

For \eqref{eq.iter.inv.lower} apply \eqref{eq.iter.inv.inverse} to
smooth fields with $f=\mathcal P'(y)\xi$. Approximate $y,\xi$
in $Y_{s_b+D_*}$ by smooth functions with the required homogeneous
increment traces. First truncate in the common spatial eigenbasis,
uniformly on the compact ranges of all time derivatives in the norm.
Then approximate the highest time derivative of each finite component
by smooth functions and integrate, retaining the initial values
and, for $\varphi$, the initial first derivative. The strict geometric
margin persists and \eqref{eq.iter.inv.forward} gives convergence
of the residual in order $s_b+L_*$. This proves the extension.
\end{proof}

\subsection{Iteration and error summation}
\label{sub.iter.scheme}

For this subsection abbreviate $b_*=s_b$, $D=D_*$, $L=L_*$,
$p=p_0$, so $D=L+p$. The multiplier $S_\theta$ in this
subsection is the same orthogonal Jacobi--Fourier cutoff
$\Pi_\theta^{(\nu)}$ on every independent field and residual,
It acts on the independent variables in the constraint chart
and commutes with time derivatives.
By \eqref{Lnu.norm}, for $j\ge0$,
\begin{equation}
 \|S_\theta y\|_{r+j}\le C_{r,j}\theta^j\|y\|_r,\qquad
 \|(1-S_\theta)y\|_r\le C_{r,j}\theta^{-j}\|y\|_{r+j}.
 \label{eq.iter.scheme.smooth}
\end{equation}
The same holds for $[\,\cdot\,]_r$. The trial state for the linear
solve is $\mathcal R(S_\theta y)$, so both $K=0$ and the factor
$\sigma$ in the enthalpy are exact. Its initial data need not be
those of the iterate. Only the increment has prescribed zero
initial values. No commutator estimate for a sharp cutoff acting on
the energy equation is used here.

\begin{lemma}[Time regularity of a smoothed solve]\label{lem.iter.scheme.time}
The inverse of Theorem~\ref{thm.iter.inv.inverse} acts with the
same bounds when the background belongs to every $Y_r$ and the
forcing is continuous in time in every $W^r$, with strict geometric
margin. The solution then belongs to every $Y_r$.
\end{lemma}
\begin{proof}
Use the approximation at the end of Theorem~\ref{thm.iter.inv.inverse},
diagonalized over integer orders, and approximate the continuous
forcing in the same way. For smooth approximants $y_i,f_i$ the
solutions $\xi_i$ are uniformly bounded at each fixed order.
For the difference solve at $y_i$ with right side
\[
 f_i-f_j+(\mathcal P'(y_j)-\mathcal P'(y_i))\xi_j .
\]
By \eqref{eq.iter.inv.forward} this tends to zero at every fixed
order. Segments stay in a common nondegenerate neighborhood for
large $i,j$. Estimate \eqref{eq.iter.inv.inverse} gives convergence
in every $Y_r$, and \eqref{eq.iter.inv.lower} gives uniqueness.
\end{proof}

\begin{theorem}[Convergence at a finite index and persistence of smoothness]
\label{thm.iter.scheme.iteration}
Choose
\begin{equation}
 \lambda=4/3,\quad A=4D,\quad P=15D,\quad
 \theta_n=\theta_0^{\lambda^n}.
 \label{eq.iter.scheme.parameters}
\end{equation}
Let $y_0\in Y_{b_*+P}$ have norm at most $M$ there and have the
left side of \eqref{geom.nondeg} at most $1/8$. There is a
$\theta_0\ge2$ depending only on $m,M$ such that, provided
$[\mathcal P(y_0)]_{b_*}\le\theta_0^{-A}$, the iteration
\begin{equation}
 \widetilde y_n=S_{\theta_n}y_n,\qquad
 \xi_n=-\mathcal I(\widetilde y_n) S_{\theta_n}\mathcal P(y_n),
 \qquad y_{n+1}=y_n+\xi_n
 \label{eq.iter.scheme.step}
\end{equation}
converges in $Y_{b_*+3D}$ to a solution $y$ of $\mathcal P(y)=0$
with the same initial values and initial $\pt\varphi$ as $y_0$.
Its norm there is bounded by $C_{m,M}$ and the geometric bound
can be kept below $1/3$. For a smooth profile the convergence holds
in every $Y_r$ on the same time interval.
\end{theorem}

\begin{proof}
Let $r_n=[\mathcal P(y_n)]_{b_*}$ and suppose for the induction
that $\|y_n-y_0\|_{b_*+L}\le\epsilon$, for a fixed small
$\epsilon=\epsilon(m,M)>0$. This is true at the start.
By \eqref{eq.iter.scheme.smooth} the difference between the trial
state and the iterate in $Y_{b_*+p}$ is at most
$C(M+1)\theta_n^{p-L}$. By embedding, choosing $\epsilon$
small and $\theta_0$ large keeps the geometric bound below $1/3$
on the segments needed below, provided the new increment remains
in the same ball. The trial itself has uniformly bounded
$Y_{b_*+L}$ norm. Thus for every $j\ge0$, including indices
above the regularity of the unsmoothed profile, one has
\begin{equation}
 \|\xi_n\|_{b_*+j}\le C_{j,m,M}\theta_n^{j+L} r_n .
 \label{eq.iter.scheme.increment}
\end{equation}
Indeed, the high forcing contributes $\theta_n^{j+L}r_n$, and
the high background contributes at most $C_{j,m,M}\theta_n^j$
times a low forcing of size $C\theta_n^L r_n$.
Lemma~\ref{lem.iter.scheme.time} applies since both arguments are
spatially truncated.

Suppose $r_i\le\theta_i^{-A}$ through $i=n$. By
\eqref{eq.iter.scheme.increment} at $j=L$ the sum of increments
through $n$ in $Y_{b_*+L}$ is at most
$C\sum_{i\ge0}\theta_i^{2L-A}\le\epsilon$
on enlarging $\theta_0$. This justifies the segment bounds.
At $j=P$ summing only through $n-1$ yields
\begin{equation}
 1+\|y_n\|_{b_*+P}\le C_{m,M}
          \theta_n^{(P+L-A)/\lambda}.
 \label{eq.iter.scheme.high}
\end{equation}
For $n=0$ this follows from the profile bound. For $n\ge1$
use $P+L-A>0$ and the geometric majorant for the backwards
sum, since $\theta_{i+1}/\theta_i\ge2^{\lambda-1}$.

Taylor expansion gives the exact identity
\begin{equation}
\begin{aligned}
 \mathcal P(y_{n+1})={}&(1-S_{\theta_n})\mathcal P(y_n)\\
 &+(\mathcal P'(y_n)-\mathcal P'(\widetilde y_n))\xi_n\\
 &+\int_0^1(1-t)\mathcal P''(y_n+t\xi_n)[\xi_n,\xi_n]\,dt .
\end{aligned}
\label{eq.iter.scheme.residual}
\end{equation}
This formula includes the quadratic vertical velocity correction
through reconstruction. The first line is bounded at $b_*$ by
$C\theta_n^{p-P}(1+\|y_n\|_{b_*+P})$ by using
\eqref{eq.iter.inv.forward} at $b_*+P-p$.
The second is bounded by the same quantity times
$C\|\xi_n\|_{b_*+p}$, since the high tail of $y_n$ at $b_*+p$
has the same requirement. The last is bounded by
$C\|\xi_n\|_{b_*+p}^2$. Consequently
\begin{equation}
 r_{n+1}\le C_{m,M}
 \big(\theta_n^{p-P+(P+L-A)/\lambda}
             +\theta_n^{2(D-A)}\big).
 \label{eq.iter.scheme.recursion}
\end{equation}
The two exponents are $-6D+p/4$ and $-6D$, both strictly
less than $-\lambda A=-16D/3$. Increasing $\theta_0$ once,
before imposing the initial smallness, proves $r_{n+1}\le
\theta_{n+1}^{-A}$. This closes the induction. At $j=3D$
the increment exponent is $3D+L-A=-p$, so the series converges
in the asserted space. Continuity of \eqref{eq.iter.inv.operator}
gives the equation, and the homogeneous increment traces preserve
the initial conditions.

For smooth profiles the cutoff sequence and the interval are now
fixed. Suppose $r_n\le C_a\theta_n^{-a}$ for $a\ge A$.
Choose an integer $P_a>a-L$ so large that
\[
 p-P_a+(P_a+L-a)/\lambda\le 2(D-a).
\]
Use \eqref{eq.iter.scheme.increment} at $j=P_a$ and sum as in
\eqref{eq.iter.scheme.high}, with a constant allowed to depend on
$\|y_0\|_{b_*+P_a}$. The same three error bounds give
$r_n\le C_{a'}\theta_n^{-a'}$ with
$a'=2(a-D)/\lambda$, including $n=0$ by increasing the constant.
This recursion diverges to infinity starting at $4D$, since
$a'-3D=\tfrac32(a-3D)$. Equation \eqref{eq.iter.scheme.increment}
now gives convergence at every fixed order. The reconstructed
equations express the first time derivatives of $H,v,b,\varphi,q$
by smooth spatial expressions. Differentiating those equations
successively recovers all higher time derivatives.
\end{proof}

\subsection{Initial profile and smooth local solutions}
\label{sub.iter.loc}

We retain $b_*=s_b$, $D=L_*+3=n_m+12$ and $P=15D$.
Define
\begin{equation}
 N_{\rm hi}=b_*+P+5,\qquad R_{\rm sol}=b_*+3D,\qquad
 \mathcal D_N=|u_0|_{N,m}+|\tilde b_0|_{N,m+2}
                         +|\dv\tilde b_0|_{N,m+2}.
 \label{eq.iter.loc.indices}
\end{equation}
These indices are sufficient for the argument. In particular, the five extra orders in $N_{\rm hi}$
allow three weight descents followed by one ordinary spatial derivative.

\begin{lemma}[Profile at controlled order]\label{lem.iter.loc.profile}
Let \eqref{data.reg} hold with $\mathcal D_{N_{\rm hi}}\le M_0$.
There is a polynomial in time $y_0$ with the prescribed initial
values and $\pt\varphi(0)=u_0^3$, satisfying
\begin{equation}
 \|y_0\|_{b_*+P}\le C_{m,M_0},\qquad
 [\mathcal P(y_0)]_{b_*}\le C_{m,M_0}T .
 \label{eq.iter.loc.profile}
\end{equation}
Its geometric bound is at most $1/8$ for $T$ sufficiently small
depending only on $m,M_0$. The profile depends continuously on the
data in the indicated norms.
\end{lemma}
\begin{proof}
Take $(H_0,v_0,b_0,\varphi_0,q_0)
=(m+1,u_0,\tilde b_0,x_3,\dv\tilde b_0)$.
Compute $H_1,v_1,b_1,q_1$ as the time derivatives prescribed by
the full first-order system at zero, using $D_tH=-\alpha H P_i v^i$.
At this instant $P_i=\D_i$ and $d=1$. Thus each expression is a
sum of products with at most one spatial derivative of an initial
field. Define
\begin{equation}
\begin{aligned}
 (H,v',b,q)_{\rm app}
   &=(H_0,u_0',b_0,q_0)+t(H_1,v_1',b_1,q_1),\\
 \varphi_{\rm app}
   &=x_3+t u_0^3+\tfrac12t^2
       \big(v_1^3-u_0'\cdot\hd u_0^3\big).
\end{aligned}
\label{eq.iter.loc.jet}
\end{equation}
The last line ensures $\pt(D_t\varphi_{\rm app})(0)=v_1^3$,
since $\hd x_3=0$. Hence $\mathcal P(y_0)(0)=0$ in all rows.
By \eqref{eq.iter.calc.descent} the initial fields belong to
$W^{b_*+P+2}$ with a uniform bound. Lemma~\ref{lem.iter.calc.calc}
gives the first estimate and continuity of all polynomial
coefficients. Geometry follows by embedding and small time.
The same coefficients bound $\pt\mathcal P(y_0)$ at $b_*$
uniformly by the differential description in
Lemma~\ref{lem.iter.inv.forward}, since $\pt^3\varphi_{\rm app}=0$.
Integration proves the second estimate.
\end{proof}

\begin{proposition}[Uniqueness with a regularity margin]\label{prop.iter.loc.unique}
Suppose $y,\widetilde y\in Y_{R_{\rm sol}}$ solve the reduced
equations with the same initial fields and the same initial
$\pt\varphi$, and both satisfy the geometric bound strictly below
$1/2$. Then $y=\widetilde y$ on their common interval.
\end{proposition}
\begin{proof}
On a short subinterval starting at a time of agreement of the
initial traces put $\eta=\widetilde y-y$ and
$X(t)=\|\eta\|_{b_*}$ on the interval up to $t$.
The differential equations determine the time derivatives of
$H,v,b,q$ from these traces, and differentiation of
$\pt\varphi=v^3-v'\cdot\hd\varphi$ then determines
$\pt^2\varphi$. Hence $X$ is continuous and starts at zero,
even with the time derivatives in its definition. While $X$
is small, the segment between the two fields is nondegenerate.
For a fixed upper bound $B$ on both $Y_{R_{\rm sol}}$ norms,
\eqref{eq.iter.inv.lower}, Taylor's formula and
\eqref{eq.iter.inv.forward} give
\begin{equation}
 X(t)\le C_B[\mathcal P'(y)\eta]_{b_*+L_*}
       \le C_B\|\eta\|_{b_*+D}^2
       \le C_B X(t)^{4/3}.
 \label{eq.iter.loc.unique}
\end{equation}
For the last inequality use \eqref{Lnu.norm} between $b_*$
and $b_*+3D$ on each time derivative, then take suprema.
The constants are independent of the length of the subinterval
(up to one). Continuity excludes the positive branch near zero.
Restarting at the supremum of the agreement times proves the claim.
\end{proof}

\begin{theorem}[Local existence in the higher data scale]\label{thm.iter.loc.main}
For every $m>0$ and $M_0<\infty$ there exists $T=T(m,M_0)>0$
such that all data satisfying \eqref{data.reg} at $N=N_{\rm hi}$
with $\mathcal D_{N_{\rm hi}}\le M_0$ admit a solution of
\eqref{eq.h}, \eqref{eq.v}, \eqref{eq.mt}, \eqref{eq.phi},
\eqref{eq.q} with $h=\sigma H$ and $v^3=D_t\varphi$.
The independent fields belong to $Y_{R_{\rm sol}}$, are uniformly
bounded there, and satisfy the geometric bound below $1/3$.
The solution is unique in the class of
Proposition~\ref{prop.iter.loc.unique}. The map from the stated
data topology into $Y_{R_{\rm sol}}$ is continuous on this common
interval. Smooth data give smooth reference fields there.
The magnetic constraints propagate and the physical fields solve
the free-boundary equations classically in the plasma with the
prescribed vacuum traces.
\end{theorem}
\begin{proof}
Use the uniform bound for the profile in
Lemma~\ref{lem.iter.loc.profile} to fix $\theta_0$ in
Theorem~\ref{thm.iter.scheme.iteration}. Only then reduce $T$ to make
the geometric and residual bounds hold, using
$C_{m,M_0}T\le\theta_0^{-4D}$. This choice is uniform on the
data ball. Existence and smooth persistence follow from that
theorem, and uniqueness follows from \eqref{eq.iter.loc.unique}.

For continuous dependence keep the same cutoffs throughout the
ball. At each finite step the profile and iterate depend continuously
on the data in $Y_{b_*+P}$. Indeed, the residual is continuous
at $b_*$ by \eqref{eq.iter.inv.forward}. With a fixed cutoff, the
two smoothed fields then converge in every spatial order in their
respective time norms. The difference estimate in the proof of
Lemma~\ref{lem.iter.scheme.time} shows continuity of the resulting
increment in every $Y_r$. This proves the finite-step assertion
by induction. The tail in $Y_{R_{\rm sol}}$ is bounded uniformly by
$C_{m,M_0}\sum_{i\ge n}\theta_i^{-3}$ by
\eqref{eq.iter.scheme.increment}. The uniform limit is continuous.

Finally, the embedding \eqref{unw.embed} gives classical spatial
derivatives well beyond those needed in the constraint equations.
The identity $[D_t,P_i]F=-(P_i v^j)P_jF$ follows from $K=0$.
Contracting the induction equation and commuting derivatives gives
\[
 (D_t+P_i v^i)(P_j b^j)=0,\qquad
 (D_t+P_i v^i)(P_j(\sigma^\kappa b^j))=0
\]
in the interior, the latter since $D_t\sigma=0$. In each calculation
the two mixed first-derivative products cancel after interchanging
indices, and $P_iP_j=P_jP_i$ cancels the second derivatives.
Also $(D_t+P_i v^i)(\psi^m q)=0$. Thus horizontal transport and
the initial constraints give $P_j b^j=\psi^m q$ and
$P_j(\sigma^\kappa b^j)=0$. Expanding the latter recovers
\eqref{mt.div}, so \eqref{eq.v} is precisely the pulled-back
momentum equation. The $H$ equation gives mass conservation.
Since $J>0$, the map $(x',\varphi)$ is a diffeomorphism onto
the graph slab. The magnetic field vanishes on both faces.
The squared sound speed is $\gamma\sigma\psi$ and its outward
normal derivative there is $-\gamma\psi|\nabla_\Phi\sigma|$,
uniformly negative. This proves the physical assertions without
requiring the density $\sigma^m\psi^m$ to be smooth across a face.
\end{proof}

\begin{proposition}[Smooth local existence for each approximant]\label{prop.smooth.exist}
For each fixed $\delta>0$ and smooth data as in
Lemma~\ref{lem.data.approx}, the augmented system has a smooth local
solution with initial values
$((m+1)\si,u_0^\delta,\tilde b_0^\delta,x_3,\dv\tilde b_0^\delta)$.
\end{proposition}
\begin{proof}
Apply Theorem~\ref{thm.iter.loc.main} with the individual smooth datum.
\end{proof}

\section{Continuation and the finite-order limit}\label{sec.cont}

Put $n=\lceil m\rceil$ and $B=2n+11$. We use the energy
\eqref{def.EN} with index $K\ge B$. In this section $b=\mt$,
$P_i=\D_i^\Phi$, $Z=P_3$, $d=\psi^{-m}$, and
$M$ denotes a bound for $\mathscr E_B$ while \eqref{geom.nondeg}
and \eqref{phi.small} at index $B$ hold. Write
$L_K=(1+\mathscr E_K)^{1/2}$. All estimates below apply at each
time of a smooth solution on this set. We reduce the lifespan
index of Theorem~\ref{thm.iter.loc.main} for smooth solutions
and use that result as a restart construction.

\subsection{High-order recovery and multiplication}

\begin{lemma}[Tame multiplication at two indices]\label{lem.cont.prod.product}
Suppose $f_i$ is bounded by $C_M$ in $\mathcal H^{B-a_i}_{\lambda_i}$
and by $C_{K,M}L_K$ in $\mathcal H^{K-a_i}_{\lambda_i}$, where
$0\le a_i\le2$ and
$c_i=4+\lceil(\lambda_i)_+\rceil$.
The factor used in $L^\infty$ must have effective charge at most
$n+6$. Its effective charge is $a_i+c_i$ or, if an additional
squared weight $e>0$ is available there, the charge from
\eqref{eq.weight.prod} plus $a_i$.
Let $p_i$ and $k_i$ be the total and normal orders on $f_i$.
For two factors, assume $\sum p_i\le K$ and $p_i+a_i\le K$.
If the factor of larger differential order can use its native
$L^2$ weight after putting the smaller one in weighted $L^\infty$,
then the product has norm at most $C_{K,M}L_K$.
In particular this applies in $L^2_{k_1+k_2+w}$ when
$w\ge\max(\lambda_1,\lambda_2)$.
The same conclusion holds for any finite number of factors when
$\sum p_i\le K$, each $p_i+a_i\le K$, $a_i+c_i\le n+6$,
and $w\ge\lambda_i$ for all $i$.
\end{lemma}
\begin{proof}
Use a factor of largest differential order in weighted $L^2$.
Its required index in the scale with offset $a_1$ is $r_1=p_1+a_1$.
On every other factor use \eqref{Linf.HN}, or the surplus-weight
estimate \eqref{eq.weight.prod} when allowed by the target
weight. Denote the resulting indices by $r_i=p_i+d_i$,
where $d_i\le n+6$ includes the offset. Each $r_i$ is at most $K$,
since $p_i\le\lfloor K/2\rfloor$ for $i>1$ and
$\lfloor K/2\rfloor+n+6\le K$.

For two factors, if both indices exceed $B$, then
$r_1+r_2\le K+n+8\le K+B$. If just one exceeds $B$,
its excess is at most $K-B$ by $r_i\le K$.
For several factors, put $c=n+6$. If $r_1>B$ and an
additional index exceeds $B$, one has
\[
 \sum_i(r_i-B)_+\le
 \sum_i p_i+a_1-B-(B-c)\le K-B ,
\]
using $B-c\ge a_1$. If only $r_1>B$, use $r_1\le K$.
If $r_1\le B$ and an index $r_i$ with $i>1$ exceeds $B$,
then $p_1\ge p_i\ge B-c+1=c$. At least one such excess
consumes $B-c$ from the sum of orders other than $p_1$, and
$p_1+(B-c)\ge B$. Hence the total excess is again at most $K-B$.

For $K>B$, interpolate every factor between the indices
$B-a_i$ and $K-a_i$ by \eqref{Lnu.norm}. The sum of interpolation
exponents is $\sum_i(r_i-B)_+/(K-B)\le1$. H\"older's inequality
with the assigned weights gives $C_{K,M}L_K$ because $L_K\ge1$.
At $K=B$, all factors are bounded at the lower index directly.
\end{proof}

\begin{proposition}[Tame recovery from the high energy]\label{prop.cont.prod.recovery}
For $K\ge B$, the norms below are bounded by $C_{K,M}L_K$:
\begin{equation}
\begin{array}{c|l}
 (K-a,\lambda)&\text{fields in }\mathcal H^{K-a}_{\lambda}\\ \hline
 (K,m)&v,\varphi-x_3\\
 (K,m+2)& b,q\\
 (K-1,m-1)&h,v,\varphi-x_3\\
 (K-1,m)&\psi,J,A,\mu,\D_3 h,\hd\varphi\\
 (K-1,m+1)&d b,\ d|b|^2,\ Pv,\ b\\
 (K-1,m+3)&Pb\\
 (K-2,m)&Pv,\ b\\
 (K-2,m+2)&Pb .
\end{array}
\label{eq.cont.prod.inventory}
\end{equation}
At the corresponding orders with $K=B$ these norms are bounded
by $C_M$. Here $Pv$ and $Pb$ denote all coordinate gradient
components. The same bounds apply to $d$ at $(K-1,m)$.
\end{proposition}
\begin{proof}
At $B$ use Proposition~\ref{prop.equiv} and the magnetic gradient
estimate preceding Lemma~\ref{lem.base}. For $K>B$, recover $v,b$
using the good-unknown formulas with $Zv,Zb$ bounded by the
low norms, and handle order one by \eqref{interp.1}.
The energy directly controls $\varphi-x_3,q,\mu-1$ at the
indicated orders. This also bounds the shift in
\eqref{HD.from.Hhat} by $C_{K,M} L_K$. Recover $h$ at
$(K-1,m-1)$ using the bounded $Zh$ from the low order and Hardy
descent on $\varphi-x_3$. Thus the high-order displacement
does not need to be small. Initially $J$ at $(K-1,m+1)$
is controlled by $\D_3\varphi$.
At that order recover $\psi=(\mu/J)^{1/m}$ by differentiating
the smooth composition. In each Fa\`a di Bruno term place the
largest differentiated factor in $L^2$ and the others in
weighted $L^\infty$, and use the interpolation argument of
Lemma~\ref{lem.cont.prod.product}. Here $a=1$, $\lambda=m+1$,
and $\sum p_i\le K-1$. The low orders are bounded as above.
A Hardy step gives $\psi$ at $(K-2,m)$.

Now use \eqref{ell.Ugamma} at $|\gamma|=K-1$.
The differentiated composition remainder there uses
$\psi$ at $(K-2,m)$ and $\mu$ at $(K-1,m)$, with at least
two positive derivative orders of total $K-1$. If the
largest factor has offset $2$ and $\sum p_i=K-1$,
the sum-of-excesses argument still gives at most $K-B$:
when another charge is positive, it also subtracts
$B-(n+6)>1$ from the total. If no other charge is positive,
use $p_1+2\le K$. Thus this remainder is bounded by
$C_{K,M}L_K$. All other terms in $\mathfrak E_\gamma$
are estimated as in Proposition~\ref{prop.equiv}, with
$\D_3\psi$ in low $L^\infty$ and $D_\gamma J$ in its
preliminary weight $k+m+1$. Apply \eqref{ell.x3.est}
and obtain $\psi$ at $(K-1,m)$. Composition and the
good normal derivative of $h$ give $J,A,d,\D_3 h$ at the
claimed orders. For $db,d|b|^2,Pv$ use
Lemma~\ref{lem.cont.prod.product} at $(K-1,m+1)$ after one
Hardy descent on $b$ and direct differentiation of $v$.
One further descent gives the required $(K-2,m)$ bounds.

It remains to recover $Pb=A\nabla b$. The ordinary gradient is
already controlled at $(K-1,m+3)$ by the norm of $b$ at $(K,m+2)$.
In each term $(D_1 A)(D_2\nabla b)$ let $p_i,k_i$ be the total
and normal orders of $D_i$. We have $p_1+p_2\le K-1$.
If $p_1\le p_2$, put $\sigma^{k_1/2}D_1 A$ in $L^\infty$
and use $L^2_{k_2+m+3}$ for the other factor.
If $p_2<p_1$, use $L^2_{k_1+m}$ for $D_1 A$ and apply
\eqref{eq.weight.prod} to $\sigma^{(k_2+3)/2}D_2\nabla b$
with $\lambda=m+3$, $e=3$. Including the offset of one,
the two respective supremum requirements are $p_1+n+5$ and $p_2+n+4$.
Lemma~\ref{lem.cont.prod.product} gives the bound $C_{K,M}L_K$
in either case. One application of \eqref{hardy.step} now gives
$Pb$ at $(K-2,m+2)$. This proves the inventory before any
mixed tension product is estimated.
\end{proof}

\subsection{Endpoint allocation for magnetic products}
\label{sub.budget}

\begin{proposition}[Endpoint weights for the magnetic products]
\label{prop.budget}
Under the bounds in \eqref{eq.cont.prod.inventory}, the magnetic
products listed in the table below satisfy the two-factor estimate of
Lemma~\ref{lem.cont.prod.product} for all $K\ge B$, including
$K=B=2\lceil m\rceil+11$:
\begin{equation}
\begin{array}{l|rrrr}
 \text{product}&(\lambda,a)\text{ for the smaller factor}
   &\lambda_1&w&e\\ \hline
 A\,\nabla b &(m+3,1)&m&m+3&3\\
 \mathcal R^{\rm sp}(b)\text{ mixed term}
      &(m+3,1)&m&m+4&4\\
 \text{mixed tension},\ t=0,1
      &(m+3,1)&m+1&m+4-t&3-t\\
 \text{mixed tension},\ t=2,3,4
      &(m+2,2)&m&m+t&t\\
 \text{horizontal transport of }b,q
      &(m+2,1)&m&m+2&2
\end{array}
\label{eq.budget.table}
\end{equation}
\end{proposition}
\begin{proof}
In a product with target weight $k_1+k_2+w$, assign the larger
differential order to $L^2$, with native weight $k_1+\lambda_1$.
If $w>\lambda_1$ and the difference is an integer, the smaller
factor may use $e=w-\lambda_1$ in \eqref{eq.weight.prod}.
The only factors in the inventory or transport products for which
the unadjusted charge $a+4+\lceil\lambda_+\rceil$ exceeds $n+6$
are the magnetic gradients and the horizontal derivatives of
$b,q$ at weight $m+2$. The table \eqref{eq.budget.table} lists the
allocations when these are the lower-order factors, where the first row
recalls the independent estimate already proved for $Pb$ and the offset
$a$ refers to the available order $K-a$.
The corrected charge $a+3+\lceil(\lambda-e)_+\rceil$
is at most $n+5$ in each row. When $A$, $db$ or $v$ is the
smaller factor, its native charge is at most $n+6$. The
same charge applies to $\D_3v$ at the descended scale
$(K-2,m)$ and to the descended factors $db$, $d|b|^2$.
All remaining product terms in the energy remainder estimates have
charges at most $n+6$ immediately from their listed indices.
Undifferentiated bounded multipliers use the low bounds.

For $K\ge B$ the smaller order is at most $\lfloor K/2\rfloor$
and $\lfloor K/2\rfloor+n+6\le K$. Thus the two-factor interpolation
in Lemma~\ref{lem.cont.prod.product} holds also at $K=B$.
For the mixed tension rows the orders remaining after differentiating
$\sigma^2$ sum to at most $K-t$, as in the proof of
Lemma~\ref{lem.Q}. For $t\ge2$ this ensures the individual bound
$K-2$ for both factors. For $t=0,1$ each factor has at most
$K-1$ derivatives because the original split is strict.
For the transport and spatial commutators the differentiated
gradient likewise carries at most $K-1$ further derivatives.
These checks give the individual order restrictions required by
Lemma~\ref{lem.cont.prod.product}.
\end{proof}

\subsection{High-order energy inequality}

\begin{theorem}[Propagation of the high weighted energy]\label{thm.cont.energy.energy}
On the set specified at the beginning of Section~\ref{sec.cont}, for $K\ge B$,
\begin{equation}
 \frac{d}{dt}\mathscr E_K\le C_{K,m,M}(1+\mathscr E_K).
 \label{eq.cont.energy.energy}
\end{equation}
\end{theorem}
\begin{proof}
We give the derivative allocations for the nonlinear remainders.
Put $k=\operatorname{ord}_3 D$ and denote
$L^2_{k+w}$ as the target weight. When $t$ normal derivatives hit
$\sigma^a$, the new base for the other factors is
$w+t+2(a-t)_+$. For $a=1,2$ the range of $t$ is $0\le t\le2a$.
Fixed polynomial factors and undifferentiated first derivatives
in the remainders are bounded in low $L^\infty$.

In \eqref{RA.low} use $A,J,\hd\varphi$ at $(K-1,m)$,
with the products $A_3^3 A_i^p$ first estimated there.
In \eqref{def.Rsp}, after the part containing
$\mathcal R_{A,i,D}^{\rm low}$, the pairs are
\[
\begin{array}{c|c|c}
 F & \text{second factor and its scale} & w\\ \hline
 h & \D_3h\ (K-1,m)&m\\
 v & \D_3v\ (K-1,m+1)&m+1\\
 v,\ |D|\le K-1 & \D_3v\ (K-2,m)&m\\
 b & \D_3b\ (K-1,m+3)&m+4 .
\end{array}
\]
The first factor is $A_i^3$ at $(K-1,m)$.
The smaller-order $v$ row is used for the acoustic correction at
normal order $k-1$, whose weight there is $L^2_{(k-1)+m}$.
All products have total order at most $K$, with individual
orders bounded by the indicated indices. For $F=\sigma$
only the second derivative of $\sigma$ enters the mixed term,
so the coefficient derivative has normal order $k-1$ and is
controlled at $(K-1,m)$.

In \eqref{def.Q1}, the term $\mathcal V_D\cdot\nabla_\Phi h$
belongs to the principal pairing \eqref{tilt.cancel}.
For $\mathcal R_D^{\rm tr}(h)$ with $|\beta|=1$, place the
differentiated $v$ in low weighted $L^\infty$ and
$\mathcal H_{\alpha-\beta+e_r}$ in its energy weight.
If $|\beta|\ge2$, expand this good unknown, use $v$ at
$(K-1,m-1)$ and the horizontal derivatives of $h,\varphi$
at $(K-2,m-1)$. These pairs have total order at most $K$
with the horizontal derivative already on the field.
The first-order horizontal coefficient $\D_rh$ provides
one full factor of $\sigma$ in the term involving $D_{\alpha-e_r}Pv$.
For the sum with $|\beta|\ge2$ expand $D_\beta h=(m+1)D_\beta(\sigma\psi)$.
For $t=0,2$ the available base is $m+1$, using $\psi$ at
$(K-1,m)$ and $Pv$ at $(K-1,m+1)$. For $t=1$ it is $m$,
using $Pv$ at $(K-2,m)$. These allocations also cover derivatives
with no normal component. The final terms in \eqref{def.Q1}
use the explicit $\sigma$, bounded $D_t(d|b|^2)$
from \eqref{eq.psi.mu} and \eqref{eq.mt}, and the same
transport product for $\mathcal R_D^{\rm tr}(\sigma)$.
Terms multiplying a single good unknown are bounded by
its energy times the low multiplier bound.

In \eqref{def.Q2}, \eqref{Dpsi.good} uses $\psi$ at $(K-1,m)$
and products of its strictly lower derivatives. Their total
is at most $K$ and each individual order plus its offset is
at most $K$. Apply the multiple-factor estimate
of Lemma~\ref{lem.cont.prod.product}. For $F\in\{b,qb,|b|^2\}$
use the tame algebra at $(K,m+2)$ and Hardy descent at
$(K-1,m+1)$. For $\sigma^2 F$ the reduced weight base
$m+t+2(2-t)_+$ is at least $m+2$ for $0\le t\le4$.
For $\sigma |b|^2$, the bases for $t=0,1,2$ are $m+2,m+1,m+2$.
Consequently $\sigma^2 F$ and $\sigma|b|^2$ are controlled
at $(K,m)$, as are their good derivatives in $L^2_{k+m}$.
Use these weighted fields directly in the two mixed products
with positive derivatives of $d$ in \eqref{def.Q2}.
In the mixed term with $D_\beta(\sigma^2db^l)
D_{\alpha-\beta}P b$, for $t=0,1$ use $(K-1,m+1)$ for $db^l$
and $(K-1,m+3)$ for $Pb$. For $t\ge2$ use $(K-2,m)$
and $(K-2,m+2)$, respectively. Here $\beta$ and
$\alpha-\beta$ both have positive order, so $|\alpha-\beta|\le K-2$
in the latter case. In the remaining pair
$D_\beta(\sigma d|b|^2)D_{\alpha-\beta}P_i\sigma$ use
$(K-1,m+1)$ for $d|b|^2$ when $t=0,1$, and $(K-2,m)$
when $t=2$, with $P_i\sigma$ always at $(K-1,m)$.
All allocations follow the same two-factor estimate.

The products in \eqref{def.Q3} involving $D_\beta b$
and $D_{\alpha-\beta}Pv$ use $(K-1,m+1)$ for both factors.
In $\mathcal R_D^{\rm tr}(v)$ and $\mathcal R_D^{\rm tr}(b)$,
use $v$ at $(K,m)$ and horizontal derivatives of $v,b,\varphi$
at order $K-1$ with their native weights $m,m+2,m$ and
the allocations of Proposition~\ref{prop.budget}.
The terms multiplying $\mathcal R^{\rm sp}$ use the table above.
This gives
\begin{equation}
 \|\widehat{\mathfrak Q}^{(1)}_D\|_{L^2_{k+m-1}}
 +\|\widehat{\mathfrak Q}^{(2)}_D\|_{L^2_{k+m}}
 +\|\mathfrak Q^{(3)}_D\|_{L^2_{k+m+2}}
 \le C_{K,m,M}L_K .
\label{eq.cont.energy.remainders}
\end{equation}
In all the two-factor allocations the charges are within the
range in Lemma~\ref{lem.cont.prod.product} by
Proposition~\ref{prop.budget}, including at $K=B$.

For the transport variables use the same rule on the commutators
in \eqref{est.trans}. In the $\mu$ equation write
$D(\mu\hd\cdot v')=\mu D(\hd\cdot v')+
\sum_{0<\beta\le\alpha}\binom{\alpha}{\beta}
(D_\beta\mu)D_{\alpha-\beta}(\hd\cdot v')$.
Use $(K-1,m)$ for $\mu$ and $\hd\cdot v'$.
For $\varphi$ and $q$ use $(K,m)$ for $v'$ and
$(K-1,m)$ or $(K-1,m+2)$ for the horizontally
differentiated argument. The undifferentiated weights and their
material logarithmic derivatives are bounded relative to their
reference weights by the low norms, by \eqref{reynolds}
and the equations for $h$ and $J$. Thus the transport energy
derivatives are bounded by $C_{K,m,M}L_K^2$.
For the three coupled components use the exact cancellations
in \eqref{tilt.cancel} and the proof of Lemma~\ref{lem.sym}.
There the coefficient bounds before the remainder pairings
only involve low first derivatives and \eqref{geom.nondeg}.
The base energy is treated by \eqref{phys.cons}.
Together with \eqref{eq.cont.energy.remainders} this proves
\eqref{eq.cont.energy.energy}.
\end{proof}

\subsection{Smooth restart and the common lifespan}

\begin{lemma}[Restart from a nonflat reference state]\label{lem.cont.life.restart}
Take the indices $s_b$ and $P$ of \eqref{eq.iter.scheme.parameters}
and put $r=s_b+P$.
A smooth initial state $(H_*,v_*,b_*,\varphi_*,q_*)$ for the
augmented equations with sum of the $W^{r+2}$ norms bounded
by $M_*$, and with the left side of \eqref{geom.nondeg} at
most $1/16$, admits a smooth solution for a time
$\tau=\tau(m,M_*)>0$. The state may be taken on a time slice
of a smooth solution. No vanishing of $\varphi_*-x_3$ is
required. Here $W^r=\mathcal H^r_{m-1}$.
\end{lemma}
\begin{proof}
Use the first-order right sides at the state to define
$H_1,v_1,b_1,q_1$. Use $\varphi_1=v_*^3-v_*'\cdot\hd\varphi_*$
and $\varphi_2=v_1^3-v_1'\cdot\hd\varphi_*
-v_*'\cdot\hd\varphi_1$. To bound the initial profile in $Y_r$
one needs the mixed spatial derivatives of $\varphi_*$ in
$\hd\varphi_1$ and the derivatives in $v_1$. The estimate
$\|\hd^2\varphi_*\|_{W^r}\le C\|\varphi_*\|_{W^{r+2}}$
and \eqref{eq.iter.calc.descent} supply both requirements.
With
$\varphi_{\rm app}=\varphi_*+t\varphi_1+t^2\varphi_2/2$,
the reconstructed velocity and its first time derivative at
zero are $v_*,v_1$. Take affine time polynomials for the other
fields as in \eqref{eq.iter.loc.jet}. This gives norm at most
$C_{m,M_*}$ in $Y_r$, geometric bound at most $1/8$ after
shrinking time, and residual bounded by $C_{m,M_*}t$ in the
lowest residual norm. For the latter differentiate the
polynomials and use \eqref{eq.iter.inv.forward} at $s_b$.
Apply Theorem~\ref{thm.iter.scheme.iteration} with the resulting
uniform bound. Smoothness persistence gives the assertion on
that interval. If the original state satisfies the magnetic
constraints, the transport proof in Theorem~\ref{thm.iter.loc.main}
preserves them in the restarted solution.
\end{proof}

\begin{theorem}[Common smooth lifespan from $\mathscr E_B(0)$]
\label{thm.cont.life.lifespan}
Take smooth compatible data as in \eqref{data.reg} at the flat
initial state. If $\mathscr E_B(0)\le M_0$, there is
$T=T(m,M_0)>0$ on which the smooth solution exists,
with $\mathscr E_B(t)\le2\mathscr E_B(0)$, the left side of
\eqref{geom.nondeg} at most $1/16$, and
$\mathcal I_{\ge2}(t)\le\delta_0(m,B)/2$ at order $B$.
Every finite high energy there is bounded by
\begin{equation}
 1+\mathscr E_K(t)\le
 (1+\mathscr E_K(0))\exp(C_{K,m,M_0}t),\qquad K\ge B .
 \label{eq.cont.life.gronwall}
\end{equation}
\end{theorem}
\begin{proof}
Start by Theorem~\ref{thm.iter.loc.main} for each individual
smooth datum. The initial energy is bounded below by a positive
constant depending only on $m$, from the reference pressure
term. Work until the first exit from the $B$-order assumptions
in \eqref{boot.E}, \eqref{geom.nondeg} and \eqref{phi.small}.
Theorem~\ref{thm.cont.energy.energy} at $K=B$ bounds the energy
derivative there by $C_{m,M_0}$.
The transport calculation for the displacement gives
$\mathcal I_{\ge2}(t)^2\le C_{m,M_0}t$, since its weighted
energy starts at zero and is equivalent to the fixed weighted
sum. The equations for $\varphi,\psi,\mu$ bound the time
derivative of the geometric quantities in $L^\infty$ using
\eqref{equiv.unw}. Therefore one can choose a positive time
$2T$ depending only on $m,M_0$ on which all three strict
improvements in the statement hold whenever the solution exists.
Gronwall gives \eqref{eq.cont.life.gronwall} up to that time.

Take a fixed $K\ge r+5$ with $r$ as in Lemma~\ref{lem.cont.life.restart}.
By \eqref{eq.cont.prod.inventory}, Hardy descent to $W$ bounds
$H,v,b,\varphi,q$ in $W^{r+2}$ throughout the interval of
smooth existence below $2T$. For example $b,q$ require three
descents, and $H$ at $(K-1,m)$ requires one.
This restart norm depends on the individual high initial energy
$\mathscr E_K(0)$ but is bounded uniformly in the restart time.
Lemma~\ref{lem.cont.life.restart} supplies a positive extension
time uniform along that particular trajectory. If the maximal
smooth time were at most $T$, restart sufficiently near it to
cross it. Use Proposition~\ref{prop.iter.loc.unique} on the
overlap and the strict geometric margin to identify the smooth
solutions. This contradicts maximality. The construction time
at a restart is allowed to depend on high norms because the
argument keeps them finite uniformly up to the candidate
endpoint.
\end{proof}

\subsection{Finite-order existence}

\begin{theorem}[Existence at the prescribed data order]\label{thm.cont.lim.limit}
Let $N\ge B=2\lceil m\rceil+11$ and assume \eqref{data.reg}.
There is $T>0$ depending only on $m,N$ and a bound for the three
initial norms at order $N$ on which the physical-vacuum equations have a
classical solution in the moving plasma. In the reference slab
the limit has
\begin{equation}
\begin{aligned}
 (v,\varphi-x_3)&\in C_t\mathcal H^{N-1}_m
                         \cap L^\infty_t\mathcal H^N_m,\\
 (b,q)&\in C_t\mathcal H^{N-1}_{m+2}
                         \cap L^\infty_t\mathcal H^N_{m+2},\\
 (\psi,J,A,\mu)&\in C_t\mathcal H^{N-2}_m
                         \cap L^\infty_t\mathcal H^{N-1}_m .
\end{aligned}
\label{eq.cont.lim.reg}
\end{equation}
Its good-unknown energy obeys
$\operatorname*{ess\,sup}_{0<t<T}\mathscr E_N(t)
\le 2\mathscr E_N(0)$.
\end{theorem}
\begin{proof}
Use Lemma~\ref{lem.data.approx} at $N$.
The smooth initial energies converge at order $N$:
$D\varphi=0$ for $|D|\ge2$ initially and the enthalpy shift
in \eqref{def.Hhat} is a fixed smooth profile derivative times
$\sigma|b_0|^2$. This expression is continuous in the indicated
initial topology, since $\sigma|b_0|^2$ is controlled in
$\mathcal H^N_m$ by the multiplication used in
\eqref{eq.cont.energy.remainders}.
Weights at the initial time are fixed. Take the common interval of
Theorem~\ref{thm.cont.life.lifespan} at $B$. For $N>B$ shorten
it so that $\exp(C_{N,m,M_0}T)\le 1+c_m/(1+c_m)$, where $c_m>0$
is the lower bound for the initial energy from the pressure term.
Then \eqref{eq.cont.life.gronwall} implies
$\mathscr E_N(t)\le2\mathscr E_N(0)$ for every approximant.
Proposition~\ref{prop.cont.prod.recovery} at $K=N$ gives the
uniform bounds in \eqref{eq.cont.lim.reg}, while
\eqref{equiv.unw} is available at $B$. In particular no additional
smallness assumption on the order-$N$ displacement is needed.
Use the first-order equations to bound
$\pt(v,\varphi,\psi,b,q,\mu)$ in $H^3$ uniformly.
For $\pt J,\pt A$ use $\pt\varphi$ in $H^4$, using
$v,\varphi$ in $H^5$ and the kinematic equation.
In the momentum equation $\nabla_\Phi h$ has this $H^3$
bound since $h=\sigma H$, $H=(m+1)\psi\in H^4$.
Thus there is equicontinuity in $H^3$ and uniform boundedness
in $H^4$. Rellich compactness and interpolation give a
subsequence converging in $C_t H^{3+\vartheta}$ for
$1/2<\vartheta<1$, hence in $C_t C^2$.
All reference equations pass to the limit distributionally.
They express the first time derivatives by continuous spatial
expressions, so the equations hold classically. The initial
values and the constraints pass in the same topology. The
push-forward and physical-vacuum conditions then follow as
in Theorem~\ref{thm.iter.loc.main}.

For \eqref{eq.cont.lim.reg}, interpolate the convergence
in the relevant weighted $L^2$ spaces with the uniform
higher weighted bounds using \eqref{Lnu.norm}. This gives
strong convergence at each of the stated continuity orders.
Finally take a weak-star limit in the weighted $L^\infty_t L^2_x$
space of the finite vector of energy variables. On compact
subsets of the interior these limits are their distributional
formulas, because the underlying derivatives are bounded
weakly and the multiplying coefficients converge uniformly.
The same is true after multiplying by the square roots of
the reduced symmetrizer weights, which converge uniformly
with positive lower bounds by the geometric margin.
Weak-star lower semicontinuity of the norm for this joint
vector yields the asserted essential-supremum inequality.
\end{proof}

\subsection{Strong continuity of the energy}

\begin{auxlemma}[Identification of a weighted source]
Let $\ell>-1$ and let $G_j$ be bounded in $L^\infty_t L^2_\ell$.
Suppose on every compact interior subdomain that $G_j$ is a fixed
finite sum of products $X_jY_j$, where $X_j$ converges weakly in
space-time $L^2$ and $Y_j$ converges uniformly. Then $G_j$ converges
weak-star in $L^\infty_t L^2_\ell$ to the sum of the limiting products.
\end{auxlemma}
\begin{proof}
Take a weak-star cluster point. Against a smooth test supported away
from the faces, absorb the fixed weight and $Y_j$ into the test.
The resulting functions converge strongly in space-time $L^2$,
so the cluster point equals the stated sum in the interior.
Such tests are dense in $L^1_tL^2_\ell$: first discard two shrinking
collars by absolute continuity of the integral and dominated
convergence in time, then smooth in the interior. The uniform bound
extends the identification to all tests and gives uniqueness of the
cluster point. This argument identifies a source in the weighted space.
Boundary terms in an equation still require a separate adjoint argument.
\end{proof}

\begin{theorem}[Energy identity for the finite-order limit]
\label{thm.cont.strong.cont}
In Theorem~\ref{thm.cont.lim.limit} the finite vector of all
energy variables in \eqref{def.EN} is strongly continuous in
the fixed product of its weighted $L^2$ spaces. In particular
$\mathscr E_N$ is absolutely continuous and the upper bound
$2\mathscr E_N(0)$ holds at every time. Moreover
\begin{equation}
 (v,\varphi-x_3)\in C_t\mathcal H^N_m,\qquad
 (b,q)\in C_t\mathcal H^N_{m+2},\qquad
 (\psi,J,A,\mu,\D_3 h)\in C_t\mathcal H^{N-1}_m .
 \label{eq.cont.strong.cont}
\end{equation}
\end{theorem}
\begin{proof}
For $D=D_\alpha$ of order at least two and normal order $k$,
let $W_D=(\widehat{\mathcal H}_D,\mathcal V_D,
\widetilde{\mathcal B}_D)$. For $k\ge1$ apply the pointwise
identity of Proposition~\ref{prop.tilt} to the bracket in
\eqref{gu.h}. Its two terms are $A_i^3\mathcal V_D^i$ and
$\sum_{r=1}^2\mathcal V_{\alpha-e_3+e_r}^r$.
Writing $H=h/\sigma$, the first term together with
$\mathcal V_D\cdot\nabla_\Phi h$ gives the normal drift of
\eqref{eq.reg.coup.blocks} plus an order-zero term with an
explicit $\sigma$ from $\nabla H$. The other term uses the
velocity energy weight at normal order $k-1$, which is precisely
the receiving enthalpy weight at $k$.
Thus, on each smooth approximant, the principal operator on
$W_D$ is the first three rows of $B_k$ in
\eqref{eq.reg.coup.blocks}. The remaining unknowns,
$D(\varphi-x_3),Dq,D(\mu-1)$, use scalar horizontal transport,
and their order ranges are those of \eqref{def.EN}.
At $D=I$ these three transport sources are respectively
$v^3$, $0$ and $-\mu\hd\cdot v'$, with no commutator.
The sources $G_D$ of all these equations are bounded in
$L^\infty_t E_D$ by \eqref{eq.cont.energy.remainders} and the
transport estimates, where $E_D$ denotes the relevant weighted
product or scalar space.

Take weak-star limits of the sources. For clarity, the weak
form uses the adjoint in the fixed $E_D$ pairing, with tests
smooth up to both faces. It passes from the approximants to
the limit. In fact the adjoints on a fixed test converge
strongly in $E_D$ and uniformly in time. This follows from
\eqref{eq.reg.coup.pair}, since the coefficient and its first
derivatives converge uniformly. Each grouped adjoint has the
same derivative mapping, including the drift in the acoustic
row. The lower order magnetic multiplication in the reverse
derivative carries $\sigma$ and is bounded between the indicated
weights. This procedure prescribes the weak formulation at
the faces. The initial terms converge by the initial data
convergence and the formula for the good unknowns at the flat
initial slice. The weighted weak limits of the unknowns agree
with their interior distributional formulas by
Theorem~\ref{thm.cont.lim.limit}.
We now apply the preceding lemma componentwise to identify the
weak-star limits of the sources before using them.
On any compact subset of the interior the weights are bounded above
and below by positive constants. The lower-order convergence in
\eqref{eq.cont.lim.reg} gives strong local convergence through
$\lfloor N/2\rfloor+1$ derivatives in the uniform norm, since
\[
 N-2-(\lfloor N/2\rfloor+1)>3/2 \qquad(N\ge13).
\]
In a product in \eqref{def.Q1}--\eqref{def.Q3} or a transport
commutator, expand the differentiated factors as in the proof of
\eqref{eq.cont.energy.remainders}. All factors except one of
largest order use at most $\lfloor N/2\rfloor$ derivatives on
their corresponding fields in \eqref{eq.cont.prod.inventory}.
The additional derivative in a gradient or a shifted good unknown
requires at most one. Undifferentiated coefficients and their required
low derivatives converge uniformly. The remaining factor converges
weakly locally, by its uniform bound and distributional identification,
also when it is an energy component. In particular a term with a
top derivative of $\psi^{-m}$ is first rewritten by \eqref{Dpsi.good}.
Thus the products converge distributionally in the interior to the
formulas evaluated on the limiting fields. These formulas agree with
$G_D$ almost everywhere, since the weighted $L^2$ spaces carry no
mass on the faces. The preceding adjoint argument separately gives
the equation for tests meeting either face.
For each limiting equation write $\pt W_D+B_k W_D=G_D$, or
the scalar transport version. The smooth cutoffs of
Lemma~\ref{lem.reg.coup.pairs} give
\begin{equation}
 \pt(\mathbb J_k W_D)+B_k\mathbb J_k W_D
   =\mathbb J_kG_D-[\mathbb J_k,B_k]W_D .
 \label{eq.cont.strong.eq}
\end{equation}
The finite-band proof of \eqref{eq.reg.coup.pair.bound} and the
resolvent estimate need only spatial $W^{2,\infty}$ coefficients,
uniform here by the recovered spatial bounds. The commutator
converges strongly for almost every time and is uniformly bounded.
Hence the right-hand side converges to $G_D$ in $L^1_tE_D$.
The initial values of the cutoffs converge strongly in $E_D$.

Use the reduced symmetrizer of \eqref{eq.reg.fixed.sym} on
differences of cutoff solutions. For transport use the corresponding
single weight divided by its fixed power of $\sigma$.
The matrices and their inverse are bounded, and their time
derivatives are bounded because $H,J$ have bounded time derivatives
by the equations. The cutoff functions have classical spatial
derivatives, and normal energy flux vanishes at the two faces
as in \eqref{eq.reg.fixed.sym}. Apply the two-cutoff estimate in the proof of
Theorem~\ref{thm.reg.fixed.fixed} at order zero to this block,
with $B_k$ and $E_D$ replacing $L$ and $\mathcal X_0$.
Only the quadratic form bound, the time derivative of the
symmetrizer and strong convergence of the defects are used.
Thus the cutoffs are Cauchy in $C_t E_D$. The quadratic form
of the principal operator extends to $E_D$ by that same
integration by parts. Passing to the limit gives the integrated
energy identity, including the $G_D$ and time-weight terms.
Order zero in the first three components is already continuous
by classical regularity and has the base energy identity obtained
from \eqref{phys.cons} and the enthalpy equation. This proves
the asserted time continuity and absolute continuity. The
essential bound in Theorem~\ref{thm.cont.lim.limit} now
holds at every time.

To recover \eqref{eq.cont.strong.cont}, use the good-unknown
formulas for $v,b$ and the strong weighted derivatives of
$\varphi,q,\mu$. Coefficients $Zv,Zb$ are continuous in
$L^\infty$, and the omitted first-order derivatives are
continuous by interpolation. In \eqref{ell.Ugamma}, the
preliminary derivatives of $J$ are now continuous in
$\mathcal H^{N-1}_{m+1}$ from $\varphi$. The terms of
$\mathfrak E_\gamma$ are continuous in $L^2_{k+m}$ using the
multiple-factor estimate, the already strong
$\mathcal H^{N-2}_m$ of $\psi$, and the improved continuity of
$\mu$. The pressure shift in $\mathcal H_{k+1,\gamma'}$
is continuous by its formula and the energy continuity.
To justify recovery at every time, first use
\eqref{ell.Ugamma} on the full-measure set where the high norms
are finite and the identities hold. For $U=D_\gamma\psi$ and
$\ell=k+m$ one has $U,\sigma\D_3U\in L^2_\ell$ there.
Estimate \eqref{ell.x3.est} extends to this graph space. Indeed,
multiply by a cutoff vanishing within distance $\epsilon$ of
each face and equal to one beyond $2\epsilon$.
Its derivative multiplied by $\sigma$ is uniformly bounded
and supported in the two collars, so the error tends to zero
in $L^2_\ell$. Interior smoothing completes the approximation.
Apply the estimate to differences at two times in the full-measure
set. The right side of \eqref{ell.Ugamma} has a continuous
representative by the preceding bounds, hence is uniformly continuous.
The top derivatives of $\psi$ therefore extend continuously to
every time, with their values fixed by the lower-order limit.
Composition and the formula for $\D_3 h$ in
Proposition~\ref{prop.equiv} give \eqref{eq.cont.strong.cont}.
Multiplication by $\sigma$ also gives
$h\in C_t\mathcal H^{N-1}_{m-1}$ by expanding up to two
normal derivatives on the factor $\sigma$.
\end{proof}

\subsection{Uniqueness across moving graph domains}
\label{sub.unique}
Luo, Xin and Zeng~\cite{LXZ14} used extension and relative entropy
to compare physical-vacuum Euler flows. For MHD the mixed magnetic
terms involve the kinetic weight of the second plasma even outside
the first. We use the sum of two directed energies to retain that weight.
\begin{theorem}[Relative energy for classical graph solutions]
\label{thm.cont.uniq.unique}
Two solutions of the regularity of Theorem~\ref{thm.cont.lim.limit},
with identical initial data and the stated geometric bounds, coincide.
The argument uses the signed enthalpy in a collar outside each
graph and zero extension of the magnetic field.
\end{theorem}
\begin{proof}
Work on a short interval starting at a time at which the domains
and solutions agree. Write $\rho_i,u_i,B_i,h_i$ for the Eulerian
fields and $p_i=\rho_i^\gamma$. The reference $C_t C^2$ bounds
and the equations imply $C_t C^1$ bounds on the first time
derivatives of the Eulerian velocity and enthalpy up to each
face. For enthalpy this follows directly from its transport
equation. For momentum the Lorentz acceleration is a sum of
terms with factors $\sigma$ or $\sigma^2$ and spatial
derivatives of the reference fields. Smooth inverse coordinates
with $J>0$ preserve the required regularity.

Use the outward signed vertical coordinate $z$ on a collar of a
face, so the interior has $z<0$. For $F=h_i,u_i$ extend to $z>0$
by
\begin{equation}
  \widetilde F(t,x',z)=6F(t,x',-z)-8F(t,x',-2z)+3F(t,x',-3z).
  \label{eq.cont.uniq.extension}
\end{equation}
The coefficients match vertical derivatives of orders zero, one
and two at $z=0$. Differentiating in the moving chart gives
matching first time and mixed time-space derivatives as well.
The collar can be fixed uniformly in time. The vertical
derivative of the extended enthalpy is negative and bounded
away from zero there after reducing the collar width, since
the physical vacuum slope is uniformly negative. Hence
$-\widetilde h_i\asymp z$ on the exterior of the face.
Decrease the length of the time interval so that the symmetric
difference of the two domains lies in the collars. Extend
velocities beyond them using smooth cutoffs for use in ambient
integrals. The Gauss and transport calculations use the signed
enthalpy only on the union of the two domains.

Let $L_i=\rho_i^{-1}\mathrm{Lor}(B_i)$ on $\Omega_i$ and
extend it by zero, with $\mathrm{Lor}(B)=
(B\cdot\nabla)B-\nabla |B|^2/2$.
On each plasma closure the factorization of the magnetic field gives
\begin{equation}\label{nbB.rho12}
 |L_i|\le C\rho_i^{\gamma-1},\qquad
 |\nabla B_i|\le C\rho_i^{1/2}.
\end{equation} The magnetic field is
$\sigma^{m/2+1}$ times a $C^1$ factor in the reference chart.
Thus its zero extension is $C^1$ in space and time, with all
first derivatives zero on the face. The extended field has
zero divergence and satisfies
$\pt B_i=\mathrm{Ind}(\widetilde u_i,B_i)$ on the whole ambient slab,
where $\mathrm{Ind}(u,B)=(B\cdot\nabla)u-(u\cdot\nabla)B-B\dv u$.
This is a distributional identity as well, since both sides
agree as continuous functions. The exterior residuals
\[
 E_{u,i}=(\pt+\widetilde u_i\cdot\nabla)\widetilde u_i+
           \nabla\widetilde h_i,\qquad
 E_{h,i}=(\pt+\widetilde u_i\cdot\nabla)\widetilde h_i+
             (\gamma-1)\widetilde h_i\dv\widetilde u_i
\]
vanish on the face. They are Lipschitz in the vertical coordinate
by the extension and the cited derivative bounds. Consequently
on the part of the collar exterior to $\Omega_i$,
\begin{equation}\label{ext.res}
 |E_{u,i}|+|E_{h,i}|\le C(-\widetilde h_i).
\end{equation}

Set $\delta u=\widetilde u_1-\widetilde u_2$,
$\delta B=B_1-B_2$, and put $\rho_i=0$ outside $\Omega_i$.
Define the directed and symmetrized energies by
\begin{equation}\label{def.Rsym}
 \mathcal R(U_1|U_2)=\tfrac12\int \rho_1|\delta u|^2
     +\int I_{12}+\tfrac12\int |\delta B|^2,\qquad
 \mathcal R_{\rm sym}=\mathcal R(U_1|U_2)+\mathcal R(U_2|U_1),
\end{equation}
where the enthalpy integrand is
\[
 I_{12}=\frac{p_1-p_2}{\gamma-1}
                    -\widetilde h_2(\rho_1-\rho_2).
\]
Convexity gives $I_{12}\ge0$ on $\Omega_2$. On $\Omega_1
\setminus\Omega_2$ it is $p_1/(\gamma-1)+\rho_1(-\widetilde h_2)$.
To differentiate the energy use its expanded representation
\begin{equation}
 \mathcal R(U_1|U_2)
 =E_{\rm phys,1}+\int_{\Omega_2}p_2
  +\int_{\Omega_1}\rho_1\big(\tfrac12|\widetilde u_2|^2
               -u_1\cdot\widetilde u_2-\widetilde h_2\big)
  +\int_{\mathbb T^2\times\mathbb R}
      \big(\tfrac12|B_2|^2-B_1\cdot B_2\big).
 \label{eq.cont.uniq.directed}
\end{equation}
Here $E_{\rm phys,1}$ is the conserved physical energy, with
kinetic and magnetic factors $1/2$.
Each moving integral uses one domain only. Pullback by its
flow and mass conservation differentiates the $\rho_1$ integral
with no derivative of the characteristic function of an
intersection. Similarly $\frac{d}{dt}\int_{\Omega_2}p_2
=-(\gamma-1)\int_{\Omega_2}p_2\dv u_2$.
Both differentiations are valid also when $\rho_i$ has an
unbounded normal derivative at the face, because the reference
mass weight is integrable and the material derivative acts on
the smooth factors. The equality
$\int_{\Omega_1}\rho_1\widetilde u_2\cdot\nabla h_1
=-\int_{\Omega_1}p_1\dv\widetilde u_2$ uses the vanishing
pressure trace. The fixed-domain magnetic integration is
classical for the extended fields.

Inserting the two equations and using
$\int B_i\cdot\mathrm{Ind}(\widetilde u_i,B_i)
=-\int\widetilde u_i\cdot\mathrm{Lor}(B_i)$ gives
\begin{align}
 \mathcal R'(U_1|U_2)
 ={}&-(\gamma-1)\int I_{12}\dv\widetilde u_2
     -\int \rho_1\,\delta u\cdot(\delta u\cdot\nabla)\widetilde u_2
       \notag\\
 &-\int_{\Omega_1\setminus\Omega_2}\rho_1
          (\delta u\cdot E_{u,2}+E_{h,2})
   +\int_{\Omega_2}(\rho_2-\rho_1)\,\delta u\cdot L_2
   +\mathcal M_{\rm rel}(U_1,U_2).
 \label{dR.exact}
\end{align}
In detail, the pressure terms are
$[-p_1-(\gamma-1)p_2+(\gamma-1)\rho_1\widetilde h_2]\dv\widetilde u_2$.
On the support of $p_2$ one has
$(\gamma-1)\rho_2 h_2=\gamma p_2$, yielding the first integral.
The momentum part before adding and subtracting
$\delta u\cdot\mathrm{Lor}(B_2)$ is
$-\int_{\Omega_1}\rho_1\delta u\cdot L_2+
\int\delta u\cdot\mathrm{Lor}(B_1)$ with the exterior residual
written separately. This accounts for the term on all of
$\Omega_2$ in \eqref{dR.exact}.
The remaining pairing is
\begin{align}
 \mathcal M_{\rm rel}
 =\int\Big[&\delta B^i\delta B^j\D_j\widetilde u_2^i
    -\tfrac12|\delta B|^2\dv\widetilde u_2\notag\\
    &-\delta B^i\delta u^j\D_j B_2^i
       +\delta u^i\delta B^j\D_j B_2^i\Big].
 \label{Mrel.id}
\end{align}
To verify \eqref{Mrel.id}, split the induction difference into
$\mathrm{Ind}(\widetilde u_1,\delta B)+
\mathrm{Ind}(\delta u,B_2)$. The part quadratic in $\delta B$
paired with the quadratic Lorentz part leaves
$-\int\widetilde u_2\cdot\mathrm{Lor}(\delta B)$.
For the mixed parts, the terms with $B_2\cdot\nabla\delta B$
and with $\nabla(B_2\cdot\delta B)$ cancel the derivatives of
$\delta u$ after integration by parts. The two terms with
$\nabla B_2$ are those given in \eqref{Mrel.id}.

The exterior residual contributes at most $C\mathcal R_{\rm sym}$
by the collar bound and Young's inequality.
In \eqref{Mrel.id} the first two terms are controlled by
$\|\nabla\widetilde u_2\|_\infty\|\delta B\|_2^2$ up to a constant.
For the last two terms, \eqref{nbB.rho12} gives
\[
 \int |\delta B|\,|\delta u|\,|\nabla B_2|
 \le C\|\delta B\|_2
       \left(\int\rho_2|\delta u|^2\right)^{1/2}
 \le C\mathcal R_{\rm sym}.
\]
The kinetic energy in $\mathcal R(U_2|U_1)$ supplies the second
factor on $\Omega_2\setminus\Omega_1$, where $\rho_1=0$.
For the forcing term on $\Omega_2$,
put $a=\rho_1$ and $b=\rho_2$. If $b/2\le a\le 2b$, Taylor's
formula gives $I_{12}\ge c_\gamma b^{\gamma-2}(a-b)^2$.
Young's inequality absorbs $|a-b|\,|\delta u|b^{\gamma-1}$
into $b|\delta u|^2+C b^{2\gamma-3}(a-b)^2$.
Here $b^{2\gamma-3}=b^{\gamma-2}b^{\gamma-1}\le C b^{\gamma-2}$
on the positive-density region, including when $1<\gamma<3/2$.
If $a<b/2$, including $a=0$, the enthalpy controls $b^\gamma$
on $\Omega_2$ and the reverse kinetic term controls
$b|\delta u|^2$. If $a>2b$, the enthalpy controls $a^\gamma$,
and the forward kinetic term controls $a|\delta u|^2$.
In the last two cases Young's inequality leaves at most a
constant times the larger density to the power $2\gamma-1$.
Since $\gamma>1$ and the densities are bounded, all of these
terms are bounded by $C\mathcal R_{\rm sym}$.

Apply Gronwall to the sum of the two directed energies.
Zero energy gives equality of the positive-density domains
and the physical fields. The ambient velocity has a Lipschitz
extension, so its characteristics transport each graph
$x_3=\mathrm{constant}$ with the given initial graph.
The horizontal projection remains the diffeomorphism of the
horizontal transport on the reference graph. This identifies
$\varphi$, then the reference fields and $q$ by its transport
equation. Repeat on overlapping time intervals at times of
agreement to cover the common lifespan.
\end{proof}

\subsection{Continuous dependence in the energy topology}

\begin{auxlemma}[Difference of the highest order composition]
Let $N\ge B$, $D=D_\alpha$, $2\le|\alpha|\le N$, $\alpha_3=k$.
Compare two states with the geometry bounds and with $\psi$ bounded
in $\mathcal H^{N-1}_m$. Write $\delta$ for the difference, including
the variation of the operator $\mathscr D$ in \eqref{Dpsi.good}.
Suppose $\mathcal H_D$ and $\mathcal S_{\sigma,D}$ are bounded
in $L^2_{k+m-1}$ and $L^2_{k+m}$ respectively. Then
\[
 \begin{aligned}
 \|\delta(\sigma\mathscr D(\psi^{-m}))\|_{L^2_{k+m}}
 \le C\big(&\|\delta\mathcal H_D\|_{L^2_{k+m-1}}
       +\|\delta\mathcal S_{\sigma,D}\|_{L^2_{k+m}}\\
       &+\|\delta\psi\|_{\mathcal H^{N-1}_m}\big).
 \end{aligned}
\]
The constant depends only on $m,N$ and the indicated bounds.
\end{auxlemma}
\begin{proof}
Use \eqref{Dpsi.good} separately for the two states. Differences of
smooth scalar coefficients of $\psi$ are bounded in the supremum norm
by $C\|\delta\psi\|_{\mathcal H^{N-1}_m}$, by the mean value theorem
on the common positive range. Since $\sigma\le1$, the enthalpy
component embeds into the target space. In the strict Leibniz sum
a nonzero derivative of $\sigma$ removes $r=1$ or $2$ normal
derivatives from $\psi$. The corresponding difference has norm
\[
 \|D_{\alpha-r e_3}\delta\psi\|_{L^2_{k+m}}
 \le \|D_{\alpha-r e_3}\delta\psi\|_{L^2_{k-r+m}}
 \le \|\delta\psi\|_{\mathcal H^{N-1}_m}.
\]
Finally each composition remainder is a sum of products of at least
two differentiated factors of orders between $1$ and $N-1$, with
sum at most $N$. Telescope each product, keeping a largest order
factor in weighted $L^2$ regardless of the position of the difference.
Every other factor of normal order $k_i$ goes in $L^\infty$ with
weight $\sigma^{k_i/2}$, since
$\lfloor N/2\rfloor+4+\lceil m\rceil\le N-1$.
The remaining factor of normal order $k_*$ uses $L^2_{k_*+m}$.
These weights add to the required squared exponent, even before
using the extra $\sigma$ in the remainder. This proves the estimate
without taking an unweighted order-$N$ difference of the quotient.
\end{proof}

\begin{theorem}[Continuous dependence on the common lifespan]
\label{thm.cont.dep.dependence}
For data converging in the three norms of \eqref{data.reg}
at any $N\ge B$, the solutions converge on the common interval in
the spaces of \eqref{eq.cont.strong.cont}, and the complete
good-unknown vector in \eqref{def.EN} converges in its
$C_tL^2_{\rm wt}$ topology. The enthalpy converges in
$C_t\mathcal H^{N-1}_{m-1}$ as well.
\end{theorem}
\begin{proof}
Let the index $j$ denote the converging data and their
solutions. Uniform existence and bounds apply on a common
time interval. The compactness in Theorem~\ref{thm.cont.lim.limit}
and uniqueness in Theorem~\ref{thm.cont.uniq.unique} give
convergence of the whole sequence in $C_t C^2$ and at the
lower weighted orders in \eqref{eq.cont.lim.reg}. The enthalpy
also converges in $C_t\mathcal H^{N-2}_{m-1}$, by multiplication
by $\sigma$ in the lower $\psi$ norm. The equations express
all first time derivatives needed for the symmetrizers by
spatial coefficients. In particular the coefficients in
the energy estimates for the sequence are uniformly bounded.

Combine the energy equations from the proof of
Theorem~\ref{thm.cont.strong.cont} into
\begin{equation}
 \pt W^{(j)}+\mathbb B^{(j)}W^{(j)}=F^{(j)},\qquad
 \pt W+\mathbb BW=F ,
 \label{eq.cont.dep.eq}
\end{equation}
in the fixed direct sum $E$ of the energy spaces. The order-zero
first three components can be given zero principal operator
in this step, since the undifferentiated right-hand sides
converge strongly in $C_tE$. All other principal blocks are
$B_k$ or horizontal transport, with zero transport source for
the undifferentiated $q$. By the identification of $G_D$ in
Theorem~\ref{thm.cont.strong.cont}, the sources are the explicit
remainder formulas for each finite-order solution. We claim that
\begin{equation}
 \|F^{(j)}(t)-F(t)\|_E
 \le C\|W^{(j)}(t)-W(t)\|_E+\epsilon_j,\qquad
 \epsilon_j\longrightarrow0 .
 \label{eq.cont.dep.source}
\end{equation}
\emph{Recovery of differences.}
Put $n=\lceil m\rceil$, $d=\psi^{-m}$, $P=\nabla_\Phi$,
$Z=P_3$ and $b=\mt$, with the same conventions for each solution.
Write $\delta f=f^{(j)}-f$, $R_j(t)=\|\delta W(t)\|_E$, and
let $o_j(1)$ denote an error uniform in time. All constants below
are uniform on the bounded data set. The components for
$\varphi,q,\mu$ give the corresponding difference bounds directly.
For $2\le |D|\le N$ use, for example,
\[
 D\delta v=\delta\mathcal V_D+
     (D\delta\varphi) Z^{(j)}v^{(j)}
     +(D\varphi)\delta(Zv).
\]
The last coefficient difference is $o_j(1)$ in $L^\infty$.
Use the same decomposition for $b$, with two extra powers of
$\sigma$ available in its squared weight. Lower-order convergence
handles the missing first derivatives. Consequently these recovered
norms of the differences are bounded by $C R_j(t)+o_j(1)$.
The shift in \eqref{def.Hhat} is treated in the same way, using
the explicit $\sigma$ to pass from the displacement weight
$k+m$ to $k+m-1$. Thus the difference of $\mathcal H_D$ has the
same bound in $L^2_{k+m-1}$. One Hardy step on the displacement
gives the bound for $h$ at $(N-1,m-1)$.

For $|\eta|=N-1$, $\eta_3=k$, take differences in
\eqref{ell.Ugamma} with $\gamma$ there replaced by $\eta$.
The term containing $\sigma D_\eta J$ uses only the preliminary
Jacobian estimate
\[
 \|\sigma D_\eta\delta J\|_{L^2_{k+m}}
 \le\|\D_3 D_\eta\delta\varphi\|_{L^2_{k+m+1}}
 \le R_j(t).
\]
The other highest derivative $D_\eta\delta\mu$ is itself an energy
component. All coefficient differences in these terms tend uniformly
to zero. In the composition remainder the largest individual order
is at most $N-2$ and every smaller order plus its supremum requirement
is at most $\lfloor(N-1)/2\rfloor+n+4\le N-2$.
Thus the lower-order convergence in \eqref{eq.cont.lim.reg}
and the product estimate give $o_j(1)$ in $L^2_{k+m}$.
The term involving $\D_3^2\sigma$ also has this lower order.
By \eqref{ell.x3.est},
\[
 \|\delta\psi(t)\|_{\mathcal H^{N-1}_m}\le C R_j(t)+o_j(1).
\]
Now apply $J=\psi^{-m}\mu$, the explicit formula for $A$ and
the good normal derivative of $h$ to obtain this bound for
$J,A,d,\D_3h$ in $\mathcal H^{N-1}_m$. In each composition use
the integral of the derivative along the segment between the
two arguments, which stays in the positive range for $\psi,J$.

\emph{Endpoint product differences.}
In what follows a difference bound in a specified norm means a bound
by $C R_j(t)+o_j(1)$ there. Each undifferenced factor has the
corresponding uniform bound. The rule for a multilinear estimate
$T:X_1\times\cdots\times X_s\to Y$ is
\[
 \|\delta T\|_Y\le \|T\|\sum_{i=1}^s
 \|\delta f_i\|_{X_i}\prod_{l\ne i}
 \max\{\|f_l^{(j)}\|_{X_l},\|f_l\|_{X_l}\}.
\]
This follows by replacing the arguments one at a time. We always
choose the factor spaces before expanding the difference.
For $|\alpha|\ge2$,
$\delta\mathcal S_{\sigma,D}=-(D\delta\varphi)Z^{(j)}\sigma
 -(D\varphi)\delta(Z\sigma)$, so this difference is controlled in
$L^2_{k+m}$. The preceding lemma now gives
\[
 \|\delta(\sigma\mathscr D d)\|_{L^2_{k+m}}
 \le C R_j(t)+o_j(1).
\]
In particular the estimate uses only the quotient norm already
recovered from \eqref{ell.Ugamma}.

Differentiation, products and Hardy descent give the analogous
bounds for the remaining entries of \eqref{eq.cont.prod.inventory}
at $K=N$. In particular,
\[
 \delta(Pb)=(\delta A)\nabla b^{(j)}+A\nabla\delta b .
\]
Apply the two allocations at the end of
Proposition~\ref{prop.cont.prod.recovery} to each product.
This controls $\delta(Pb)$ at $(N-1,m+3)$ and by one descent
at $(N-2,m+2)$. The same descent on $\delta(db)$ gives
$(N-2,m)$.

Consider explicitly the mixed tension term with two normal
derivatives on $\sigma^2$. Omit the bounded polynomial factor and
write $X=D_1(db)$ and $Y=D_2(Pb)$ componentwise. Here $D_i$
denote multiindex derivatives of total orders $p_i$ and normal
orders $k_i$, with $p_1+p_2\le N-2$ and $k_1+k_2=k-2$.
If $p_2\le p_1$, then
\[
 \begin{aligned}
 \|\delta(XY)\|_{L^2_{k+m}}
 &\le \|\delta X\|_{L^2_{k_1+m}}
              \|\sigma^{(k_2+2)/2}Y^{(j)}\|_\infty\\
 &\quad+\|X\|_{L^2_{k_1+m}}
              \|\sigma^{(k_2+2)/2}\delta Y\|_\infty .
 \end{aligned}
\]
Apply \eqref{eq.weight.prod} with $(\lambda,e)=(m+2,2)$.
The required order $p_2+3+n$ is at most $N-2$.
For $p_1<p_2$ instead put $Y^{(j)}$ or $\delta Y$ in
$L^2_{k_2+m+2}$, and use \eqref{Linf.HN} for
$\sigma^{k_1/2}\delta X$ or $\sigma^{k_1/2}X$.
Here $p_1+4+n\le N-2$. Both estimates give $C R_j(t)+o_j(1)$.

For the remaining values of $t$, the number of derivatives on
$\sigma^2$, the available base is $m+t+2(2-t)_+$.
For $t=0,1$ use $db$ at $(N-1,m+1)$ and $Pb$ at $(N-1,m+3)$.
For $t=3,4$ use the descended pair just used for $t=2$.
If $Pb$ has lower order, the additional supremum weight in
\eqref{eq.weight.prod} has parameter $3-t$ in the first pair and
$t$ in the second. In the opposite allocation the target base
dominates the base of $Pb$, and $db$ uses \eqref{Linf.HN}.
In both directions the smaller order plus the requirement including the
offset is bounded by $\lfloor N/2\rfloor+n+6\le N$.
This proves the mixed tension bound for every strict split.

\emph{Spatial commutators.}
For clarity, the following are the receiving exponents for differences
in \eqref{def.Rsp}. The normal order of $D$ is $k$.
\[
\begin{array}{c|c|c}
 \text{operator and argument}&\text{exponent}&
   \text{available order and base for the normal derivative}\\ \hline
 \mathcal R_D^{\rm sp}(h),\ \mathcal R_D^{\rm sp}(\sigma)
    & k+m &(N-1,m)\\
 \mathcal R_D^{\rm sp}(v)& k+m+1 &(N-1,m+1)\\
 \mathcal R_D^{\rm sp}(b)& k+m+4 &(N-1,m+3)\\
 \mathcal R_{\alpha-e_3}^{\rm sp}(v),\ k\ge1
    & k+m-1 &(N-2,m)
\end{array}
\]
Indeed, \eqref{RA.low} involves products of derivatives of $A^3_3 A_i^r$
and of $J$ or $\hd\varphi$. Both orders are at most $N-1$ and
sum to at most $N$. The algebra and product bounds at $(N-1,m)$
give the difference estimate with base $m$. Its multiplier
$\D_3 F$ converges uniformly. For the strict sum use $A$ at
$(N-1,m)$ and the last column. In the last row one Hardy step
on $\D_3 v$ suffices, since the strict split leaves at most
$N-2$ further derivatives on it. At order one the commutator
vanishes. For the magnetic row with $\D_3 b$ of smaller order use
$e=4$ in \eqref{eq.weight.prod} when $A$ is the $L^2$ factor.
In the reverse allocation the base $m+4$ dominates $m+3$.
Thus every entry follows with the difference in either factor.

\emph{Transport terms.}
For $f=\varphi-x_3,q$ the term with all derivatives on $v'$
is controlled by $D\delta v'$ and convergence of $\hd f$ in
$L^\infty$. In the strict sum use $v$ at $(N,m)$ and $\hd f$
at order $N-1$ with base $m$ or $m+2$. For the latter base,
when $\hd f$ has lower order take $e=2$ in \eqref{eq.weight.prod}.
For $\mu$ the order is at most $N-1$: the two products are
$D_\beta v'\cdot\hd D_{\alpha-\beta}\mu$ with $\beta>0$
and $D_\beta\mu\,D_{\alpha-\beta}\hd\cdot v'$ with $\beta\ge0$.
All differentiated fields use base $m$, and only $v$ can reach
order $N$. The smaller order is at most $\lfloor N/2\rfloor$.
This includes the zero-order source $-\mu\hd\cdot v'$.
The displacement source $Dv^3$ is already controlled.

For $\mathcal R^{\rm tr}_D(F)$ with $F=v,b,\sigma$, expand the shifted
factor into a horizontal derivative of $F$ and one of $\varphi$
times $ZF$. Use the same strict transport estimates, with the
multiplier $ZF$ converging uniformly. For $F=h$ use the shifted
$\mathcal H_{\alpha-\beta+e_r}$ directly in $L^2_{k_2+m-1}$
when $|\beta|\le\lfloor N/2\rfloor$, where $k_2=k-\beta_3$.
Otherwise put $D_\beta v'$ in $L^2_{\beta_3+m-1}$ by Hardy descent.
Expand the shifted factor using $h,\varphi$ and $Zh$ as in
Lemma~\ref{lem.Q}. Its order is at most $\lceil N/2\rceil$ and
$\lceil N/2\rceil+4+\lceil(m-1)_+\rceil\le N-1$.
This gives the required weighted supremum estimate also for its
difference.

\emph{Enthalpy row.}
In \eqref{def.Q1} multiplication of the velocity commutator by
$h=\sigma H$ changes the required base from $m-1$ to $m+1$,
as in the spatial table. The adjacent order commutator already
has the receiving exponent. For the strict products
$D_\beta h\,D_{\alpha-\beta}\operatorname{div}^{\Phi}v$
with $|\beta|\ge2$, put $k_1=\beta_3$ and $k_2=k-k_1$.
For $|\beta|>\lfloor N/2\rfloor$ put the first factor in
$L^2_{k_1+m-1}$ and use the second in the weighted supremum
norm from $(N-1,m+1)$. Otherwise, if $k_1=0$, use
$D_\beta h=(m+1)\sigma D_\beta\psi$ and $Pv$ at $(N-1,m+1)$.
This also treats the separate first horizontal derivatives of $h$.
If $k_1\ge1$, use
\[
 \|\sigma^{(k_1-1)/2}D_\beta\delta h\|_\infty
 \le C\|\delta\psi\|_{\mathcal H^{N-1}_m},\qquad
 \|D_{\alpha-\beta}\delta(Pv)\|_{L^2_{k_2+m}}
 \le \|\delta(Pv)\|_{\mathcal H^{N-2}_m}.
\]
The first bound follows by expanding $\sigma\delta\psi$ with
zero, one or two derivatives on $\sigma$. In the second,
$|\alpha-\beta|\le N-2$ permits one Hardy step.
The coefficients $D_t(d|b|^2)$ converge uniformly by the equations
for $\psi,b$. Their products with $\sigma\mathcal S_{\sigma,D}$
and the other terms carrying $\sigma$ therefore have the requisite
difference bounds. The term $\mathcal H_D\operatorname{div}^{\Phi}v$
uses the recovered enthalpy difference. The shifted velocity in the
tilted identity has exponent $(k-1)+m$ exactly.

\emph{Momentum row.}
The spatial table handles the terms in \eqref{def.Q2} with factors
$1,\sigma^2,\sigma$ multiplying the spatial commutators of
$h,b,\sigma$, respectively. For the magnetic pressure profiles
the specific linear maps needed are
\[
 \|\sigma^2 f\|_{\mathcal H^N_m}+
 \|\sigma f\|_{\mathcal H^N_m}
 \le C\|f\|_{\mathcal H^N_{m+2}}.
\]
Indeed, $t$ derivatives on $\sigma^a$ leave base
$m+t+2(a-t)_+$. Only $a=t=1$ falls below $m+2$,
and then the remaining order is at most $N-1$, so one Hardy
step supplies $m+1$. Apply these maps to differences of $b,qb$
and $|b|^2$, using the algebra bound at $(N,m+2)$.
The correction $-(D\varphi)Z(\sigma^a f)$ uses the displacement
difference and uniform convergence of the multiplier.
In the strict splits against derivatives of $d$, both orders
are at most $N-1$ with base $m$. The unsplit highest derivative
of $d$ always occurs in $\sigma\mathscr D d$, already estimated.
For the last sum in \eqref{def.Q2}, use directly
\[
 \delta(\sigma d|b|^2)
   =(\delta d)\,\sigma|b^{(j)}|^2+d\,\sigma\delta(|b|^2).
\]
Both this difference and $\delta(P\sigma)$ are controlled at
$(N-1,m)$. Their strict differentiated products have total
order at most $N$, so Lemma~\ref{lem.prod}(i) applies with
both argument orders $N-1$. The remaining multiplier
$P(\sigma d|b|^2)$ converges uniformly and uses the previously
estimated difference of $\mathcal S_{\sigma,D}$.

\emph{Induction row.}
In \eqref{def.Q3} the velocity spatial commutator embeds from base
$m+1$ into $m+2$. For $D_\beta b\,D_{\alpha-\beta}(Pv)$
use $b$ at $(N,m+2)$ and $Pv$ at $(N-1,m+1)$.
Both bases are at most $m+2$ and the smaller order plus
$n+6$ is at most $N$. The remaining undifferentiated gradients
converge uniformly and multiply energy components, with the velocity
weight stronger than the magnetic weight. This completes the proof
of \eqref{eq.cont.dep.source}. All estimates were on the fixed
weighted spaces, independently of any spectral cutoff.

\emph{Comparison with a fixed cutoff.}
For fixed $\theta$ compare $W^{(j)}$ with $\mathbb JW$,
where $\mathbb J$ is the direct sum of the cutoffs in
\eqref{eq.cont.strong.eq}. The difference has principal operator
$\mathbb B^{(j)}$ and source
\[
 F^{(j)}-\mathbb JF+[\mathbb J,\mathbb B]W
                         +(\mathbb B-\mathbb B^{(j)})\mathbb JW .
\]
The fixed-cutoff coefficient term tends to zero in $L^1_t E$,
since the coefficients converge uniformly with first derivatives
and $\mathbb JW$ is a finite spectral sum. More precisely, on
this finite-dimensional range all first derivatives are bounded
by $C_\theta$ times the argument norm, with all receiving exponents
greater than $-1$. Thus the contribution here is $C_\theta o_j(1)$.
This term is taken to zero before changing $\theta$. The energy estimate
of Theorem~\ref{thm.cont.strong.cont} applies also with this source
to the difference. By \eqref{eq.cont.dep.source} the first term
contributes at most $C\|W^{(j)}-\mathbb JW\|_E$ plus
$C\|W-\mathbb JW\|_E+\epsilon_j+\|(1-\mathbb J)F\|_E$.
Gronwall's inequality with a constant independent of $\theta$,
followed by $\limsup_{j\to\infty}$ at fixed $\theta$, gives
\[
 \begin{aligned}
 \limsup_{j\to\infty}\|W^{(j)}-W\|_{C_t E}
 \le C\big(&\|(1-\mathbb J)W\|_{C_t E}
       +\|(1-\mathbb J)F\|_{L^1_t E}\\
       &+\|[\mathbb J,\mathbb B]W\|_{L^1_t E}\big).
 \end{aligned}
\]
Here $W^{(j)}(0)\to W(0)$ by continuity of the flat initial
formulas, so the initial cutoff error is included in the first term.
The range of $W\in C_t E$ is compact. Uniform boundedness and
strong convergence of the cutoffs therefore make the first term
vanish as $\theta\to\infty$. Dominated convergence handles the
other two terms by \eqref{eq.cont.strong.eq}. Only the fixed
limit vector enters the commutator. The recovered difference
bounds now give continuity in all the asserted norms.
\end{proof}

\subsection{Proof of Theorem~\ref{thm.lwp}}\label{sec.lwp.limit}

\begin{proof}[Proof of Theorem~\ref{thm.lwp}]
Fix $N\ge B$. We assemble the preceding results in four steps.
\begin{enumerate}[leftmargin=2em,label={\rm(\arabic*)}]
 \item \emph{Smooth construction.}
 Lemma~\ref{lem.data.approx} gives smooth compatible approximants.
 Theorem~\ref{thm.iter.loc.main} and Proposition~\ref{prop.smooth.exist}
 construct a smooth solution for each approximant using the kinematic
 constraint chart.
 \item \emph{Common lifespan.}
 Write $n=\lceil m\rceil$. The auxiliary data index
 $N_{\rm hi}=17n+202$ and the convergence index $R_{\rm sol}=5n+53$
 in \eqref{eq.iter.loc.indices} enter the smooth construction.
 The common interval is selected at $B=2n+11$.
 First fix a uniform bound for $\mathscr E_B(U^\delta(0))$.
 The estimate \eqref{eq.cont.energy.energy} at $K=B$ and the
 geometric bounds in Theorem~\ref{thm.cont.life.lifespan} give a
 candidate interval $[0,2T]$ as long as the smooth solution exists.
 For each fixed $\delta$, apply \eqref{eq.cont.life.gronwall}
 at $K=N_{\rm hi}$ to bound the norm in
 Lemma~\ref{lem.cont.life.restart} along that trajectory.
 The restart time may depend on $\delta$ but is uniform in the
 starting slice. If the maximal time were at most $T$, restarting
 close enough to it and using Proposition~\ref{prop.iter.loc.unique}
 on the overlap would extend that solution beyond its maximal time.
 At $N=B$ the approximants satisfy
 \begin{equation}\label{unif.delta}
  \sup_{0\le t\le T}\mathscr E_B(U^\delta(t))
  \le 2\,\mathscr E_B(U^\delta(0)).
 \end{equation}
 At $N>B$, apply \eqref{eq.cont.life.gronwall} with $K=N$ and
 shorten the interval using the order-$N$ initial energy to obtain the
 same bound at order $N$. The reference pressure contribution bounds
 that initial energy away from zero.
 \item \emph{Limit and recovery.}
 Theorem~\ref{thm.cont.lim.limit} gives the limit and the physical
 constraint identities. Theorem~\ref{thm.cont.strong.cont} recovers
 strong continuity of the top weighted energy and makes its bound
 pointwise in time.
 \item \emph{Uniqueness and stability.}
 Theorems~\ref{thm.cont.uniq.unique} and \ref{thm.cont.dep.dependence}
 yield uniqueness and continuous dependence in the indicated topology.
\end{enumerate}
The estimates in steps (3) and (4) use the chosen $N$ throughout.
The initial energy and the initial norms in \eqref{data.reg}
control one another on bounded sets by the initial good-unknown
formulas and \eqref{interp.1}. This gives the stated common time.
\end{proof}

\bigskip
\noindent\textbf{Acknowledgment.}
The author's research was partially supported by the National Natural Science
Foundation of China (NSFC) under Grant No.~12171460 and the CAS Project for
Young Scientists in Basic Research under Grant No.~YSBR-031.

\smallskip
\noindent\textbf{Data availability.} No datasets were generated or analyzed in this study.

\smallskip
\noindent\textbf{Conflict of interest.} The author declares that there is no conflict of interest.

\smallskip
\noindent\textbf{Disclosure on AI Use.} The author used AI tools for exploratory research and manuscript editing. The author assumes responsibility for all content.

\end{document}